\documentclass{article}

\usepackage{plain}
\usepackage{amssymb}
\usepackage{appendix}
\usepackage{amsmath}
\usepackage{mathrsfs}
\usepackage{amsthm}
\usepackage{braket}
\usepackage{hyperref}
\usepackage{ytableau}
\hypersetup{hypertex=true,
            colorlinks=true,
            linkcolor=blue,
            anchorcolor=blue,
            citecolor=blue}

\usepackage{type1cm,systeme,empheq}
\usepackage{CJKutf8}
\usepackage[utf8]{inputenc}
\usepackage[english]{babel}
\usepackage{geometry}
\usepackage{graphicx}
\usepackage{bm}
\usepackage{diagbox}
\usepackage{mathtools}

\newtheorem{prop}{Proposition}
\newtheorem{definition}{Definition}
\newtheorem{conjec}{Conjecture}
\newtheorem{lemma}{Lemma}
\newtheorem{example}{Example}
\newtheorem{remark}{Remark}

\DeclareRobustCommand{\stirling}{\genfrac\{\}{0pt}{}}
\newtheorem{theorem}{Theorem}[section]
\newtheorem{corollary}{Corollary}[theorem]

\begin{document}

\begin{CJK*}{UTF8}{bkai}

\fontsize{12pt}{20pt}\selectfont
\author{Michael Anshelevich$^1$ \\ \href{mailto:manshel@tamu.edu}{manshel@tamu.edu} 
   \and Yi-Chieh Huang$^2$ \\ \href{mailto:a0852214.sc08@tamu.edu}{a0852214.sc08@tamu.edu} }
\title{Gaussian Ensembles, Jack Extreme Characters, and Jack Positivity \\}
\date{%
    $^{1,2}$Department of Mathematics, Texas A\&M University \\[1ex]%
    \today
}
\maketitle

\def\Xint#1{\mathchoice
{\XXint\displaystyle\textstyle{#1}}%
{\XXint\textstyle\scriptstyle{#1}}%
{\XXint\scriptstyle\scriptscriptstyle{#1}}%
{\XXint\scriptscriptstyle\scriptscriptstyle{#1}}%
\!\int}
\def\XXint#1#2#3{{\setbox0=\hbox{$#1{#2#3}{\int}$ }
\vcenter{\hbox{$#2#3$ }}\kern-.6\wd0}}
\def\ddashint{\Xint=}
\def\dashint{\Xint-} 

\begin{abstract} A new graph-by-graph duality of Gaussian ensembles is established and connections to Brauer algebras and Jack characters are explored. In addition, we introduce the notion of Jack extreme characters which generalizes the block extreme characters of symmetric groups to the Jack setting. For $\alpha=1$, we recover the Eulerian numbers and block extreme characters. For $\alpha=2$, we discover an integer sequence analogous to the Eulerian numbers which is weakly asymmetric ($\approx3\%$), contains Catalan numbers and $2^{n}$ as subsequences, and appears to possess an asymptotic equidistribution property. Using Jack character expansions and extreme characters, we prove that the positivity region of the $n!\times n!$ matrix
$$M^{(\beta)}(\sigma_{1},\sigma_{2})\coloneqq\mathbb{E}^{(\beta)}[\,\mathrm{Tr}_{\sigma_{1}}[X_{N\times N}(f_{1}),...,X_{N\times N}(f_{n})]\cdot\mathrm{Tr}_{\sigma_{2}}[X_{N\times N}(f_{1}),...,X_{N\times N}(f_{n})]\,]\,\ (X_{2N\times 2N}\ \text{for}\ \beta=4)$$
is precisely $N\in\mathcal{Z}(n)\cup (-\alpha)\mathcal{Z}(n)$, where $\beta=\frac{2}{\alpha}$ is the Dyson index, $\mathcal{Z}(n)=\{1,2,...,n-1\}\cup(n-1,\infty)$ the Gindikin set, $X$ the corresponding Gaussian ensembles, and $\{f_{i}\}_{i=1}^{n}$ an arbitrary orthonormal set. Defining $\hat{M}^{(\beta)}(\lambda_{1},\lambda_{2})\coloneqq\sum_{\substack{\sigma_{i}\in\lambda_{i} \\ i=1,2}}M^{(\beta)}(\sigma_{1},\sigma_{2})$, we are able to derive it from Wishart-type matrices built upon Jack characters and determine its rank. A similar result holds for the Jack positivity of Schur polynomials. For any hook diagram $\mu$, we show that $J^{(1)}_{\mu}$ is $J^{(k)}$-positive if and only if $k\in\mathcal{Z}(\mu_{1})$ and we determine its support for varying $k>0$. The first proof of the Jack expansion of Schur polynomials indexed by a hook is given by Meesue Yoo via combinatorics. In this article, we present a new proof combining type $A_{n-1}$ terminating $q$-Pfaff-Saalsch\"{u}tz summation formula established by Steven Milne with Pieri's formula for Jack polynomials. Surprisingly, $n$ is identified with the number of corners of a Young diagram and the terminating point is identified with $\mu_{1}-1$. Based on our observations, we propose a conjecture that $J^{(\alpha_{1})}$ is $J^{(\alpha_{2})}$-positive iff $\frac{\alpha_{2}}{\alpha_{1}}\in\mathbb{N}$ which generalizes Haglund's conjecture in the regime $q\to1$. We prove the special case that symplectic zonal polynomials are Schur positive.
\end{abstract}

\tableofcontents

\section{Introduction}
Positivity has been an active research topic across different branches of mathematics. In analysis, a fundamental question is the existence of a probability measure on a given space. In algebra, one seeks an appropriate action on a set. In geometry, it is natural to look for a suitable metric on a manifold. Positivity is the core underlying these questions. When studying a mathematical object, one-parameter deformations are often introduced to enrich their algebraic or analytic structures and enable additional operations, such as differentiation and integration. A universal phenomenon in many positivity problems is that the set of parameters yielding good outcomes typically consists of a continuous interval together with several isolated points. This parameter set is known as the Gindikin set \cite{gindikin1975invariant} in multivariate statistical theory or the Wallach set \cite{wallach2006unitarizability} in the representation theory of Lie groups. We encounter the same set in our investigation of Gaussian ensembles and Jack polynomials. More precisely, the size $N$ of Gaussian ensembles for which the associated inner product is positive definite as well as the Jack parameter $k$ for which hook-indexed Schur polynomials are Jack positive, are both characterized by Gindikin sets. As shown in \cite{peddada1991proof}, a probability density exists on the cone of positive definite matrices whenever the shape parameter of the Wishart distribution lies in the open continuous interval. Analogously, we will show that the open continuous interval corresponds to $\hat{M}^{(\beta)}$ having full rank and the Jack expansion of Schur polynomials being fully supported. A fundamental reason behind it is that the expansion coefficients with respect to the bases are real-rooted polynomials with hook content formula like pattern. For the Jack expansion of Schur polynomials, Yoo's formula \cite{meesue2015schur} is more closely related to the hook content formula, whereas ours involves only hook lengths. We explore an interesting connection between the hook length and hook content formulas in a later section. 

In \cite{hanlon1989decomposition}, Hanlon and Wales computed the eigenvalues of the block matrices $\chi_{q}(\sigma_{1}\sigma_{2}^{-1})$ indexed by the Brauer algebra $B_{n}(1/q)$. By establishing an explicit connection between Gaussian ensembles and Brauer algebras, it follows that the matrix $M_{q}^{(\beta)}(n)$ is positive definite on $\mathcal{Z}(n)\cup(-2/\beta)\mathcal{Z}(n)$. A priori, the positivity region could enlarge for a condensed matrix; however, using the properties of $\hat{M}^{(\beta)}$ and its Jack character expansion, we prove that it cannot occur. Notably, Dyson index is captured within the positivity region. After a natural rescaling, we show that these regions are related by a sign flip under Dyson index duality. For $M_{q}^{(GUE)}(n)$, we determine its complete spectrum. Both Mulase and Waldron \cite{mulase2003duality} and Bryc and Pierce \cite{Bryc2008DualityOR} established a duality for Gaussian ensembles using graphs embedded in a surface and the Euler characteristic. In some sense, most previous duality results are topological. We approach the duality from a combinatorial perspective. Taking a combinatorial approach, we establish a new graph-by-graph duality (T-duality) between Gaussian ensembles via matchings and the length function on symmetric groups. T-duality of Gaussian ensembles induces Dyson index duality on $M$ and thus $\hat{M}$, while a more general Jack duality actually happens on $\hat{M}$. The entries in $\hat{M}^{(\beta=1,2)}$ lie in $\mathbb{R}_{\ge0}[q]$ and admit a natural probabilistic interpretation in terms of Brauer algebras. Moreover, it produces variants of the signed representation of symmetric groups that capture the length of elements in symmetric groups in addition to the sign. A key advantage of our approach is that $M_{q}^{(\beta)}$ can be computed algorithmically in a uniform manner and the $\beta$-signed representation provides an immediate consistency check to detect errors. See also \cite{cunden2019moments} for duality relations of other ensembles beyond Gaussian.

To prove positivity of $M^{(\beta)}$ uniformly, we introduce the notion of Jack extreme characters. For finite $n$, block extreme characters of the symmetric group $S_{n}$ were first studied by Gnedin, Gorin, and Kerov in \cite{gnedin2013block}. By definition, these are the extreme points of the space of block characters in the sense that any normalized block character lies in their convex hull. They also proved that block extreme characters are characters of the symmetric group whose dimensions are given by the Eulerian numbers. We generalize this result to the Jack setting. Specifically, we prove that any normalized Jack-positive block function lies in the convex hull of the Jack extreme characters and the extreme points are themselves Jack positive. As a byproduct, we obtain a weakly asymmetric sequence that interpolates between the Catalan numbers and $2^{n}$ and appears to possess an asymptotic equidistribution property. Currently, we can only find a combinatorial description in terms of descents and a probabilistic interpretation via Markov chains. A direct representation-theoretic interpretation remains open, though strong evidence suggests one exists. It would be a promising direction for future research. 

To prove the Jack positivity of Schur polynomials indexed by a hook diagram, we construct an explicit expansion formula. It is well-known that Schur polynomials came from group characters of symmetric groups or general linear groups which correspond to type $A$ root systems. It is surprising that there is an natural link between Jack polynomials and the type $A$ terminating $q$-Pfaff-Saalsch\"{u}tz summation formula. It suggests that a completely combinatorial proof exists for the terminating sum and highlights the utility of hypergeometric functions in resolving positivity problems. On the combinatorial side, hypergeometric functions have had an impact on rook theory in the work of Haglund \cite{haglund1996rook}. As one can see, it is a natural place where analysis, combinatorics, and representation theory play together in a nice way and each side is indispensable. In the final section, we propose our general conjecture and prove a special case that symplectic zonal polynomials $J^{(\frac{1}{2})}$ have Schur $J^{(1)}$ positivity. This special case encompasses non-hook diagrams as well, thereby yielding a complete positivity result. To state our main theorems, we first introduce the concept of Gaussian ensembles. 

\section{Gaussian Ensembles}
We will give all necessary definitions and state our main theorems in this section. In later sections, it may contain stronger results such as T-duality in Theorem \ref{T} and Jack duality in Lemma \ref{jd}. We do not list all of those here because they require more background knowledge. Let $X(h)$ be a Gaussian ensemble and $h\in\mathcal{H}$ a real Hilbert space. Define
\begin{equation*}
\begin{aligned}
&\mathbb{E}^{(GUE)}[\,X_{N\times N}(f)_{i,j}X_{N\times N}(g)_{k,l}\,]=\frac{1}{N}\langle f,g\rangle_{\mathcal{H}}(\delta_{i,l}\delta_{j,k}) \\
&\mathbb{E}^{(GOE)}[\,X_{N\times N}(f)_{i,j}X_{N\times N}(g)_{k,l}\,]=\frac{1}{N}\langle f,g\rangle_{\mathcal{H}}(\delta_{i,l}\delta_{j,k}+\delta_{i,k}\delta_{j,l}) \\
&\mathbb{E}^{(GSE)}[\,X_{2N\times 2N}(f)_{i,j}X_{2N\times 2N}(g)_{k,l}\,]=\frac{1}{2N}\langle f,g\rangle_{\mathcal{H}}(\delta_{i,l}\delta_{j,k}+J_{i,k}J_{j,l}),
\end{aligned}
\end{equation*}
where 
$J=\begin{bmatrix}
0 & I_{N} \\
-I_{N} & 0
\end{bmatrix}\in M_{2N}(\mathbb{C})$ is the standard symplectic form. Note that $J^{2}=-I_{2N}$ and $J^{T}=-J$. The two identities are crucial in our derivation of T-duality between GOE/GSE.

\begin{definition}[Anshelevich and Buzinski \cite{anshelevich2026hermite}] Define an inner product on $\mathbb{C}[\,S_{n}\,]\otimes\mathcal{H}^{\otimes n}$ as
$$\langle\sigma_{1}\otimes f_{1}\otimes\cdots\otimes f_{n},\sigma_{2}\otimes g_{1}\otimes\cdots\otimes g_{n}\rangle^{(\beta)}\coloneqq\mathbb{E}^{(\beta)}[\,\mathrm{Tr}_{\sigma_{1}}[X(f_{1}),...,X(f_{n})]\cdot\mathrm{Tr}_{\sigma_{2}}[X(g_{1}),...,X(g_{n})]\,],$$
where $X=X_{N\times N}$ for $\beta=1,2$ and $X=X_{2N\times 2N}$ for $\beta=4$. The parameter $\beta$ is Dyson index and $\beta=1,2,4$ denotes Gaussian orthogonal/unitary/symplectic ensembles respectively.
\end{definition}

\begin{example} For $\sigma=(124)(365)\in S_{6}$, $\mathrm{Tr}_{\sigma}[X_{1},...,X_{6}]=\mathrm{Tr}(X_{1}X_{2}X_{4})\mathrm{Tr}(X_{3}X_{6}X_{5})$.
\end{example}

\subsection{Main Results}

Besides Gaussian ensembles, the concept of Young diagrams is ubiquitous throughout the article.

\begin{definition}\label{Young}
A Young Diagram is a collection of boxes arranged from left to right, with a weakly decreasing sequence of boxes in each row. For a Young diagram $\lambda$ of shape $(\lambda_{1},...,\lambda_{l})$, define
$$z_{\lambda}\coloneqq\prod_{j\ge1}j^{m_{j}(\lambda)}m_{j}(\lambda)!,\,\ |\lambda|=\sum_{j\ge1}\lambda_{j},$$
where $m_{j}(\lambda)$ is the multiplicity of $j$ in $\lambda$. For example, suppose $\lambda=(5,5,4,4,4,3,1)$, then $$z_{\lambda}=5^{2}\cdot 4^{3}\cdot 3^{1}\cdot1^{1}\cdot2!\cdot3!\cdot1!\cdot1!,\,\ |\lambda|=5+5+4+4+4+3+1.$$
\ytableausetup{boxsize=2.4em}
$$
\begin{ytableau}
(1,1) &(1,2)  &(1,3)  &(1,4) &(1,5) \\
(2,1) & (2,2) & (2,3) &(2,4) &(2,5) \\
(3,1) &(3,2)  &(3,3)  &(3,4)  \\
(4,1) &(4,2)  &(4,3)  &(4,4)  \\
(5,1) &(5,2)  &(5,3)  &(5,4)  \\
(6,1) &(6,2)  &(6,3)    \\
(7,1)         
\end{ytableau}=(5,5,4,4,4,3,1)
$$
\end{definition}

\begin{definition}\label{ly} For a Young diagram $\lambda\vdash n$, define $l(\lambda)=n-\lambda'_{1}$. For example, $l(5,5,4,4,4,3,1)=5+5+4+4+4+3+1-7=19$.
\end{definition}

\begin{remark} The traditional definition is $l(\lambda)=\lambda'_{1}$, but we prefer $l(1^{n})=0$.
\end{remark}

\begin{definition}[\cite{anshelevich2026hermite}] Fix $n\in\mathbb{N},$ $\sigma_{1},\sigma_{2}\in S_{n}$, and $F=f_{1}\otimes\cdots\otimes f_{n}\in\mathcal{H}^{\otimes n}$ with $\langle f_{i},f_{j}\rangle_{\mathcal{H}}=\delta_{i,j}$, \\
(1) $M^{(GOE)}_{q}(\sigma_{1},\sigma_{2};n)=\frac{1}{2^{n}}\langle \sigma_{1}\otimes F,\sigma_{2}\otimes F\rangle^{(1)}$ with $q=\frac{1}{N}$, \\
(2) $M^{(GUE)}_{q}(\sigma_{1},\sigma_{2};n)=\langle \sigma_{1}\otimes F,\sigma_{2}\otimes F\rangle^{(2)}$ with $q=\frac{1}{N}$, \\
(3) $M^{(GSE)}_{q}(\sigma_{1},\sigma_{2};n)=\frac{1}{2^{n}}\langle \sigma_{1}\otimes F,\sigma_{2}\otimes F\rangle^{(4)}$ with $q=\frac{1}{2N}$.
\end{definition}

\begin{definition} $\hat{M}_{q}^{(\beta)}(\lambda_{1},\lambda_{2};n)=\frac{z_{\lambda_{1}}z_{\lambda_{2}}}{n!^{2}}\sum_{\substack{\sigma_{i}\in\lambda_{i} \\ i=1,2}}M_{q}^{(\beta)}(\sigma_{1},\sigma_{2};n)$ for $\beta\in\{1,2,4\}$, where $\sigma\in\lambda$ means $\sigma\in S_{n}$ has cycle type $\lambda\vdash n$. For example, $(124)(365)\in S_{6}$ has cycle type $(3,3)$. 
\end{definition}

\begin{remark} $\sigma\in\lambda\implies l(\sigma)=l(\lambda)$. In particular, $l(e)=l(1^{n})=0$.
\end{remark}

\begin{definition}[Stanley \cite{stanley1989some}, Knop and Sahi \cite{Knop1996DifferenceEA}] Let $\lambda$ be a Young diagram, define
\begin{equation*}
\begin{aligned}
c_{\lambda}(i,j;\alpha)=&\alpha(\lambda_{i}-j)+(\lambda'_{j}-i)+1, \\
c'_{\lambda}(i,j;\alpha)=&\alpha(\lambda_{i}-j)+(\lambda'_{j}-i)+\alpha. 
\end{aligned}
\end{equation*}
Define the Jack deformed hook length formulas 
\begin{equation*}
\begin{aligned}
h_{1}^{(\alpha)}(\lambda)=&\prod_{(i,j)\in\lambda}c_{\lambda}(i,j;\alpha), \\
h_{2}^{(\alpha)}(\lambda)=&\prod_{(i,j)\in\lambda}c'_{\lambda}(i,j;\alpha).
\end{aligned}
\end{equation*}
\end{definition}

\begin{theorem}[Dyson Index Duality] For all permutations $\sigma_{1},\sigma_{2}\in S_{n}$, \\
(1) $M^{(GUE)}_{q}(\sigma_{1},\sigma_{2};n)=(-1)^{l(\sigma_{1}\sigma_{2}^{-1})}M^{(GUE)}_{-q}(\sigma_{1},\sigma_{2};n)$, \\
(2) $M^{(GOE)}_{q}(\sigma_{1},\sigma_{2};n)=(-1)^{l(\sigma_{1}\sigma_{2}^{-1})}M^{(GSE)}_{-q}(\sigma_{1},\sigma_{2};n)$. 
\end{theorem}

\noindent Note that we can embed $\sigma_{i}\in S_{n}$ into $S_{n'}$ for all $n\le n'$ in a natural way and one has $M^{(\beta)}_{q}(\sigma_{1},\sigma_{2};n)=M^{(\beta)}_{q}(\sigma_{1},\sigma_{2};n')$. Hence, it can be understood as a duality between infinite dimensional matrices.

\begin{theorem}[Jack Character Expansion of Gaussian Ensembles] For $\mu,\nu\vdash n$,
$$\hat{M}^{(\beta)}_{q}(\mu,\nu)=\sum_{\lambda\vdash n}\frac{n!\alpha^{n}}{h_{1}^{(\alpha)}(\lambda)h_{2}^{(\alpha)}(\lambda)}\prod_{(i,j)\in\lambda}(1+ q(\alpha j-i-\alpha+1))\theta_{\lambda}^{(\alpha)}(\mu)\theta_{\lambda}^{(\alpha)}(\nu),$$
where $\alpha=2/\beta$ and $\theta^{(\alpha)}_{\lambda}(\mu)=\langle J^{(\alpha)}_{\lambda},p_{\mu}\rangle_{\alpha}/\langle J^{(\alpha)}_{(n)},p_{\mu}\rangle_{\alpha}$ is the normalized Jack character. See also \ref{mac}.
\end{theorem}

\noindent This formula establishes a connection between Gaussian ensembles and Jack characters. Later we will see that the LHS has a rich combinatorial structure as well.

\begin{corollary}\label{pdge} For all $n\in\mathbb{N}$, \\
(1) $M^{(GOE)}_{q}(n)\ge0$ iff $q\in\mathcal{Z}_{n}^{(GOE)}=\{\frac{-1}{2N}\,|\,N\le n-1\}\cup(\frac{-1}{2(n-1)},\frac{1}{n-1})\cup\{\frac{1}{N}\,|\,N\le n-1\}$, \\
(2) $M^{(GUE)}_{q}(n)\ge0$ iff $q\in\mathcal{Z}_{n}^{(GUE)}=\{\frac{-1}{N}\,|\,N\le n-1\}\cup(\frac{-1}{n-1},\frac{1}{n-1})\cup\{\frac{1}{N}\,|\,N\le n-1\}$, \\
(3) $M^{(GSE)}_{q}(n)\ge0$ iff $q\in\mathcal{Z}_{n}^{(GSE)}=\{\frac{-1}{N}\,|\,N\le n-1\}\cup(\frac{-1}{n-1},\frac{1}{2(n-1)})\cup\{\frac{1}{2N}\,|\,N\le n-1\}$.  
\end{corollary}

\noindent Observe that $\mathcal{Z}_{n}^{(GUE)}=-\mathcal{Z}_{n}^{(GUE)}$ and $\mathcal{Z}_{n}^{(GOE)}=-\mathcal{Z}_{n}^{(GSE)}$. 

\begin{theorem}[Jack Extreme Characters]\quad \\ 
(1) Let $f:S_{n}\mapsto\mathbb{C}$ be a normalized block function which is Jack positive, then it lies in the convex hull of the Jack extreme characters. (Please see Definition \ref{jec}.) \\
(2) Jack extreme characters are Jack positive.
\end{theorem}

\begin{theorem}[Zonal Positivity of Schur Polynomials] $J^{(1)}$ is $J^{(2)}$-positive.
\end{theorem}

\begin{corollary}[Schur Positivity of Symplectic Zonal Polynomials] $J^{(1/2)}$ is $J^{(1)}$-positive.
\end{corollary}

\noindent The following formula is not new, but we give a new proof based on hypergeometric functions. In addition, it is not completely trivial that Yoo's formula in \cite{meesue2015schur} and ours are equal to each other.

\begin{theorem}[Jack Expansion of Schur Polynomials]\label{m5} Let $\mu\vdash n$ be a hook diagram, then
$$\frac{J^{(1)}_{\mu'}}{h_{1}^{(1)}(\mu')}=\sum_{\lambda\ge\mu}(\lambda'_{1}-1)!\binom{\lambda_{1}-1}{\mu_{1}-1}\prod_{l=1}^{\mu_{1}}(\lambda'_{i}+\frac{\mu_{1}-l}{k})\frac{\prod_{(i,j)\in\lambda\backslash\mu}(\lambda'_{j}-\mu'_{j}-c'_{\lambda}(i,j;1/k))}{h_{1}^{(1/k)}(\lambda)h_{1}^{(k)}(\lambda')}J^{(k)}_{\lambda'},$$
where $\mu'$ is the transpose of $\mu$.
\end{theorem}

\begin{corollary} Let $\mu$ be a hook diagram, then $J^{(1)}_{\mu}$ is $J^{(k)}$-positive if and only if $k\in\mathcal{Z}(\mu_{1})$.

\end{corollary}

\subsection{Matchings and Brauer Algebras}

By Isserlis's theorem, expectation of a product of Gaussian ensembles can be written as a summation over matchings. It would be nice to work with Brauer algebras $B_{n}$ as there are more structures. We also need the concept of lengths on $B_{n}$ to make a connection between $B_{n}$ and $M_{q}^{(\beta)}$.

\begin{definition} Let $\sigma\in S_{n}$ be an element in the symmetric group, define $\chi_{q}(\sigma)\coloneqq q^{l(\sigma)}$, where $l(\sigma)=n-\#\,\mathrm{cycle}(\sigma)$ is the length function on symmetric groups. One can define $\chi_{q}(b)$ on the Brauer algebra $B_{n}$ to be the length of any of $b$'s counterparts in the symmetric group $S_{n}$.
\end{definition}

Let $G$ be a group. We call $\chi:G\to\mathbb{C}$ a character of $G$ if it is a positive definite class function on $G$. A normalized character satisfies $\chi(e)=1$. For $g\mapsto\rho(g)$ a finite dimensional representation of $G$, the trace $\chi(g)=\mathrm{Tr}(\rho(g))$ is a character. Let $G=S_{n}$ be the symmetric group, we call $\chi:S_{n}\mapsto\mathbb{C}$ a block function if $\chi(g_{1})=\chi(g_{2})$ whenever $l(g_{1})=l(g_{2})$.

\begin{lemma}\label{even} For $\sigma_{1},\sigma_{2}\in S_{n}$, $l(\sigma_{1})+\l(\sigma_{2})-l(\sigma_{1}\sigma_{2})\ge0$ is an even number.
\end{lemma}

\begin{proof} By the signed representation of the symmetric group $S_{n}$ and its multiplicative property, 
$$(-1)^{l(\sigma_{1}\sigma_{2})}=(-1)^{l(\sigma_{1})}(-1)^{l(\sigma_{2})}\iff l(\sigma_{1})+\l(\sigma_{2})-l(\sigma_{1}\sigma_{2})\in2\mathbb{Z}.$$
From Proposition 23.20 of \cite{nica2006lectures}\label{cfree}, one has $l(\sigma_{1})+\l(\sigma_{2})-l(\sigma_{1}\sigma_{2})\ge0$.
\end{proof}

Imagine we have two rows of dots and each contains $n$ dots. Label the dots at the top row by $\{i(1),i(2),...,i(n)\}$ and the dots at the bottom by $\{j(1),j(2),...,j(n)\}$. Denote $\{1,2,...,n\}$ by $[n]$.

\begin{definition}[Pairs of Matchings] For $(\sigma_{1},\sigma_{2},\sigma,A)\in S_{n}\times S_{n}\times S_{n}\times[n]$, define $\Gamma(\sigma_{1},\sigma_{2},\sigma,A)$ to be the graph formed by the edges $\{\{i(r),j(\sigma_{2}\sigma(r))\},\{i(\sigma_{1}(r)),j(\sigma(r))\}\}_{r\in A}$ and the edges \\
$\{\{i(r),j(\sigma(r))\},\{i(\sigma_{1}(r)),j(\sigma_{2}\sigma(r))\}\}_{r\in A^{c}}$.
\end{definition}

\begin{definition}[Special Edges] For the graph $\Gamma(\sigma_{1},\sigma_{2},\sigma,A)$, we call the $2|A^{c}|=2(n-|A|)$ edges \\ $\{\{i(r),j(\sigma(r))\},\{i(\sigma_{1}(r)),j(\sigma_{2}\sigma(r))\}\}_{r\in A^{c}}$ special edges.
\end{definition}

\noindent Special edges are the key to our GOE/GSE duality. It somehow replaces the role of Euler characteristic in a map. We will also see connections to Brauer algebras later.

\begin{definition}[Length Function on Pairs of Perfect Matchings] Define the length function $\chi_{q}$ on the graph $\Gamma(\sigma_{1},\sigma_{2},\sigma,A)$ to be

$$\chi_{q}(\sigma_{1},\sigma_{2},\sigma,A)\coloneqq q^{n-\#\,\mathrm{cycle\ of}\ \Gamma(\sigma_{1},\sigma_{2},\sigma,A)}.$$

\end{definition}

\noindent Note that the number of cycles of $\Gamma$ makes sense since there are $2n$ edges in total and each dot is connected to precisely two edges. In fact, each cycle contains an even number of edges. By a straightforward calculation, one has
$$M_{q}^{(GUE)}(\sigma_{1},\sigma_{2})=\chi_{q}(\sigma_{1},\sigma_{2},e,[n]),\,\ M^{(GOE)}_{q}(\sigma_{1},\sigma_{2})=\frac{1}{2^{n}}\sum_{A\subset[n]}\chi_{q}(\sigma_{1},\sigma_{2},e,A).$$
By Dyson index duality (which will be proved later), 
$$M_{q}^{(GSE)}(\sigma_{1},\sigma_{2})=\frac{(-1)^{l(\sigma_{1}\sigma_{2}^{-1})}}{2^{n}}\sum_{A\subset[n]}\chi_{-q}(\sigma_{1},\sigma_{2},e,A).$$

\begin{example} For $\sigma_{1}=(13)(24)$ and $\sigma_{2}=(1234)$, 
$$M_{q}^{(GUE)}(\sigma_{1},\sigma_{2})=q^{3},\,\ M_{q}^{(GOE)}(\sigma_{1},\sigma_{2})=\frac{q^{2}+3q^{3}}{4},\,\ M_{q}^{(GSE)}(\sigma_{1},\sigma_{2})=\frac{-q^{2}+3q^{3}}{4}.$$

\end{example}

\begin{lemma}\label{basic} Fix $n\in\mathbb{N}$. For all $\sigma_{1},\sigma_{2},\sigma,g_{1},g_{2}\in S_{n}$ and $A\subset[n]$, \\
(1)(Extreme Cases)
\begin{equation*}
\begin{aligned}
\chi_{q}(\sigma_{1},\sigma_{2},\sigma,\emptyset)&=\chi_{q}(\sigma_{1}\sigma^{-1}\sigma_{2}\sigma), \\
\chi_{q}(\sigma_{1},\sigma_{2},\sigma,[n])&=\chi_{q}(\sigma_{1}\sigma^{-1}\sigma_{2}^{-1}\sigma). 
\end{aligned}
\end{equation*} 
(2)(Inversion-Complementation Duality)
\begin{equation*}
\begin{aligned}
\chi_{q}(\sigma_{1},\sigma_{2}^{-1},\sigma,A)&=\chi_{q}(\sigma_{1},\sigma_{2},\sigma,A^{c}), \\
\chi_{q}(\sigma_{1}^{-1},\sigma_{2},\sigma,A)&=\chi_{q}(\sigma_{1},\sigma_{2},\sigma,A^{c}). 
\end{aligned}
\end{equation*} 
(3)(Symmetry by Conjugation)
\begin{equation*}
\begin{aligned}
\chi_{q}(g_{1}^{-1}\sigma_{1} g_{1},\sigma_{2},\sigma,A)&=\chi_{q}(\sigma_{1},\sigma_{2},\sigma g_{1}^{-1},g_{1}(A)), \\
\chi_{q}(\sigma_{1},g_{2}^{-1}\sigma_{2} g_{2},\sigma,A)&=\chi_{q}(\sigma_{1},\sigma_{2},g_{2}\sigma,A).
\end{aligned}
\end{equation*} 
\end{lemma}

\begin{proof}
(1) Assume $A=\emptyset$. Since $\Gamma$ is a 2-regular bipartite graph, it suffices to consider either the top row or the bottom row. The top dot $i(r)$ connects with $j(\sigma_{2}\sigma(r))$ and $j(\sigma_{2}\sigma(r))$ connects with $i(\sigma_{1}\sigma^{-1}\sigma_{2}\sigma(r))$. Hence, $i(r)$ connects with $i(\sigma_{1}\sigma^{-1}\sigma_{2}\sigma(r))$ for all $r\in[n]$. There is only one route to go in a 2-regular graph if one fixes the orientation. This proves the number of cycles in the graph $\Gamma(\sigma_{1},\sigma_{2},\sigma,\emptyset)$ is equal to the number of cycles of $\sigma_{1}\sigma^{-1}\sigma_{2}\sigma\in S_{n}$. For $A=[n]$, the proof is similar. \\
(2) A bijection between the two graphs is relabelling the bottom dot $j(r)$ by $j(\sigma_{2}(r))$ for all $r\in[n]$. It does not change the number or even the size of each cycle. The proof for the second one is similar. \\
(3) A bijection between the two graphs is relabelling the top dot $i(r)$ by $i(g_{1}(r))$ for all $r\in[n]$. We omit the proof for the second identity.
\end{proof}

The above lemma about extreme cases of $A$ suggests that an operation of partial inverses which is compatible with $\chi_{q}$ might exist. Indeed, it is true.  

\begin{definition}[Partial Inverse] Let $A\subset[n]$, define $L_{A}:B_{n}\to B_{n}$ to be the partial inverse operator on $B_{n}$. If $\sigma\in B_{n}$, we can view $\sigma$ as a complete matching on $\{i(r),j(r)\}_{r=1}^{n}$. The complete matching or Brauer element $L_{A}(\sigma)$ is obtained from $\sigma$ by replacing $i(r)\leftrightarrow j(r)$ for all $r\in A$. We denote $L_{[n]}(b)$ by $b^{-1}$ for convenience. For more on Brauer algebras, we refer readers to \cite{hanlon1989decomposition}.
\end{definition}

\begin{lemma}[Self Adjointness of $L_{A}$]\label{parinv} For all $\alpha$, $\beta\in B_{n}(1/q)$,
$$\chi_{q}(\alpha L_{A}(\beta))=\chi_{q}(L_{A}(\alpha)\beta),\,\ \forall\,A\subset[n].$$
In particular, $A=[n]$ implies the tracial property $\chi_{q}(\alpha\beta)=\chi_{q}(\beta\alpha)$.
\end{lemma}

Before doing a proof, note that there are two ways to compute $\chi_{q}(b_{1}b_{2})$ for $b_{1}$, $b_{2}\in B_{n}(1/q)$. Either compute it directly by definition, or one draws $b_{1}$ and $b_{2}^{-1}$ together, it will form a graph of cycles and then subtract the number of cycles by $n$. Both approaches work. We adopt the second in the following proof. 

\begin{proof}
We construct an explicit bijection. The idea is that each cycle is of the form
$$\{\{a_{1},a_{2}\},\{a_{2},a_{3}\},...\{a_{k-1},a_{k}\},\{a_{k},a_{1}\}\},$$
where $a_{i}$ can be a dot at the top row $i(l)$ or bottom row $j(l)$. Replace $i(l)\leftrightarrow j(l)$ for $l\in A$. 
\end{proof}

\begin{lemma}[Symmetry under Conjugation] $\chi_{q}(\sigma^{-1}\beta\sigma)=\chi_{q}(\beta)$ for all $\sigma\in S_{n}$ and $\beta\in B_{n}$. 
\end{lemma}
\noindent Note that this identity does not hold in general if $\sigma\in B_{n}$. There are counterexamples for $n=3$.

Let's take some time describing how $\chi_{q}(\sigma_{1},\sigma_{2},e,A)$ works on a combinatorial level. Since the orientation on cycles matters in the Gaussian symplectic case, we will denote the directed edge $i(r_{1})\to j(r_{2})$ by $D_{r_{1},r_{2}}$ and the directed edge $j(r_{2})\to i(r_{1})$ by $D^{T}_{r_{1},r_{2}}$. Fix $A\subset[n]$. Assume $\Gamma(\sigma_{1},\sigma_{2},e,A)$ is described by the directed cycles $(D_{i^{(1)}_{1},j^{(1)}_{1}},D^{T}_{i^{(1)}_{2},j^{(1)}_{1}},D_{i^{(1)}_{2},j^{(1)}_{2}},D^{T}_{i^{(1)}_{3},j^{(1)}_{2}},...,D_{i^{(1)}_{R_{1}},j^{(1)}_{R_{1}}},D^{T}_{i^{(1)}_{1},j^{(1)}_{R_{1}}})$, \\ 
$(D_{i^{(2)}_{1},j^{(2)}_{1}},D^{T}_{i^{(2)}_{2},j^{(2)}_{1}},D_{i^{(2)}_{2},j^{(2)}_{2}},D^{T}_{i^{(2)}_{3},j^{(2)}_{2}},...,D_{i^{(2)}_{R_{2}},j^{(2)}_{R_{2}}},D^{T}_{i^{(2)}_{1},j^{(2)}_{R_{2}}})$,..., and so on. Let $\tilde{A}=A\cup\{r\}$. There are three cases going from $\Gamma(\sigma_{1},\sigma_{2},e,A)$ to $\Gamma(\sigma_{1},\sigma_{2},e,\tilde{A})$. \\
\textbf{Case 1}. $\{i(\sigma_{1}(r)),j(r)\}$ and $\{i(r),j(\sigma_{2}(r))\}$ are in the same cycle and there is an even number of edges in between. May assume $D_{\sigma_{1}(r),r}=D_{i_{1},j_{1}}$ and  $D^{T}_{r,\sigma_{2}(r)}=D^{T}_{i_{m+1},j_{m}}$. After replacing the edges \\ $\{\{i(r),j(\sigma_{2}(r))\},\{i(\sigma_{1}(r)),j(r)\}\}$ in $\Gamma(\sigma_{1},\sigma_{2},e,A)$ by $\{\{i(r),j(r)\},\{i(\sigma_{1}(r)),j(\sigma_{2}(r))\}\}$, the affected cycle is still a cycle in $\Gamma(\sigma_{1},\sigma_{2},e,\tilde{A})$ and becomes 
$$(D_{\sigma_{1}(r),\sigma_{2}(r)},(D^{T}_{i_{2},j_{1}},D_{i_{2},j_{2}},D^{T}_{i_{3},j_{2}},...,D^{T}_{i_{m},j_{m-1}},D_{i_{m},j_{m}})^{T},D^{T}_{r,r},D_{i_{m+1},j_{m+1}},...,D_{i_{R},j_{R}},D^{T}_{i_{1},j_{R}}),$$
where we use the convention $(X_{1},...,X_{n})^{T}=(X_{n}^{T},...,X_{1}^{T})$. The two matrices $D_{\sigma_{1}(r),\sigma_{2}(r)}$ and $D_{r,r}$ should be identified with the standard symplectic form $J$ for GSE. Since $JJ^{T}=I$, no extra $-1$ is introduced. We will explain why the transpose operation in the middle does not contribute a sign and why orientations do not matter in Lemma \ref{es}. \\
\textbf{Case 2}. $\{i(\sigma_{1}(r)),j(r)\}$ and $\{i(r),j(\sigma_{2}(r))\}$ are in the same cycle and there is an odd number of edges in between. May assume $D_{\sigma_{1}(r),r}=D_{i_{1},j_{1}}$ and  $D_{r,\sigma_{2}(r)}=D_{i_{m},j_{m}}$. Then the affected cycle breaks into two cycles. 
$$(D_{r,r},D^{T}_{i_{2},j_{1}},D_{i_{2},j_{2}},D^{T}_{i_{3},j_{2}},...,D^{T}_{i_{m},j_{m-1}}),\,\ (D_{\sigma_{1}(r),\sigma_{2}(r)},D^{T}_{i_{m+1},j_{m}},D_{i_{m+1},j_{m+1}},...,D_{i_{R},j_{R}},D^{T}_{i_{1},j_{R}}).$$
For GSE, $J^{2}=-I$ and thus an extra $-1$ is introduced. \\
\textbf{Case 3}. $\{i(\sigma_{1}(r)),j(r)\}$ and $\{i(r),j(\sigma_{2}(r))\}$ are in different cycles. May assume $D_{\sigma_{1}(r),r}=D_{i_{1},j_{1}}$ and  $D_{r,\sigma_{2}(r)}=D_{i'_{1},j'_{1}}$. Then the two directed cycles merge together and become
$$(D_{r,r},D^{T}_{i_{2},j_{1}},D_{i_{2},j_{2}},D^{T}_{i_{3},j_{2}},...,D_{i_{R},j_{R}},D^{T}_{i_{1},j_{R}},D_{\sigma_{1}(r),\sigma_{2}(r)},D^{T}_{i'_{2},j'_{1}},D_{i'_{2},j'_{2}},D^{T}_{i'_{3},j'_{2}},...,D_{i'_{R'},j'_{R'}},D^{T}_{i'_{1},j'_{R'}}).$$
For GSE, $J^{2}=-I$ and thus an extra $-1$ is introduced. In conclusion, there is a change of sign if and only if the number of cycles changes assuming the following lemma holds and the number of special edges between $D_{\sigma_{1}(r),r}$, $D_{r,\sigma_{2}(r)}$ is controlled which will be discussed in the proof.

\begin{lemma}\label{es} In each cycle of $\Gamma(\sigma_{1},\sigma_{2},e,A)$, there is an even number of special edges.
\end{lemma}

\begin{proof} Fix $\sigma_{1},\sigma_{2}\in S_{n}$, we proceed by induction on $|A|$ (the cardinality of $A$). We want to prove that each cycle contains an even number of special edges, an even number of special edges is between two non-special edges $(D_{r,\sigma_{2}(r)},D^{T}_{\sigma_{1}(r),r})$, and an odd number of special edges is between $(D_{r,\sigma_{2}(r)},D_{\sigma_{1}(r),r})$ whenever they are in the same cycle. For $|A|=0$, it is trivially true since there is no special edge and there is only $(D_{r,\sigma_{2}(r)},D^{T}_{\sigma_{1}(r),r})$ in each cycle. Assume the induction hypothesis holds for $|A|=n$ and $\tilde{A}=A\cup\{r_{0}\}$. Suppose we encounter case 1 described above, it is clear that only one cycle gets affected and the number of special edges is increased by $2$. We just need to prove the other induction hypothesis. Pick a pair of non-special edges, may assume one is $D^{T}(D)$ before $D^{T}_{r_{0},r_{0}}$ and the other is $D(D^{T})$ after $D^{T}_{r_{0},r_{0}}$ or vice versa. We only do the first. We want to prove there is an even number of special edges between them. It is because
$$a+b\in2\mathbb{Z}\,\land\, b+c\in2\mathbb{Z}+1\implies a+c+1\in2\mathbb{Z},$$
where $a$ is the number of special edges between $(D_{\sigma_{1}(r_{0}),r_{0}},D)$, $b$ is the number of special edges between $(D,D^{T}_{r_{0},\sigma_{2}(r_{0})})$, and $c$ is the number of special edges between $(D^{T}_{r_{0},\sigma_{2}(r_{0})},D)$. 
Now assume $D(D^{T})$ before $D^{T}_{r_{0},r_{0}}$ and the other is also $D(D^{T})$ after $D^{T}_{r_{0},r_{0}}$. We only do the first as before. Then there is an odd number of special edges in between the two $D$'s since 
$$a+b\in2\mathbb{Z}\,\land\, b+c\in2\mathbb{Z}\implies a+c+1\in2\mathbb{Z}+1.$$
Now assume we are in case $3$, it is clear that the two cycles merge together and become a cycle with an even number of special edges. It suffices to check the other hypothesis. May assume they merge together and it looks like
$$(D_{r_{0},r_{0}},...,D,...,D_{\sigma_{1}(r_{0}),\sigma_{2}(r_{0})},...,D^{T},...),$$
where $(D,D^{T})$ denotes a pair of non-special edges. Assume (for a contradiction) there is an odd number of special edges between them and flip the pair of special edges back into a pair of non-special edges (case 2), it becomes
 $$(D_{\sigma_{1}(r_{0}),r_{0}},...,D,...),\,\ (D_{r_{0},\sigma_{2}(r_{0})},...,D^{T},...).$$
By $a+b\in2\mathbb{Z}\,\land\,b+c\in2\mathbb{Z}\,\land\,a\in2\mathbb{Z}+1\implies c\in2\mathbb{Z}+1$, where $a$ is the number of special edges between $(D_{\sigma_{1}(r_{0}),r_{0}},D)$, $b$ is the number of special edges between $(D,D_{\sigma_{1}(r_{0}),\sigma_{2}(r_{0})})$, and $c$ is the number of special edges between $(D_{r_{0},\sigma_{2}(r_{0})},D^{T})$. It means there is an odd number of special edges between ($D_{r_{0},\sigma_{2}(r_{0})}$,$D^{T}$) before merging which is a contradiction to one of the induction hypotheses. For case $2$, it breaks into two cycles. The hypothesis that each cycle has an even number of special edges is because $1+(2\mathbb{Z}+1)=2\mathbb{Z}$ and the second hypothesis is vacuously true.
\end{proof}

By the previous lemma, we know each cycle contains an even number of special edges. If we change the orientation of any cycle, each special edges would contribute a factor of $-1$ because of $J^{T}=-J$. So $(-1)^{2n}=1$ implies orientations do not matter.

\begin{lemma} $\chi_{q}(\sigma_{1},\sigma_{2},e,A)=\chi_{q}(\sigma_{2}L_{A}(\sigma_{1}))$ for all $\sigma_{1},\sigma_{2}\in S_{n}$ and $A\subset[n]$.
\end{lemma}

\begin{proof} For any $A\subset[n]$, construct an explicit bijection as follows. \\
\noindent Case 1. $r\in A$ and $\sigma_{1}^{-1}(r)\in A$.
$$\{i(r),j(r)\},\,\{i(r),j(\sigma_{2}\sigma_{1}^{-1}(r))\}\leftrightarrow\{i(\sigma_{1}^{-1}(r)),j(r)\},\,\{i(\sigma_{1}^{-1}(r)),j(\sigma_{2}\sigma_{1}^{-1}(r))\}.$$  
\noindent Case 2. $r\in A$ and $\sigma_{1}^{-1}(r)\notin A$.
$$\{i(r),j(r)\},\,\{i(r),j(\sigma_{1}^{-1}(r))\}\leftrightarrow\{j(r),j(\sigma_{1}^{-1}(r))\}.$$
\noindent Case $2'$. $r\notin A$ and $\sigma^{-1}_{1}(r)\in A$.
$$\{i(r),j(\sigma_{2}(\sigma_{1}^{-1}(r)))\}\leftrightarrow\{i(\sigma_{1}^{-1}(r)),i(r)\},\,\{i(\sigma_{1}^{-1}(r)),j(\sigma_{2}(\sigma_{1}^{-1}(r)))\}.$$
For all the other edges, we use the identity map. In each cycle, the number of horizontal edges at the top row and at the bottom row are equal. Hence, case 2 and case $2'$ must happen simultaneously in a cycle. Therefore it gives a bijection of cycles between the two 2-regular graphs. The bijection preserves the size of each cycle. The reason for the equality between the number of horizontal edges at the top $(m)$ and bottom $(r)$ in a cycle of the pair $(L_{A}(\sigma_{1}),\sigma_{2}^{-1})$ is because the total number of edges is even would imply $m-r\in2\mathbb{Z}$, and there is an equal number of edges coming from $L_{A}(\sigma_{1})$ and $\sigma_{2}^{-1}$ in each cycle would imply $m=r$. This completes the proof. 
\end{proof}

\subsection{T-Duality and Jack Duality}

As seen in one of the main results, there is a Dyson index duality on $M^{(\beta)}_{q}$. We know $M^{(GOE)}_{q}$ and $M_{q}^{(GSE)}$ can be written as a sum over all $A\subset[n]$. In fact, the same duality holds for each subset $A$. 

\begin{definition}[Moments of Gaussian Ensembles] For all $\sigma_{1},\sigma_{2},\sigma\in S_{n}$ and all $A\subset[n]$, define
\begin{equation*}
\begin{aligned}
m^{(GUE)}_{q=\frac{1}{N}}(\sigma_{1},\sigma_{2},\sigma;n)=&\sum^{N}_{\substack{i(1),...,i(n)=1 \\ j(1),...,j(n)}}\prod_{r=1}^{n}\frac{\delta_{i(r),j(\sigma_{2}\sigma(r))}\delta_{i(\sigma_{1}(r)),j(\sigma(r))}}{N}, \\
m^{(GOE)}_{q=\frac{1}{N}}(\sigma_{1},\sigma_{2},\sigma;A,n)=&\sum^{N}_{\substack{i(1),...,i(n)=1 \\ j(1),...,j(n)}}\prod_{r\in A}\frac{\delta_{i(r),j(\sigma_{2}\sigma(r))}\delta_{i(\sigma_{1}(r)),j(\sigma(r))}}{N}\cdot\prod_{r\in A^{c}}\frac{\delta_{i(r),j(\sigma(r))}\delta_{i(\sigma_{1}(r)),j(\sigma_{2}\sigma(r))}}{N}, \\
m^{(GSE)}_{q=\frac{1}{2N}}(\sigma_{1},\sigma_{2},\sigma;A,n)=&\sum^{2N}_{\substack{i(1),...,i(n)=1 \\ j(1),...,j(n)}}\prod_{r\in A}\frac{\delta_{i(r),j(\sigma_{2}\sigma(r))}\delta_{i(\sigma_{1}(r)),j(\sigma(r))}}{2N}\cdot\prod_{r\in A^{c}}\frac{J_{i(r),j(\sigma(r))}J_{i(\sigma_{1}(r)),j(\sigma_{2}\sigma(r))}}{2N}.
\end{aligned}
\end{equation*}
\end{definition}
\noindent One can check $m_{q}^{(GOE)}(\sigma_{1},\sigma_{2},\sigma;A,n)=\chi_{q}(\sigma_{1},\sigma_{2},\sigma,A)$ and $m_{q}^{(GUE)}(\sigma_{1},\sigma_{2},\sigma;n)=\chi_{q}(\sigma_{1},\sigma_{2},\sigma,[n])$.

\begin{theorem}[T-Duality]\label{T} For all $\sigma_{1},\sigma_{2},\sigma\in S_{n}$, $q\in\mathbb{R}$, and $A\subset[n]$, \\
(1)(Self Duality of GUE) $m^{(GUE)}_{q}(\sigma_{1},\sigma_{2},\sigma;n)=(-1)^{l(\sigma_{1}\sigma^{-1}\sigma_{2}^{-1}\sigma)}m^{(GUE)}_{-q}(\sigma_{1},\sigma_{2},\sigma;n)$, \\
(2)(Duality between GOE and GSE) $m^{(GOE)}_{q}(\sigma_{1},\sigma_{2},\sigma;A,n)=(-1)^{l(\sigma_{1}\sigma^{-1}\sigma_{2}^{-1}\sigma)}m^{(GSE)}_{-q}(\sigma_{1},\sigma_{2},\sigma;A,n)$.
\end{theorem}

\begin{proof}
By Lemma \ref{basic}, $\chi_{q}(\sigma_{1},\sigma_{2},\sigma,A)=\chi_{q}(\sigma_{1},\sigma^{-1}\sigma_{2}\sigma,e,A)$. From the combinatorics of merging and splitting cycles of the graph $\Gamma(\sigma_{1},\sigma_{2},e,A)$, we have
$$m^{(GSE)}_{q}(\sigma_{1},\sigma_{2},e;A;n)=(-1)^{l(\sigma_{1}\sigma_{2}^{-1})}m^{(GOE)}_{-q}(\sigma_{1},\sigma_{2},e;A;n).$$
Hence,
\begin{equation*}
\begin{aligned}
m^{(GSE)}_{q}(\sigma_{1},\sigma_{2},\sigma;A;n)=m^{(GSE)}_{q}(\sigma_{1},\sigma^{-1}\sigma_{2}\sigma,e;A;n)=(-1)^{l(\sigma_{1}\sigma^{-1}\sigma_{2}^{-1}\sigma)}m^{(GOE)}_{-q}(\sigma_{1},\sigma_{2},\sigma;A;n).
\end{aligned}
\end{equation*}
For self duality of GUE, take $A=[n]$. This completes the proof.
\end{proof}

\begin{corollary}[Duality of $M^{(\beta)}$] For all $\sigma_{1},\sigma_{2}\in S_{n}$, \\
(1)(Self Duality of GUE)
$M^{(GUE)}_{q}(\sigma_{1},\sigma_{2};n)=(-1)^{l(\sigma_{1}\sigma^{-1}_{2})}M^{(GUE)}_{-q}(\sigma_{1},\sigma_{2};n)$, \\
(2)(Duality Between GOE/GSE) $M^{(GOE)}_{q}(\sigma_{1},\sigma_{2};n)=(-1)^{l(\sigma_{1}\sigma^{-1}_{2})}M^{(GSE)}_{-q}(\sigma_{1},\sigma_{2};n)$. 
\end{corollary}
\noindent Recall $\hat{M}_{q}^{(\beta)}(n)$ is the matrix averaging over sub-matrices of pairs of cycle types in $M_{q}^{(\beta)}(n)$. For $\sigma_{1}\in\lambda_{1}$ and $\sigma_{2}\in\lambda_{2}$, $(-1)^{l(\sigma_{1}\sigma_{2}^{-1})}=(-1)^{l(\sigma_{1})+l(\sigma_{2})}=(-1)^{l(\lambda_{1})+l(\lambda_{2})}$ by Lemma \ref{even}.
\begin{corollary}[Duality of $\hat{M}^{(\beta)}$] For all $\lambda_{1},\lambda_{2}\vdash n$, \\
(1)(Self Duality of GUE)
$\hat{M}^{(GUE)}_{q}(\lambda_{1},\lambda_{2};n)=(-1)^{l(\lambda_{1})+l(\lambda_{2})}\hat{M}^{(GUE)}_{-q}(\lambda_{1},\lambda_{2};n)$, \\
(2)(Duality Between GOE/GSE)
$\hat{M}^{(GOE)}_{q}(\lambda_{1},\lambda_{2};n)=(-1)^{l(\lambda_{1})+l(\lambda_{2})}\hat{M}^{(GSE)}_{-q}(\lambda_{1},\lambda_{2};n)$. 
\end{corollary}

\begin{remark}
(1) T-duality implies duality of $M^{(\beta)}$ and duality of $M^{(\beta)}$ implies duality of $\hat{M}^{(\beta)}$. \\
(2) Jack duality happens on $\hat{M}^{(\beta)}$, but we do not know how to define $M^{(\beta)}$ for general $\beta>0$.
\end{remark}

\begin{prop} For $\sigma_{1}$, $\sigma_{2}\in S_{n}$ and $F$, $G\in\mathcal{H}^{\otimes n}$, \\
(1) $\langle\sigma_{1}\otimes F,\sigma_{2}\otimes G\rangle_{q}^{(GOE)}=\sum_{A\subset[n]}\sum_{\sigma\in S_{n}}\chi_{q}(L_{A}(\sigma_{1})\sigma^{-1}\sigma_{2}\sigma)\langle F,U_{\sigma}G\rangle_{\mathcal{H}^{\otimes n}},$ \\
(2) $\langle\sigma_{1}\otimes F,\sigma_{2}\otimes G\rangle_{q}^{(GUE)}=\sum_{\sigma\in S_{n}}\chi_{q}(\sigma_{1}^{-1}\sigma^{-1}\sigma_{2}\sigma)\langle F,U_{\sigma}G\rangle_{\mathcal{H}^{\otimes n}},$ \\
(3) $\langle\sigma_{1}\otimes F,\sigma_{2}\otimes G\rangle_{q}^{(GSE)}=\sum_{A\subset[n]}\sum_{\sigma\in S_{n}}(-1)^{l(\sigma_{1}\sigma^{-1}\sigma_{2}\sigma)}\chi_{-q}(L_{A}(\sigma_{1})\sigma^{-1}\sigma_{2}\sigma)\langle F,U_{\sigma}G\rangle_{\mathcal{H}^{\otimes n}}.$ 
\end{prop}

\begin{proof} (1),(2) are just calculations. (3) follows from (2) and Theorem \ref{T}.
\end{proof}

\begin{definition} We will use a notation to simplify our argument.
$$x+c_{\alpha_{1},\alpha_{2}}(\lambda)=\prod_{(i,j)\in\lambda}(x+(j-1)\alpha_{1}-(i-1)\alpha_{2}).$$
If $\alpha_{2}=1$, we simply write $x+c_{\alpha_{1},1}(\lambda)=x+c_{\alpha_{1}}(\lambda)$.
\end{definition}

\begin{definition} Define the normalized block matrices $\hat{M}^{(n)}[\alpha](\lambda_{1},\lambda_{2};q)$ for $\lambda_{1}$, $\lambda_{2}\vdash n$ to be
\begin{equation*}
\begin{aligned}
&\hat{M}_{q}[\alpha](\lambda_{1},\lambda_{2};n)=\sum_{\lambda\vdash n}\frac{n!\alpha^{n}}{h^{(\alpha)}_{1}(\lambda)h^{(\alpha)}_{2}(\lambda)}q^{n}(\frac{1}{q}+c_{\alpha}(\lambda))\theta^{(\alpha)}_{\lambda}(\lambda_{1})\theta^{(\alpha)}_{\lambda}(\lambda_{2}).
\end{aligned}
\end{equation*}
\end{definition} 

\begin{lemma}\label{ydd} $\alpha^{|\lambda|}h_{1}^{(1/\alpha)}(\lambda)=h^{(\alpha)}_{2}(\lambda')$ and $\alpha^{|\lambda|}h_{2}^{(1/\alpha)}(\lambda)=h^{(\alpha)}_{1}(\lambda')$.
\end{lemma}

\begin{lemma}[Jack Duality]\label{jd} For all $\lambda_{1},\lambda_{2}\vdash n$,
$$\hat{M}_{q}[\alpha](\lambda_{1},\lambda_{2};n)=\frac{1}{(-\alpha)^{l(\lambda_{1})+l(\lambda_{2})}}\hat{M}_{-\alpha q}[1/\alpha](\lambda_{1},\lambda_{2};n).$$
\end{lemma}

\begin{proof} By Lemma \ref{ydd} and $\theta^{(1/\alpha)}_{\lambda}(\nu)=(-\alpha)^{l(\nu)}\theta^{(\alpha)}_{\lambda'}(\nu)$ from \cite{stanley1989some}, 
\begin{equation*}
\begin{aligned}
&\frac{1}{(-\alpha)^{l(\lambda_{1})+l(\lambda_{2})}}\hat{M}_{-\alpha q}[1/\alpha](\lambda_{1},\lambda_{2};n) \\
=&\frac{1}{(-\alpha)^{l(\lambda_{1})+l(\lambda_{2})}}\sum_{\lambda\vdash n}\frac{n!(1/\alpha)^{n}}{h^{(1/\alpha)}_{1}(\lambda)h^{(1/\alpha)}_{2}(\lambda)}(-\alpha q)^{n}(\frac{1}{-\alpha q}+c_{1/\alpha}(\lambda))\theta^{(1/\alpha)}_{\lambda}(\lambda_{1})\theta^{(1/\alpha)}_{\lambda}(\lambda_{2}) \\
=&\frac{1}{(-\alpha)^{l(\lambda_{1})+l(\lambda_{2})}}\sum_{\lambda\vdash n}\frac{n!(1/\alpha)^{n}}{(h^{(\alpha)}_{2}(\lambda')/\alpha^{n})(h^{(\alpha)}_{1}(\lambda')/\alpha^{n})}(q)^{n}(\frac{1}{q}+c_{\alpha}(\lambda'))\theta^{(\alpha)}_{\lambda'}(\lambda_{1})(-\alpha)^{l(\lambda_{1})}\theta^{(\alpha)}_{\lambda'}(\lambda_{2})(-\alpha)^{l(\lambda_{2})} \\
=&\sum_{\lambda\vdash n}\frac{n!\alpha^{n}}{h^{(\alpha)}_{2}(\lambda)h^{(\alpha)}_{1}(\lambda)}(q)^{n}(\frac{1}{q}+c_{\alpha}(\lambda))\theta^{(\alpha)}_{\lambda}(\lambda_{1})\theta^{(\alpha)}_{\lambda}(\lambda_{2})=\hat{M}_{q}[\alpha](\lambda_{1},\lambda_{2};n).
\end{aligned}
\end{equation*}
This completes the proof. 
\end{proof}

Jack duality is preserved under the change $(\alpha,q)\mapsto(\frac{1}{\alpha},-\alpha q)$ with a factor. It is a consequence of duality of hook length formula, duality of hook content formula, and Stanley duality. One can see that the proof of Dyson index duality of $M^{(\beta)}$ is somehow topological and slightly harder.

\subsection{Jack Character Expansion of Gaussian Ensembles}

\begin{theorem}\label{jce} For all $\lambda_{1}$, $\lambda_{2}\vdash n$ and $q\in\mathbb{R}$,
\begin{equation*}
\begin{aligned}
\hat{M}^{(GOE)}_{q}(\lambda_{1},\lambda_{2};n)&=\hat{M}_{q}[\alpha=2](\lambda_{1},\lambda_{2};n) \\
\hat{M}^{(GUE)}_{q}(\lambda_{1},\lambda_{2};n)&=\hat{M}_{q}[\alpha=1](\lambda_{1},\lambda_{2};n) \\
\hat{M}^{(GSE)}_{q}(\lambda_{1},\lambda_{2};n)&=\frac{1}{2^{l(\lambda_{1})+l(\lambda_{2})}}\hat{M}_{2q}[\alpha=\frac{1}{2}](\lambda_{1},\lambda_{2};n).
\end{aligned}
\end{equation*}
\end{theorem}

\begin{definition} Let $m_{0}(n)=\{\{2i-1,2i\}\}_{i=1}^{n}$ be the standard perfect matching. It is known that the stabilizer $\{\sigma\in S_{2n}\,:\,\sigma\cdot m_{0}(n)=m_{0}(n)\}=H_{n}$ is the hyperoctahedral group.
\end{definition}

\begin{definition}[Cycle Types on $S_{2n}/H_{n}$ and $B_{n}$] For $\sigma\in S_{2n}$, we say $\sigma$ has cycle type $\lambda\vdash n$ with respect to the hyperoctahedral group $H_{n}$ if the graph $m_{0}(n)\cup\sigma(m_{0}(n))$ has cycle type $(2\lambda_{1},2\lambda_{2},...,2\lambda_{l})$. Similarly, for $b\in B_{n}$ we say that $b$ has cycle type $\lambda$ if the graph $m_{0}(n)\cup b$ has cycle type $(2\lambda_{1},2\lambda_{2},...,2\lambda_{l})$. If $b\in B_{n}$ $(g\in S_{2n})$ has cycle type $\lambda$, we write $b\in\lambda$ $(g\in\lambda)$ by abuse of notation.
\end{definition}


\begin{definition} $\hat{H}_{\lambda}=\frac{1}{\#\{g\in S_{2n}\,:\,g\in\lambda\}}\sum_{\substack{g\in\lambda \\ g\in S_{2n}}}g$ and $\hat{B}_{\lambda}=\frac{1}{\#\{b\in B_{n}\,:\,b\in\lambda\}}\sum_{\substack{b\in\lambda \\ b\in B_{n}}}b$.
\end{definition}

\begin{definition} Fix $n\in\mathbb{N}$, $\chi_{q}(\hat{H}_{\lambda})\coloneqq q^{l(\lambda)}$ for $\lambda\vdash n$.
\end{definition}

\begin{lemma}\label{br} For all $b_{1}\in\lambda_{1}$ and $b_{2}\in\lambda_{2}$ in the Brauer algebra $B_{n}(1/q)$,
$$\chi_{q}(b_{1}\cdot\hat{B}_{\lambda_{2}})=\chi_{q}(\hat{B}_{\lambda_{1}}\cdot\hat{B}_{\lambda_{2}})=\chi_{q}(\hat{B}_{\lambda_{1}}\cdot b_{2}).$$
\end{lemma}

\begin{proof} This is due to Lemma \ref{parinv} and the fact that
$$l_{g}:\{b\in B_{n}\,|\,b\in\lambda\}\to\{b\in B_{n}\,|\,b\in\lambda\},\,b\mapsto g^{-1}bg$$
is a bijection for all $g\in S_{n}$. In fact, we prove something stronger: For $b_{1},b'_{1}\in\mu$,
$$\#|\{b\in\lambda\,:\,\mathrm{ctype}(b_{1},b)=\nu\}|=\#|\{b\in\lambda\,:\,\mathrm{ctype}(b'_{1},b)=\nu\}|.$$
\end{proof}

\begin{lemma}\label{bh} $\chi_{q}(\hat{B}_{\lambda_{1}}\cdot\hat{B}_{\lambda_{2}})=\chi_{q}(\hat{H}_{\lambda_{1}}\cdot\hat{H}_{\lambda_{2}})$ for all $\lambda_{1}$, $\lambda_{2}\vdash n$.
\end{lemma}

\noindent The subtlety here is that multiplication rules are different on two sides. On the left hand side, it is the multiplication rule in the Brauer algebra $B_{n}(1/q)$. On the right hand side, it is the multiplication rule in the symmetric group $S_{2n}$. The function $\chi_{q}$ captures the "isomorphism" between them.

\begin{proof} The symmetric group $S_{2n}$ has a natural action on $m_{0}(n)$ and $H_{n}\le S_{2n}$ is the stabilizer of it. The set $\Omega$ of all perfect matchings is naturally identified with $S_{2n}/H_{n}$ by 
$$gH_{n}\mapsto gm_{0}.$$
Thus right cosets are in bijection with Brauer diagrams. Now let $m,m'\in\Omega$. Superimpose the two matchings and form the graph $\Gamma(m,m')=m\cup m'$. This is a $2$-regular graph on $2n$ vertices, and hence decomposes into disjoint even cycles. If the connected components have sizes $(2\lambda_{1},2\lambda_{2},...,2\lambda_{l})$, then we say the pair $(m,m')$ has cycle type $\lambda=(\lambda_{1},\lambda_{2},...,\lambda_{l})\vdash n$. Equivalently, for $g\in S_{2n}$, the cycle type of $g$ is the partition $\lambda$ obtained from the pair $(m_{0},gm_{0})$. For each partition $\lambda\vdash n$, let 
$$D_{\lambda}\coloneqq\{g\in S_{2n}\,|\,\mathrm{ctype}(g)=\lambda\}.$$
Then $D_{\lambda}$ is an $H_{n}$-double coset, and the double cosets of $H_{n}$ in $S_{2n}$ are indexed by partitions $\lambda\vdash n$:
$$H_{n}\backslash S_{2n}/H_{n}\leftrightarrow\{\lambda\vdash n\}.$$
The double coset algebra is the (commutative) Hecke algebra, (see \cite{tout2014structure} for more),
$$\mathcal{H}(S_{2n},H_{n})=\mathbb{C}[\,H_{n}\backslash S_{2n}/H_{n}\,],$$
equivalent to the algebra of $H_{n}$ bi-invariant functions on $S_{2n}$ with convolution product. It is also naturally isomorphic to $\mathrm{End}_{S_{2n}}(\mathbb{C}[\,S_{2n}/H_{n}\,])$. Let $\hat{H}_{\lambda}=\frac{1}{|D_{\lambda}|}\sum_{g\in D_{\lambda}}g$ be the normalized average of the double coset $D_{\lambda}$. Its action on $\Omega$ can be described as follows. If $m=xm_{0}$, then
$$\hat{H}_{\lambda}\cdot m=\frac{1}{|D_{\lambda}|}\sum_{g\in D_{\lambda}}xgm_{0}.$$
Since each matching of type $\lambda$ relative to $m$ occurs with equal multiplicity, this is 
$$\frac{1}{r_{\lambda}}\sum_{\substack{m'\in\Omega \\ \mathrm{ctype(m,m')=\lambda}}}m',$$
where $r_{\lambda}=\#\{m'\in\Omega\,|\,\mathrm{ctype}(m,m')=\lambda\}$ is independent of $m$. Explicitly, $r_{\lambda}=\frac{2^{l(\lambda)}n!}{z_{\lambda}}$. Thus $\hat{H}_{\lambda}$ is the normalized adjacency operator of the relation
$$R_{\lambda}=\{(m,m')\in\Omega\times\Omega\,|\,\mathrm{ctype}(m,m')=\lambda\}.$$
Now consider the product $\hat{H}_{\lambda}\hat{H}_{\mu}$. Applying it to a matching $m\in\Omega$, we get
$$\hat{H}_{\lambda}\hat{H}_{\mu}\cdot m=\frac{1}{r_{\lambda}r_{\mu}}\sum_{\substack{m'\in\Omega \\ \mathrm{ctype}(m,m')=\lambda}}\sum_{\substack{m''\in\Omega \\ \mathrm{ctype}(m',m'')=\mu}}m''.$$
Equivalently, the coefficient of a fixed matching $m''$ is 
$$\frac{1}{r_{\lambda}r_{\mu}}\#\{m'\in\Omega\,|\,\mathrm{ctype}(m,m')=\lambda,\,\mathrm{ctype}(m',m'')=\mu\}.$$
This is the precise sense in which multiplication in the double coset algebra is the concatenation of matchings. Thus the product of double coset operators is the composition of the relations $R_{\lambda}$ and $R_{\mu}$. Equivalently, if $A_{\lambda}$ denotes the un-normalized adjacency matrix of the relation $R_{\lambda}$, then
$$(A_{\lambda}A_{\mu})_{m,m''}=\#\{m'\in\Omega\,|\,(m,m')\in R_{\lambda},\,(m',m'')\in R_{\mu}\}.$$
In other words, 
$$A_{\lambda}A_{\mu}=\sum_{\nu\vdash n}p^{\nu}_{\lambda\mu}A_{\nu},$$
where $p^{\nu}_{\lambda\mu}$ is the number of intermediate matchings $m'$ with $\mathrm{ctype}(m,m'')=\nu$. Hence,
\begin{equation*}
\begin{aligned}
\chi_{q}(\hat{B}_{\lambda}\hat{B}_{\mu})=&\chi_{q}(b^{-1}\hat{B}_{\mu})\quad(\text{Lemma } \ref{br}) \\
=&\sum_{\nu\vdash n}\#\{(b_{2},b^{-1}b_{2})\in B_{n}\times B_{n}\,|\,b_{2}\in\mu,\,b^{-1}b_{2}\in\nu\}\frac{q^{l(\nu)}}{r_{\mu}} \\
=&\sum_{\nu\vdash n}\#\{(\xi\xi_{2},\xi_{2})\in B_{n}\times B_{n}\,|\,\xi\xi_{2}\in\mu,\,\xi_{2}\in\nu\}\frac{q^{l(\nu)}}{r_{\mu}} \\
=&\sum_{\nu\vdash n}\#\{(\xi_{1},\xi_{2})\in\Omega\times\Omega\,|\,\xi_{1}\in\lambda,\,\mathrm{ctype}\,\Gamma(\xi_{1},\xi_{2})=\mu,\,\xi_{2}\in\nu\}\frac{q^{l(\nu)}}{r_{\lambda}r_{\mu}}\quad(\text{Lemma } \ref{br}) \\
=&\sum_{\nu\vdash n}p^{\nu}_{\lambda\mu}r_{\nu}\frac{\chi_{q}(\hat{H}_{\nu})}{r_{\lambda}r_{\mu}}=\chi_{q}(\hat{H}_{\lambda}\hat{H}_{\mu}),
\end{aligned}
\end{equation*}
where we have made the identification that $\xi=b\in\lambda$ in $S_{n}$ and $\xi_{2}=b^{-1}b_{2}$ in the third equality, we have also used $\chi_{q}(b_{1}b_{2})=q^{l(\mathrm{ctype}\,\Gamma(b_{1},b_{2}^{-1}))}$ in the fourth equality, and the fact that $p_{\lambda\mu}^{\nu}$ is independent of $\xi_{2}\in\nu$ in the fifth equality. This completes the proof. Note that $\hat{H}_{\lambda}\hat{H}_{\mu}=\sum_{\nu\vdash n}\frac{p^{\nu}_{\lambda\mu}r_{\nu}}{r_{\lambda}r_{\mu}}\hat{H}_{\nu}$ and the Brauer algebra used here is $B_{n}(\delta)$ with $\delta=\frac{1}{q}$ in order to apply Lemma \ref{br}.
\end{proof}

With the identification between $\hat{B}_{\lambda}$ and $\hat{H}_{\lambda}$, we are able to take advantage of the well-established representation theory of symmetric groups to study Brauer algebras and Gaussian ensembles.

\begin{lemma}[Macdonald \cite{macdonald1998symmetric}, Isaacs \cite{isaacs1994character}] For $\lambda\vdash n$, \\
(1) $\hat{\chi}^{\lambda}(\hat{C}_{\mu}\hat{C}_{\nu})=\hat{\chi}^{\lambda}(\hat{C}_{\mu})\hat{\chi}^{\lambda}(\hat{C}_{\nu})$, \\
(2) $\chi^{2\lambda}(\hat{H}_{\mu}\hat{H}_{\nu})=\chi^{2\lambda}(\hat{H}_{\mu})\chi^{2\lambda}(\hat{H}_{\nu})$, \\
where $\hat{C}_{\mu}=\frac{z_{\mu}}{n!}\sum_{\sigma\in\mu}\sigma$ and $\hat{H}_{\mu}=\hat{H}_{n}g\hat{H}_{n}$ with $\hat{H}_{n}=\frac{1}{|H_{n}|}\sum_{\eta\in H_{n}}\eta$, $g\in D_{\mu}$, and $\hat{\chi}^{\lambda}=\frac{1}{d_{\lambda}}\chi^{\lambda}$.
\end{lemma}

\begin{proof} (1) Since $\hat{C}_{\mu},\hat{C}_{\nu}\in\mathcal{Z}(\mathbb{C}[\,S_{n}\,])$ lie in the center, we know from Schur's lemma that
$$\rho_{\lambda}(\hat{C}_{\mu})=\hat{\chi}^{\lambda}(\hat{C}_{\mu})I_{d_{\lambda}}.$$
Hence, 
$$\hat{\chi}^{\lambda}(\hat{C}_{\mu}\hat{C}_{\nu})=\frac{1}{d_{\lambda}}\mathrm{Tr}(\rho_{\lambda}(\hat{C}_{\mu}\hat{C}_{\nu}))=\frac{1}{d_{\lambda}}\mathrm{Tr}(\hat{\chi}^{\lambda}(\hat{C}_{\mu})\hat{\chi}^{\lambda}(\hat{C}_{\nu})I_{d_{\lambda}})=\hat{\chi}^{\lambda}(\hat{C}_{\mu})\hat{\chi}^{\lambda}(\hat{C}_{\nu}).$$
(2) From representation theory of Gelfand pairs, we know that $\rho_{2\lambda}(\hat{H}_{\mu})=\rho_{2\lambda}(h_{1}\hat{H}_{\mu}h_{2})$ for all $h_{1},h_{2}\in H_{n}$. In particular, $\rho_{2\lambda}(\hat{H}_{\mu})v_{\lambda}$ is $H_{n}$-invariant. Since the invariant subspace is one-dimensional, there exists a scalar $c^{\lambda}_{\mu}$ such that
$$\rho_{2\lambda}(\hat{H}_{\mu})v_{\lambda}=c^{\lambda}_{\mu}v_{\lambda}.$$
Taking inner product with $v_{\lambda}$ on both sides,
$$c^{\lambda}_{\mu}=\langle \rho_{2\lambda}(\hat{H}_{\mu}) v_{\lambda},v_{\lambda}\rangle=\chi^{2\lambda}(\hat{H}_{\mu}).$$
Hence,
\begin{equation*}
\begin{aligned}
\chi^{2\lambda}(\hat{H}_{\mu}\hat{H}_{\nu})&=\langle \rho_{2\lambda}(\hat{H}_{\mu})\rho_{2\lambda}(\hat{H}_{\nu})v_{\lambda},v_{\lambda}\rangle=\chi^{2\lambda}(\hat{H}_{\mu})\chi^{2\lambda}(\hat{H}_{\nu}).
\end{aligned}
\end{equation*}
\end{proof}

\begin{lemma}[Cauchy Identity for Jack Characters]\label{cij}
$$q^{l(\nu)}=\sum_{\lambda_{n}\vdash n}\frac{n!\alpha^{n}}{h^{(\alpha)}_{1}(\lambda_{n})h^{(\alpha)}_{2}(\lambda_{n})}q^{n}(\frac{1}{q}+c_{\alpha}(\lambda_{n}))\theta^{(\alpha)}_{\lambda_{n}}(\nu),\,\forall\,\nu\vdash n.$$
\end{lemma}

\begin{proof}
By the Cauchy identity for Jack polynomials,
$$\sum_{d=0}^{\infty}t^{d}\sum_{\lambda\vdash d}\frac{J^{(\alpha)}_{\lambda}(p)J^{(\alpha)}_{\lambda}(q)}{h^{(\alpha)}_{1}(\lambda)h^{(\alpha)}_{2}(\lambda)}=\exp\left(\sum_{k=1}^{\infty}\frac{t^{k}p_{k}q_{k}}{k\alpha}\right).$$
Set $t=1$ and $q_{k}=\alpha N$ for all $k\in\mathbb{N}$, we get
$$\sum_{\lambda}\frac{J^{(\alpha)}_{\lambda}(p)(\alpha N+c_{\alpha}(\lambda))}{h^{(\alpha)}_{1}(\lambda)h^{(\alpha)}_{2}(\lambda)}=\exp\left(N\sum_{k=1}^{\infty}\frac{p_{k}}{k}\right).$$
Now compare the coefficients of $p_{\nu}$ with $\nu\vdash n$ on both sides,
$$\sum_{\lambda\vdash n}\frac{(\alpha N+c_{\alpha}(\lambda))}{h^{(\alpha)}_{1}(\lambda)h^{(\alpha)}_{2}(\lambda)}J_{\lambda}^{(\alpha)}(\nu)\cdot\frac{n!}{z_{\nu}}\alpha^{l(\nu)}=\frac{N^{n-l(\nu)}}{z_{\nu}}.$$
By setting $\alpha N=\frac{1}{q}$ and cancelling $z_{\nu}$, the proof is completed.
\end{proof}

\begin{remark} The length function here is different from the classical Coxeter length function, and thus, $\sigma\mapsto q^{(\sigma)}$ is not necessarily positive definite on $S_{n}$ for $q\in[-1,1]$. However, we are still able to give a necessary and sufficient condition in the next section. 
\end{remark}

\begin{proof}[Proof of Theorem \ref{jce}] We are ready to prove one of the main theorems. By definition,
\begin{equation*}
\begin{aligned}
\hat{M}^{(GOE)}_{q}(\lambda_{1},\lambda_{2};n)&=\frac{z_{\lambda_{1}}z_{\lambda_{2}}}{n!^{2}}\sum_{\substack{\sigma_{i}\in\lambda_{i}\subset S_{n} \\ i=1,2}}M^{(GOE)}_{q}(\sigma_{1},\sigma_{2};n) \\
&=\frac{z_{\lambda_{1}}z_{\lambda_{2}}}{n!^{2}2^{n}}\sum_{\substack{\sigma_{i}\in\lambda_{i}\subset S_{n} \\ i=1,2}}\sum_{A\subset[n]}\chi_{q}(L_{A}(\sigma_{1})\sigma_{2}) \\
&=\frac{z_{\lambda_{1}}z_{\lambda_{2}}}{n!^{2}2^{n}}\chi_{q}\left(\frac{2^{n}}{2^{l(\lambda_{1})}}\sum_{\substack{\sigma_{1}\in\lambda_{1}\\ \sigma_{1}\in B_{n}(1/q)}}\sigma_{1}\cdot\sum_{\substack{\sigma_{2}\in\lambda_{2}\\\sigma_{2}\in S_{n}}}\sigma_{2}\right)=\chi_{q}(\hat{B}_{\lambda_{1}}\cdot\hat{S}_{\lambda_{2}}) \\
&=\chi_{q}(\hat{B}_{\lambda_{1}}\cdot\hat{B}_{\lambda_{2}})=\chi_{q}(\hat{H}_{\lambda_{1}}\cdot\hat{H}_{\lambda_{2}})\quad(\text{Lemma }\ref{br}\text{ and Lemma }\ref{bh}) \\
&=\sum_{\hat{H}_{\lambda_{1}}\cdot\hat{H}_{\lambda_{2}}=\sum_{\lambda\vdash n}f_{\lambda}\hat{H}_{\lambda}}f_{\lambda}q^{l(\lambda)} \\
&=\sum_{\hat{H}_{\lambda_{1}}\cdot\hat{H}_{\lambda_{2}}=\sum_{\lambda\vdash n}f_{\lambda}\hat{H}_{\lambda}}f_{\lambda}\sum_{\nu\vdash n}\frac{n!2^{n}}{h^{(2)}_{1}(\nu)h^{(2)}_{2}(\nu)}q^{n}(\frac{1}{q}+c_{2}(\nu))\chi^{2\nu}(\hat{H}_{\lambda}) \\
&=\sum_{\nu\vdash n}\frac{n!2^{n}}{h^{(2)}_{1}(\nu)h^{(2)}_{2}(\nu)}q^{n}(\frac{1}{q}+c_{2}(\nu))\chi^{2\nu}(\hat{H}_{\lambda_{1}})\chi^{2\nu}(\hat{H}_{\lambda_{2}})=\hat{M}_{q}[\alpha=2](\lambda_{1},\lambda_{2};n).
\end{aligned}
\end{equation*}

\noindent The proof for GUE is similar as GOE, we omit it. To prove the GSE case, 
\begin{equation*}
\begin{aligned}
\hat{M}^{(GSE)}_{q}(\lambda_{1},\lambda_{2};n)&=(-1)^{l(\lambda_{1})+l(\lambda_{2})}\hat{M}^{(GOE)}_{-q}(\lambda_{1},\lambda_{2};n)\quad(\text{Dyson Index Duality}) \\
&=(-1)^{l(\lambda_{1})+l(\lambda_{2})}\hat{M}_{-q}[\alpha=2](\lambda_{1},\lambda_{2};n)\quad(\text{Theorem }\ref{jce}\text{ for GOE}) \\
&=\frac{(-1)^{l(\lambda_{1})+l(\lambda_{2})}}{(-2)^{l(\lambda_{1})+l(\lambda_{2})}}\hat{M}_{(-2)(-q)}[\alpha=1/2](\lambda_{1},\lambda_{2};n)\quad(\text{Jack Duality}) \\
&=\frac{1}{2^{l(\lambda_{1})+l(\lambda_{2})}}\hat{M}_{2q}[\alpha=1/2](\lambda_{1},\lambda_{2};n).
\end{aligned}
\end{equation*}
\end{proof}

\begin{example} $\hat{M}_{q}^{(GOE)}((2,2,1),(4,1))=\hat{M}_{q}^{(GOE)}((4,1),(2,2,1))=\frac{2q+5q^{2}+29q^{3}+24q^{4}}{60}$. This means that if you randomly pick two elements in the Brauer algebra $B_{5}(1/q)$ with cycle types $(4,1)$ and $(2,2,1)$, multiply them together, the probability you get $(1,2,3,4,5)$ cycle(s) is $(\frac{24}{60},\frac{29}{60},\frac{5}{60},\frac{2}{60},0)$ respectively. One can check that $\left.\frac{2q+5q^{2}+29q^{3}+24q^{4}}{60}\right|_{q=\frac{-1}{2}}=(\frac{-1}{2})^{2+3}=(\frac{-1}{2})^{l(2,2,1)+l(4,1)}$.
\end{example}

\begin{remark} To compute $\hat{M}^{(\beta)}$, there are three ways to do it. Namely, matchings, Brauer algebras, or Jack characters. Computing $M^{(GOE)}$ and $M^{(GSE)}$ is much harder than $M^{(GUE)}$; however, it turns out $\hat{M}^{(\beta)}$ has no essential difference with the help of Jack duality and representation theory. 
\end{remark}

\subsection{Rank of $M^{(\beta)}$, $\hat{M}^{(\beta)}$ and $\beta$-Signed Representations}

\begin{lemma}\label{bts} Let $A=A^{T}\in M_{n}(\mathbb{R})$ be positive definite, the condensed matrix $\hat{A}=\hat{A}^{T}\in M_{m}(\mathbb{R})$ is positive definite. Here $\hat{A}$ is obtained from $A$ by averaging over all sub-matrices of $A$ on $[n]=\sqcup_{l=1}^{m} I_{l}$.

\end{lemma}

\begin{proof}
Write $x=(x_{1},...,x_{n})=(y_{1},...,y_{m})=(\frac{\hat{y}_{1}}{|I_{1}|},...,\frac{\hat{y}_{m}}{|I_{m}|})$, where $y_{i}$ appears $I_{i}$ times. It is clear that 
$$0\le x^{T}Ax=\sum_{i,j=1}^{n}x_{i}A_{ij}x_{j}=\sum_{i,j=1}^{m}\sum_{i\in I_{i},J\in I_{j}}x_{i}A_{ij}x_{j}=\sum_{i,j=1}^{m}\sum_{i\in I_{i},J\in I_{j}}y_{i}A_{ij}y_{j}=\sum_{i,j=1}^{m}|I_{i}|y_{i}|I_{j}|y_{j}\hat{A}_{ij}=\hat{y}^{T}\hat{A}\hat{y}.$$
Since $\hat{y}$ is arbitrary, we conclude that $\hat{A}$ is positive definite.
\end{proof}

Later we will apply $(A,\hat{A})$ to $(\chi_{q}(b_{1}b_{2}^{-1}),M_{q}^{(GOE)})$ and $(M_{q}^{(GOE)},\hat{M}_{q}^{(GOE)})$. Before that, a direct consequence on rank of $\hat{M}^{(\beta)}$ follows from the Jack character expansion of $\hat{M}^{(\beta)}$.

\begin{corollary} 
(1) for $1\le k\le n-1$ and $q=\frac{1}{k}$, $\mathrm{supp}(\hat{M}^{(GUE)}_{q})=\{\lambda\vdash n\,|\,\lambda_{k+1}=0\}$, \\
(2) for $1\le k\le n-1$ and $q=\frac{-1}{k}$, $\mathrm{supp}(\hat{M}^{(GUE)}_{q})=\{\lambda\vdash n\,|\,\lambda'_{k+1}=0\}$, \\
(3) for $q\in(-\frac{1}{n-1},\frac{1}{n-1})$, $\mathrm{supp}(\hat{M}^{(GUE)}_{q})=\{\lambda\vdash n\}$, \\
(4) otherwise, $\mathrm{supp}(\hat{M}^{(GUE)}_{q})=\{\lambda\vdash n\}$. 
\end{corollary}

\begin{proof} First observe that if $q\notin(-\frac{1}{n-1},\frac{1}{n-1})\cup\{\frac{\pm1}{l}\,|\,l=1,2,...,n-1\}$, then $\hat{M}_{q}^{(GUE)}$ clearly has full rank. If $q\in(-\frac{1}{n-1},\frac{1}{n-1})$, $\hat{M}_{q}^{(GUE)}$ also has full rank because all hook contents of $\lambda$ is of the form $1+cq$ with $|c|\le n-1$, $c\in\mathbb{Z}$. If $q=\frac{1}{l}$ for some $l\in[n-1]$, then $1-lq=0$. Hence, the supporting Young diagram cannot have more than or equal to $l+1$ rows, equivalently, $\lambda_{l+1}=0$. If $q=\frac{-1}{l}$ for some $l\in[n-1]$, the proof is similar and the supporting Young diagram cannot have more than or equal to $l+1$ columns, i.e., $\lambda'_{l+1}=0$.
\end{proof}

\begin{remark}\label{gue} In fact, we can say a bit more for the GUE case. The matrix $M^{(GUE)}_{q}(n)$ has eigenvalues $q^{n}(\frac{1}{q}+c_{1}(\lambda))$ with multiplicity $d_{\lambda}^{2}$ for every $\lambda\vdash n$.
\begin{lemma}[Orthogonality Relations for Group Characters, \cite{isaacs1994character}]\label{orgc} For all $\sigma_{1}$, $\sigma_{2}\in S_{n}$,
$$\sum_{\sigma\in S_{n}}\chi^{\lambda}(\sigma_{1}\sigma^{-1})\chi^{\mu}(\sigma\sigma_{2}^{-1})=\delta_{\lambda,\mu}\frac{n!}{d_{\lambda}}\chi^{\lambda}(\sigma_{1}\sigma_{2}^{-1}),\,\ d_{\lambda}=\chi^{\lambda}(e).$$
\end{lemma}
\begin{proof}[Proof of Remark \ref{gue}] Recall that $M_{q}^{(GUE)}(\sigma_{1},\sigma_{2};n)=\chi_{q}(\sigma_{1}\sigma_{2}^{-1})$. By Schur-Weyl duality \cite{levy2008schur},
$$\chi_{q}(\sigma_{1}\sigma_{2}^{-1})=\sum_{\lambda\vdash n}q^{n}(\frac{1}{q}+c_{1}(\lambda))\frac{d_{\lambda}}{n!}\chi^{\lambda}(\sigma_{1}\sigma_{2}^{-1}),$$
where $d_{\lambda}=\chi^{\lambda}(e)$ is the dimension of the irreducible representation of $S_{n}$ indexed by $\lambda$. Define $P_{\lambda}(\sigma_{1},\sigma_{2})=\frac{d_{\lambda}}{n!}\chi^{\lambda}(\sigma_{1}\sigma_{2}^{-1})$, we know from orthogonality relations of group characters that
$$P_{\lambda}P_{\mu}=\delta_{\lambda,\mu}P_{\lambda}.$$
In other words, they are orthogonal projections. Moreover, 
$$M^{(GUE)}_{q}(n)=\sum_{\lambda\vdash n}q^{n}(\frac{1}{q}+c_{1}(\lambda))P_{\lambda}.$$
Since $\mathrm{Tr}(P_{\lambda})=d_{\lambda}^{2}$, this completes the proof.
\end{proof}
\end{remark}

\begin{remark}\label{goe} One can define another canonical matrix $\chi_{q}(\sigma_{1}\sigma_{2}^{-1})$ for $\sigma_{1},\sigma_{2}\in B_{n}(1/q)$. Then $M_{q}^{(GUE)}$ is a submatrix of it. In this case, the eigenvalues are $q^{n}(\frac{1}{q}+c_{2}(\lambda))$ with multiplicity $d_{2\lambda}$ for every $\lambda\vdash n$ as shown in \cite{hanlon1989decomposition}. 
\end{remark}

\begin{corollary} 
(1) for $1\le k\le n-1$ and $q=\frac{1}{k}$, $\mathrm{supp}(\hat{M}^{(GOE)}_{q})=\{\lambda\vdash n\,|\,\lambda_{k+1}=0\}$, \\
(2) for $1\le k\le n-1$ and $q=\frac{-1}{2k}$, $\mathrm{supp}(\hat{M}^{(GOE)}_{q})=\{\lambda\vdash n\,|\,\lambda'_{k+1}=0\}$, \\
(3) for $1\le k\le n-1$ and $q=\frac{-1}{2k-1}$, $\mathrm{supp}(\hat{M}^{(GOE)}_{q})=\{\lambda\vdash n\,|\,\lambda'_{k+1}\le1\}$, \\
(4) for $q\in(-\frac{1}{2(n-1)},\frac{1}{n-1})$, $\mathrm{supp}(\hat{M}^{(GOE)}_{q})=\{\lambda\vdash n\}$, \\
(5) otherwise, $\mathrm{supp}(\hat{M}^{(GOE)}_{q})=\{\lambda\vdash n\}$. 
\end{corollary}

\begin{proof}
For (1)(2)(4)(5), the proof is essentially the same as in the GUE case. We will only do (2). For $q=\frac{-1}{2l-1}$ with $l\in[n-1]$, $1+(2l-1)q=0$. It happens in the box $\{(2t,l+t)\}_{t\ge1}$. As long the box $(2,l+1)$ is not touched, we have $1+(2l-1)q\neq0$. Equivalently,
$$\lambda_{2}\le l\iff \lambda'_{l+1}\le1 \iff 1+(2l-1)q\neq0.$$
This completes the proof.
\end{proof}

\begin{corollary} 
(1) for $1\le k\le n-1$ and $q=\frac{1}{2k}$, $\mathrm{supp}(\hat{M}^{(GSE)}_{q})=\{\lambda\vdash n\,|\,\lambda_{k+1}=0\}$, \\
(2) for $1\le k\le n-1$ and $q=\frac{1}{2k-1}$, $\mathrm{supp}(\hat{M}^{(GSE)}_{q})=\{\lambda\vdash n\,|\,\lambda_{k+1}\le1\}$, \\
(3) for $1\le k\le n-1$ and $q=\frac{-1}{k}$, $\mathrm{supp}(\hat{M}^{(GSE)}_{q})=\{\lambda\vdash n\,|\,\lambda'_{k+1}=0\}$, \\
(4) for $q\in(-\frac{1}{n-1},\frac{1}{2(n-1)})$, $\mathrm{supp}(\hat{M}^{(GSE)}_{q})=\{\lambda\vdash n\}$, \\
(5) otherwise, $\mathrm{supp}(\hat{M}^{(GSE)}_{q})=\{\lambda\vdash n\}$. 
\end{corollary}
\noindent The set of $q$ for which $\hat{M}_{q}^{(\beta)}$ has full rank contains the open interval in the middle as we expected. A subtlety is the eigenvalues of $\hat{M}^{(\beta)}$ are not computable in general. It is worth noting $M_{q}^{(\beta=1)}$ or $M_{q}^{(\beta=4)}$ may not have full rank. For example, if $n=3$, $\mathrm{rank}(M_{q}^{(\beta=1)})\le 5$ and $\mathrm{rank}(M_{q}^{(\beta=4)})\le 5$ for all $q\in\mathbb{R}$. A possible reason is $M^{(GOE)}_{q}$ and $M^{(GSE)}_{q}$ do not distinguish $\sigma$ or $\sigma^{-1}$ to some extent. One might hope to work with the bigger matrices indexed by the Brauer algebra $B_{n}(1/q)$.

\begin{proof}[Proof of Corollary \ref{pdge}] By Lemma \ref{bts}, Remark \ref{gue}, \ref{goe}, and duality of $M^{(\beta)}$, $M_{q}^{(\beta)}\ge0$ for $q\in\mathcal{Z}_{n}^{(\beta)}$. For $\beta\in\{1,2,4\}$, we proceed by induction. Suppose $q\notin\mathcal{Z}_{n}^{(\beta)}$, then either $q>0$ or $q<0$. W.L.O.G. assume $q>0$, then $q\in(\frac{1}{j_{0}},\frac{1}{j_{0}-1})$ for $\beta=1,2$ and $q\in(\frac{1}{2j_{0}},\frac{1}{2(j_{0}-1)})$ for $\beta=4$, for some $j_{0}\in\{1,...,n-1\}$. Taking inner product of $\hat{M}^{(\beta)}_{q}$ with the Jack character $\theta^{(2/\beta)}_{(n-j_{0},1^{j_{0}})}$, it gives
$$\langle\theta_{\mu^{(n)}_{j_{0}}}^{(2/\beta)},\hat{M}^{(\beta)}_{q}\theta_{\mu^{(n)}_{j_{0}}}^{(2/\beta)}\rangle_{2/\beta}<0,\,\ \mu_{j_{0}}^{(n)}=(n-j_{0},1^{j_{0}}).$$
For those values of $q$, $M^{(\beta)}_{q}\ngeq0$ again by Lemma \ref{bts}. This completes the proof.
\end{proof}

\begin{prop}[$\beta$-Variants of the Signed Representation of $S_{n}$] For all $\sigma_{1},\sigma_{2}\in S_{n}$, \\
(1) $M_{\frac{-1}{2}}^{(GOE)}(\sigma_{1},\sigma_{2};n)=(\frac{-1}{2})^{l(\sigma_{1})+l(\sigma_{2})}$, \\
(2) $M_{-1}^{(GUE)}(\sigma_{1},\sigma_{2};n)=(-1)^{l(\sigma_{1})+l(\sigma_{2})}$, \\
(3) $M_{\frac{1}{2}}^{(GSE)}(\sigma_{1},\sigma_{2};n)=(\frac{1}{2})^{l(\sigma_{1})+l(\sigma_{2})}$. \\
In particular, $M^{(\beta)}_{q}\ge0$ has rank $1$ at those values of $q$.
\end{prop}

\begin{proof} We will only do (1). Let's first prove that for a transposition $\sigma_{1}\in S_{n}$ and any $\sigma_{2}\in B_{n}(1/q)$, 
$$\frac{1}{2^{n}}\sum_{A\subset[n]}\chi_{\frac{-1}{2}}(L_{A}(\sigma_{1})\sigma_{2})=(\frac{-1}{2})^{1+l(\sigma_{2})}.$$
By Lemma \ref{parinv}, may assume $\sigma_{2}\in S_{n}$. It is clear that $l(\sigma_{1}\sigma_{2})=l(\sigma_{2})\pm1$. Denote $b_{1}$ by the Brauer counterpart of $\sigma_{1}$. If $l(\sigma_{1}\sigma_{2})=l(\sigma_{2})+1$, then $l(b_{1}\sigma_{2})=l(\sigma_{2})+1$. If $l(\sigma_{1}\sigma_{2})=l(\sigma_{2})-1$, then $l(b_{1}\sigma_{2})=l(\sigma_{2})$. Since $q=\frac{1}{2}(1+\frac{1}{q})=\frac{-1}{2}$ if $q=\frac{-1}{2}$, this completes the proof for the special case. For general $\sigma_{1}\in S_{n}$, we consider the case $\sigma_{1}=(1,2,3,...,m)$ first. Observe that
$$\frac{1}{2^{n}}\sum_{A\subset[n]}L_{A}(\sigma_{1})=\frac{1}{2^{m}}\left(L(1,2)L(2,3)\cdots L(m-1,m)+L(m-1,m)\cdots L(2,3)L(1,2)\right),$$
where $L(a,b)\coloneqq(a,b)+L_{a}(a,b)$ for $1\le a<b\le n$. By induction, we conclude that 
$$\frac{1}{2^{n}}\sum_{A\subset[n]}\chi_{\frac{-1}{2}}(L_{A}(\sigma_{1})\sigma_{2})=(\frac{-1}{2})^{m-1+l(\sigma_{2})}=(\frac{-1}{2})^{l(\sigma_{1})+l(\sigma_{2})}.$$
The proof for $\sigma_{1}\in S_{n}$ with multiple cycles is similar and we conclude the proof.
\end{proof}

\begin{example} For $\gamma_{n}=(1,2,3,...,n)\in S_{n}$,
\begin{equation*}
\begin{aligned}
M^{(\beta=1)}_{q}(n)(\gamma_{n},\gamma_{n})=\frac{1}{2^{n}}\left[\sum_{i=0}^{n-1}\binom{n}{i}q^{i}+q^{n-2+(n\bmod 2)}\right].
\end{aligned}
\end{equation*}
One can check that for all $n\in\mathbb{N}$,
\begin{equation*}
\begin{aligned}
M^{(GOE)}_{-\frac{1}{2}}(n)(\gamma_{n},\gamma_{n})=\frac{1}{2^{n}}\left[\sum_{i=0}^{n-1}\binom{n}{i}(\frac{-1}{2})^{i}+(\frac{-1}{2})^{n-2+(n\bmod 2)}\right]
=\frac{1}{2^{2n-2}}=(\frac{-1}{2})^{^{2l(\gamma_{n})}},
\end{aligned}
\end{equation*}
as we expected from $M^{(\beta=1)}_{-\frac{1}{2}}(n)(\sigma_{1},\sigma_{2})=(\frac{-1}{2})^{^{l(\sigma_{1})+l(\sigma_{2})}}$ by the previous proposition and $l(\gamma_{n})=n-1$.
\end{example}

\begin{remark} For $2^{n}M^{(GOE)}_{q}(\sigma_{1},\sigma_{2};n)$, it must be a polynomial in $q$ with positive integer coefficients summing to $2^{n}$. By taking $q=\frac{-1}{2}$, one excludes lots of possibilities. For example, $2^{n}M^{(GOE)}_{q}(\sigma_{1},\sigma_{2};3)\neq4+4q^{2}$ for all $\sigma_{1},\sigma_{2}\in S_{3}$ since $\left.\frac{4+4q^{2}}{8}\right|_{q=\frac{-1}{2}}=\frac{5}{8}$ which is not a power of $\frac{-1}{2}$.

\end{remark}

\section{Jack Polynomials}

\begin{definition} For a Young diagram $\lambda\vdash n$, sometimes we write $\lambda=\lambda_{n}$ to emphasize the number of boxes which is helpful for growth processes. Define $\{\lambda_{n}\,:\,\lambda_{n+1}\downarrow\lambda_{n}\}=\{\lambda_{n}\vdash n\,:\,|\lambda_{n+1}\backslash\lambda_{n}|=1\}$ for $\lambda_{n+1}\vdash n+1$ and $\{\lambda_{n+1}\,:\,\lambda_{n}\uparrow\lambda_{n+1}\}=\{\lambda_{n+1}\vdash n+1\,:\,|\lambda_{n+1}\backslash\lambda_{n}|=1\}$ for $\lambda_{n}\vdash n$.
\end{definition}

\noindent The following fundamental result is due to Macdonald \cite{macdonald1998symmetric}. 

\begin{theorem}[Macdonald]\label{mac} There are unique symmetric functions $J^{(\alpha)}_{\lambda}$, where $\lambda$ ranges over all partitions of all non-negative integers, satisfying the following three conditions: \\
• (Orthogonality) $\langle J^{(\alpha)}_{\lambda},J^{(\alpha)}_{\mu}\rangle_{\alpha}=0$ if $\lambda\neq \mu$, where $\langle p_{\lambda},p_{\mu}\rangle_{\alpha}=\delta_{\lambda,\mu}z_{\lambda}\alpha^{|\lambda|-l(\lambda)}$. \\
• (Triangularity) Write $J^{(\alpha)}_{\lambda}=\sum_{\mu}v_{\lambda,\mu}(\alpha)m_{\mu}$. Then $v_{\lambda,\mu}(\alpha)=0$ unless $\mu\le\lambda$. \\
• (Normalization) If $|\lambda|=n$, then the coefficient $v_{\lambda,(1^{n})}$ of $x_{1}x_{2}\cdots x_{n}$ in $J^{(\alpha)}_{\lambda}$ is $n!$.
\end{theorem}

\noindent In short, Jack functions $J^{(\alpha)}$ are symmetric polynomials indexed by Young diagrams which form a basis of symmetric polynomials. For people familiar with representation theory, $J^{(\alpha)}$ can be viewed as a one-parameter generalization of Schur polynomials $s=J^{(1)}$ or zonal polynomials $J^{(2)}$ (see \cite{james1961zonal}).  

\begin{definition} Define a deformed inner product on the group algebra $\mathbb{C}[S_{n}]$ as follows
$$\langle f,g\rangle_{\alpha}=n!\alpha^{n}\sum_{\sigma\in S_{n}}f(\sigma)\overline{g(\sigma)}\alpha^{l(\sigma)}.$$
\end{definition}
\noindent It is well-known that $\langle J^{(\alpha)}_{\lambda},J^{(\alpha)}_{\mu}\rangle_{\alpha}=\langle \theta^{(\alpha)}_{\lambda},\theta^{(\alpha)}_{\mu}\rangle_{\alpha}=\delta_{\lambda,\mu}h^{(\alpha)}_{1}(\lambda)h^{(\alpha)}_{2}(\mu)$. The two interpretations between Jack polynomials and Jack characters have no essential difference. For example,
\begin{equation*}
\begin{aligned}
J^{(\alpha)}_{(3)}&=p_{1}^{3}+3\alpha p_{1}p_{2}+2\alpha^{2}p_{3},& \theta^{(\alpha)}_{(3)}&=(1,1,1), \\
J^{(\alpha)}_{(2,1)}&=p_{1}^{3}+(\alpha-1)p_{1}p_{2}-\alpha p_{3},& \theta^{(\alpha)}_{(2,1)}&=(1,\frac{\alpha-1}{3\alpha},\frac{-1}{2\alpha}), \\
J^{(\alpha)}_{(1,1,1)}&=p_{1}^{3}-3p_{1}p_{2}+2p_{3},& \theta^{(\alpha)}_{(1,1,1)}&=(1,\frac{-1}{\alpha}.\frac{1}{\alpha^{2}}).
\end{aligned}
\end{equation*}

\noindent The idea of Jack characters is introduced in \cite{dolkega2014jack} to imitate irreducible (normalized) characters of the symmetric group. Their main purpose is to study the limit shape of growth processes of Young diagrams and thus our normalizations are different.

\begin{remark} It is a fact that $\theta^{(\alpha)}_{(n)}(\lambda)=1$ and $\theta^{(\alpha)}_{(1^{n})}(\lambda)=(\frac{-1}{\alpha})^{l(\lambda)}$ for all $\lambda\vdash n$ and all $n\in\mathbb{N}$ (see \cite{stanley1989some}).
\end{remark}

\subsection{Jack Extreme Characters}

The set of normalized block character which is Jack positive is clearly compact and convex. By Krein-Milman theorem, the set has extreme points and it is unique. The point is how to find them. We will answer the question in this section. The constructive definition of Jack extreme characters is interesting itself and the same pattern has appeared in \cite{Alexandersson2018SomeCO}. The system of polynomials $\{\prod_{k=1}^{N-j-1}(x+\alpha k)\prod_{l=1}^{j}(x-l)\}_{j=0}^{N-1}$ is linearly independent for $\alpha>0$. It can be proved by induction on $N$. Therefore it makes sense to make the following definition.

\begin{definition}[Jack Extreme Characters]\label{jec} For $\alpha>0$, define the Jack extreme (normalized) characters $\tau^{(n)}_{j}[\alpha]$ and Jack extreme probabilities $p_{j}^{(n)}[\alpha]$ to be
$$q^{l(\sigma)}=\sum_{j=0}^{n-1}p_{j}^{(n)}[\alpha]\left(\prod_{k=1}^{n-j-1}(1+\alpha kq)\right)\left(\prod_{l=1}^{j}(1-lq)\right)\tau_{j}^{(n)}[\alpha](\sigma),\,\ \sigma\in S_{n}.$$
\end{definition} 

\begin{definition}\label{jebp} For all $\lambda\vdash n$, define $\pi^{(\alpha)}(\lambda\to\mu_{j}^{(n)})$ as follows
$$\sum_{j=0}^{n-1}x\left(\prod_{k=1}^{n-j-1}(x+\alpha k)\right)\left(\prod_{l=1}^{j}(x-l)\right)\pi^{(\alpha)}(\lambda\to\mu^{(n)}_{j})=x+c_{\alpha}(\lambda),$$
where $\mu^{(n)}_{j}=(n-j,1^{j})$ is a hook diagram for $j\in\{0,1,...,n-1\}$.
\end{definition}

\noindent It is clear from definition that $\pi^{(\alpha)}(\lambda\to\mu_{j}^{(n)})\ge0$ for all $j\in\{0,1,...,n-1\}$ and $\lambda\vdash n$.

\begin{lemma}[Jack Extreme Measure and Jack-Plancherel Measure]\quad \\
(1) $\sum_{j=0}^{n-1}p^{(n)}_{j}[\alpha]=1$, \\
(2) $\sum_{\lambda\vdash n}\frac{n!\alpha^{n}}{h^{(\alpha)}_{1}(\lambda)h^{(\alpha)}_{2}(\lambda)}=1$. 
\end{lemma}

\begin{proof} (1) is by setting $\sigma=e$, $q=0$ in Definition \ref{jec}, (2) is due to Lemma \ref{cij}.
\end{proof}

Even if Jack extreme characters are not characters of symmetric groups or anything, one can still talk about the restriction rules on them in a natural way. It generalizes Proposition 6.2 in \cite{gnedin2013block}.

\begin{prop} For $n\ge2$ and $j\in\{0,1,...,n-1\}$,
$$\mathrm{Res}^{S_{n}}_{S_{n-1}}(p_{j}^{(n)}[\alpha]\tau^{(n)}_{j}[\alpha])=\frac{\alpha(n-j)}{j+\alpha(n-j)}p_{j-1}^{(n-1)}[\alpha]\tau^{(n-1)}_{j-1}[\alpha]+\frac{j+1}{j+1+\alpha(n-j-1)}p_{j}^{(n-1)}[\alpha]\tau^{(n-1)}_{j}[\alpha].$$
\end{prop}

\begin{proof} For $n=2$, it is clearly true since $\tau^{(n)}_{j}[\alpha]$ are normalized characters. We proceed by induction. Suppose the formula holds for $n-1$, we would like to prove it holds for $n$ as well. It suffices to prove for all $\sigma\in S_{n-1}$, the following equality holds.
\begin{equation*}
\begin{small}
\begin{aligned}
q^{l(\sigma)}=&\sum_{j=0}^{n-1}\left(\prod_{k=1}^{n-j-1}(1+\alpha kq)\right)\left(\prod_{l=1}^{j}(1-lq)\right)\mathrm{Res}^{S_{n}}_{S_{n-1}}(p_{j}^{(n)}[\alpha]\tau^{(n)}_{j}[\alpha])(\sigma) \\
=&\sum_{j=0}^{n-1}\left(\frac{\alpha(n-j)}{j+\alpha(n-j)}p_{j-1}^{(n-1)}[\alpha]\tau^{(n-1)}_{j-1}[\alpha](\sigma)+\frac{j+1}{j+1+\alpha(n-j-1)}p_{j}^{(n-1)}[\alpha]\tau^{(n-1)}_{j}[\alpha](\sigma)\right)\left(\prod_{k=1}^{n-j-1}(1+\alpha kq)\right)\left(\prod_{l=1}^{j}(1-lq)\right) \\
=&\sum_{j=0}^{n-2}\frac{\alpha(n-j-1)}{j+1+\alpha(n-j-1)}p_{j}^{(n-1)}[\alpha]\tau_{j}^{(n-1)}[\alpha](\sigma)\left(\prod_{k=1}^{n-j-2}(1+\alpha kq)\right)\left(\prod_{l=1}^{j+1}(1-lq)\right) \\
+&\sum_{j=0}^{n-2}\frac{j+1}{j+1+\alpha(n-j-1)}p_{j}^{(n-1)}[\alpha]\tau_{j}^{(n-1)}[\alpha](\sigma)\left(\prod_{k=1}^{n-j-1}(1+\alpha kq)\right)\left(\prod_{l=1}^{j}(1-lq)\right) \\
=&\sum_{j=0}^{n-2}p_{j}^{(n-1)}[\alpha]\tau_{j}^{(n-1)}[\alpha](\sigma)\left(\prod_{k=1}^{n-j-2}(1+\alpha kq)\right)\left(\prod_{l=1}^{j}(1-lq)\right)\cdot\frac{\alpha(n-j-1)(1-(j+1)q)+(j+1)(1+\alpha(n-j-1)q)}{j+1+\alpha(n-j-1)} \\
=&\sum_{j=0}^{n-2}p_{j}^{(n-1)}[\alpha]\tau_{j}^{(n-1)}[\alpha](\sigma)\left(\prod_{k=1}^{n-j-2}(1+\alpha kq)\right)\left(\prod_{l=1}^{j}(1-lq)\right),
\end{aligned}
\end{small}
\end{equation*}
where we have used the induction hypothesis and 
$$1=\frac{\alpha(n-j-1)}{j+1+\alpha(n-j-1)}(1-(j+1)q)+\frac{j+1}{j+1+\alpha(n-j-1)}(1+\alpha(n-j-1)q).$$
\end{proof}

\begin{corollary} $p_{0}^{(1)}[\alpha]=1$ and $p_{j}^{(n)}[\alpha]=\frac{\alpha(n-j)}{j+\alpha(n-j)}p_{j-1}^{(n-1)}[\alpha]+\frac{j+1}{j+1+\alpha(n-j-1)}p_{j}^{(n-1)}[\alpha],\,\ \forall\,n\ge2,\,\ 0\le j\le n-1$,
where $p^{(n)}_{-1}=p^{(n)}_{n}=0$ by convention.
\end{corollary}
\noindent In particular, the corollary implies $p_{j}^{(n)}[\alpha]>0$ for all $0\le j\le n-1$ and $\alpha>0$.
\subsection{Jack Positivity of Jack Extreme Characters}

\begin{prop} For all $j\in[n]$ and $n\in\mathbb{N}$,
\begin{equation*}
\begin{aligned}
p^{(n)}_{j}[\alpha]\tau^{(n)}_{j}[\alpha]
=\sum_{\lambda\vdash n} \frac{n!\alpha^{n}}{h^{(\alpha)}_{1}(\lambda)h^{(\alpha)}_{2}(\lambda)}\pi^{(\alpha)}(\lambda\to\mu_{j}^{(n)})\theta^{(\alpha)}_{\lambda}.
\end{aligned}
\end{equation*}
\end{prop}

\begin{proof} This is a direct consequence of Definition \ref{jec}, Definition \ref{jebp}, and Lemma \ref{cij}.
\end{proof}
\noindent Since the quantities $\pi^{(\alpha)}(\lambda\to\mu_{j}^{(n)})\ge0$ and $p^{(n)}_{j}[\alpha]>0$, it follows that $\tau_{j}^{(n)}[\alpha]$ is Jack positive.

\begin{prop} $\mathrm{supp}(\tau_{j}^{(n)}[\alpha])=\{\lambda\vdash n\,|\,\lambda'_{1}\le j+1\le n-\lambda_{1}+1\}$ for all $j$ and all $\alpha>0$.
\end{prop} 

\noindent Note that $\mu'_{1}=n-\mu_{1}+1$ for any hook diagram $\mu$, it lies in the support of one and only one $\tau_{j}^{(n)}[\alpha]$. More precisely, if $\mu$ is a hook diagram, then $\mu\in\tau_{\mu'_{1}-1}^{(|\mu|)}[\alpha]$. As an application, Proposition \ref{ep} follows.

\begin{prop}\label{ep} Let $f:S_{n}\to\mathbb{C}$ be a $J^{(\alpha)}$-positive normalized block function, $f\in\mathrm{conv}(\{\tau^{(n)}_{j}[\alpha]\}_{j=0}^{n-1})$.
\end{prop}

\noindent Since we have proved that $\tau_{j}^{(n)}[\alpha]$ is $J^{(\alpha)}$-positive, they deserve the name "Jack extreme characters". 

\subsection{Jack Extreme Probabilities and Eulerian Numbers}
Since a classical extreme character comes from a representation of the symmetric group with dimension being the Eulerian number, it is natural to suspect $p_{j}^{(n)}[\alpha]$ has something to do with it too. The answer is a yes! In fact, we have found a mysterious integer sequence which seems to possess asymptotic equidistribution property and also a $q$-series analogous to the $q$-hook length formula.   

\begin{definition}[Gaussian Variants of Eulerian Numbers] (1)(GUE Variant) $a_{j}^{(n)}[1]=n!p_{j}^{(n)}[1]$, \\
(2)(GOE Variant) $a_{j}^{(n)}[2]=(2n-1)!!2^{n-1-j}p_{j}^{(n)}[2]$, \\
(3)(GSE Variant) $a_{j}^{(n)}[1/2]=(2n-1)!!2^{j}p_{j}^{(n)}[1/2]$.
\end{definition}
\noindent It is clear that $a_{j}^{(n)}[1]=\left\langle n\atop j\right\rangle$ is the classical Eulerian number and $a_{j}^{(n)}[2]=a_{n-1-j}^{(n)}[1/2]$. We conjecture that $a_{j}^{(n)}[2]\in\mathbb{N}$ which is non-trivial. We will denote $a_{j}^{(n)}[2]$ by $a_{j}^{(n)}$ if no ambiguity.

\begin{example}
The following table is a short list of $a^{(n)}_{j}$'s.
\begin{scriptsize}
\begin{center}
\begin{tabular}{ |c|c|c|c|c|c|c|c|c|c|c| } 
\hline
\diagbox[dir = NW]{n}{j} & 0 & 1 & 2 & 3 & 4 & 5 & 6 & 7 & 8 & 9  \\
\hline
1 & 1 & & & & & & & & &  \\ 
\hline
2 & 2 & 2 & & & & & & & &  \\ 
\hline
3 & 4 & 18 & 5 & & & & & & &  \\ 
\hline
4 & 8 & 108 & 126 & 14 & & & & & &  \\
\hline
5 & 16 & 550 & 1701 & 816 & 42 & & & & &  \\
\hline
6 & 32 & 2580 & 17314 & 21450 & 5148 & 132 & & & &  \\
\hline
7 & 64 & 11564 & 150722 & 386776 & 241670 & 32318 & 429 & & &  \\
\hline 
8 & 128 & 50456 & 1192140 & 5606860 & 7163260 & 2559024 & 203918 & 1430 & &  \\
\hline
9 & 256 & 216486 & 8857085 & 70679744 & 161756700 & 118442128 & 26163748 & 1299480 & 4862 & \\
\hline
10 & 512 & 918660 & 63050778 & 810044898 & 3056104552 & 3977832856 & 1821293640 & 262356104 & 8381204 & 16796  \\
\hline
\end{tabular}
\end{center}
\end{scriptsize}
\end{example}

\begin{prop} (1) $\sum_{j=0}^{n-1}a^{(n)}_{j}=n^{n}$, \\
(2) $\sum_{j=0}^{n-1}2^{j+1}a^{(n)}_{j}=\frac{(2n)!}{n!}$. 
\end{prop}

\begin{proof} (1) is proved by setting $q=\frac{1}{2n}$ and (2) is proved by setting $q=0$ in Definition \ref{jec}.
\end{proof}

\begin{prop} (1) $a^{(n)}_{0}=2^{n-1}$, \\
(2) $a^{(n)}_{1}=n\left(\binom{2n-1}{n}-2^{n-1}\right)$, \\
(3) $a^{(n)}_{n-2}=\frac{6}{(n+1)(n+2)}\binom{2n}{n}2^{n}-(n+3)C_{n}$, \\
(4) $a^{(n)}_{n-1}=C_{n}$, where $C_{n}$ is the $n$-th Catalan number.
\end{prop}

\begin{proof} Set $q=(1,\frac{1}{2},\frac{-1}{4},\frac{-1}{2})$ in Definition \ref{jec} respectively. It also proves $a_{0}^{(n)},a_{1}^{(n)},a_{n-2}^{(n)},a_{n-1}^{(n)}\in\mathbb{N}$.
\end{proof}

\begin{remark} We suspect a unifying model for the spin combinatorics $2^{n-1}$ and the Catalan combinatorics $C_{n}$. They have some common features. For example, \\
(1)(Self-Reproducing) $2^{n-1}=1+\sum_{i=0}^{n-2}2^{i}$, $C_{n}=\sum_{i=1}^{n}C_{i-1}C_{n-i}$. \\
(2)(Symmetric Decomposition) $2^{n-1}=\sum_{j=0}^{n-1}\binom{n-1}{j}$, $C_{n}=\sum_{j=1}^{n}\frac{1}{n}\binom{n}{j}\binom{n}{j-1}$.

\end{remark}

\begin{remark} It is well-known that $C_{n}$ is rarely an odd number. Since $\sum_{j=0}^{n-1}a_{j}^{(n)}=n^{n}$, it is clear $a_{j}^{(n)}$ must be odd for some $j$ whenever $n$ is odd. It looks like $a_{j}^{(n)}$ is rarely odd as well. A combinatorial description of $a_{j}^{(n)}$ is the following formula which does not guarantee the integrality of $a_{j}^{(n)}$ however. Let $d_{w}(\sigma)$ be the number of descents of $\sigma\in S_{n}$ after $\{w,w+1,...,n\}$ being deleted.
\end{remark}

\begin{prop} For $j=0,1,...,n-1$,
$$a_{j}^{(n)}=\sum_{\substack{\sigma\in S_{n}\\ \mathrm{des}(\sigma)=j}}\prod_{w=2}^{n}\frac{2(2w-1)}{2w-1-d_{w}(\sigma)}.$$
\end{prop}

\begin{corollary} For all $n\in\mathbb{N}$, $n!\le \frac{n^{n}}{2^{n-1}}\le (2n-1)!!\le n^{n}$.
\end{corollary}

\begin{prop}[Integrality of $a_{j}^{(n)}$] For $j=0,1,...,n-1$,
$$a_{j}^{(n)}=\sum_{r=1}^{n-j}(-1)^{n-j-r}\frac{r^{n}S(n,r)}{2}\left(\binom{n+r}{n-j-r}+2\binom{n+r}{n-j-r-1}\right),$$
where $S(n,r)=\frac{(2n)!(2r)!}{n!r!(n+r)!}$ is the super Catalan number.
\end{prop}

\noindent Since $S(n,r)\in2\mathbb{N}$ whenever $(n,r)\neq(0,0)$ (see \cite{gessel1992super}), it proves $a_{j}^{(n)}\in\mathbb{N}$.

\begin{proof} Recall $a_{j}^{(n)}=2(2n-1)(\frac{n-j}{2n-j}a_{j-1}^{(n-1)}+\frac{j+1}{2n-j-1}a_{j}^{(n-1)})$. We claim that
$$a_{j}^{(n)}=\frac{(2n-1)!}{(n-1)!}(2n+1-j)\sum_{r=1}^{n-j}\frac{(-1)^{n-j-r}r^{n}(2r)!}{r!(n-j-r)!(2r+j+1)!}.$$
It is immediate $a_{0}^{(1)}=1$, $a_{n}^{(n)}=0$ follows from empty sum and $a_{-1}^{(n)}=0$ follows from 
$$\sum_{r=0}^{n+1}(-1)^{n+1-r}\binom{n+1}{r}r^{n}=\left.\frac{d^{n}}{dx^{n}}(e^{x}-1)^{n+1}\right|_{x=0}=0.$$
The expression in the claim satisfies the recurrence relation because of
$$\frac{r(2n+1-j)}{2r+j+1}=-\frac{(j+1)(n-j-r)}{2r+j+1}+(n-j).$$
Starting from the explicit formula we have just verified, we will show that every summand, including the prefactor, is an integer. It comes from
\begin{equation*}
\begin{aligned}
\frac{(2n-1)!(2r)!(2n+1-j)}{(n-1)!r!(n-j-r)!(2r+j+1)!}&=\frac{1}{2}\frac{(2n)!(2r)!(2n+1-j)}{n!r!(n-j-r)!(2r+j+1)!} \\
&=\frac{S(n,r)}{2}\frac{(n+r)!(2n+1-j)}{(n-j-r)!(2r+j+1)!} \\
&=\frac{S(n,r)}{2}\frac{(n+r)!}{(n-j-r)!(2r+j+1)!}\left((2r+j+1)+2(n-j-r)\right) \\
&=\frac{S(n,r)}{2}\left(\binom{n+r}{n-j-r}+2\binom{n+r}{n-j-r-1}\right).
\end{aligned}
\end{equation*} 
This concludes the proof.
\end{proof}

\begin{corollary}[Integral Representation of $a_{j}^{(n)}$] For $j=0,1,...,n-1$,
$$a_{j}^{(n)}=\frac{(2n-1)!(2n+1-j)}{(n-1)!j!}\sum_{r=1}^{n-j}\stirling{n}{r}\frac{(-1)^{n-j-r}}{(n-j-r)!}\int_{0}^{1}t^{2r}(1-t)^{n-r}(1+t)^{n-j-r}\,dt,$$
where $\stirling{n}{r}$ is the Stirling number of the second kind.
\end{corollary}

\noindent In the next proposition, we will try to justify the weak asymmetry of $a_{j}^{n}$. Define a sequence of random variables $X^{(GOE)}_{n}$ with the distribution $\mathbb{P}(X_{n}=j)=\frac{a_{j}^{(n)}}{n^{n}}$ for $j=0,1,...,n-1$.

\begin{prop}[Weak Asymmetry] $\lim_{n\to\infty}\frac{\mathbb{E}[\,X_{n}\,]}{n}=2-\frac{4}{e}\approx52.85\%$.
\end{prop}
\noindent Observe that $X^{(GOE)}$ is slightly biased ($\approx3\%$) toward the Catalan side.
\begin{proof} Define $W_{n,j}(q)=\frac{n^{n}}{(2n-1)!!}\prod_{k=1}^{n-j-1}(\frac{1}{2}+kq)\prod_{l=1}^{j}(1-lq)$ and $L_{n,j}(q)=\ln W_{n,j}(q)$ for $j=0,1,...,n-1$. Then $W_{n,j}(\frac{1}{2n})=1$ for all $j$. Moreover,
$$\mathbb{E}[\,W_{n,X_{n}}(q)\,]=\sum_{j=0}^{n-1}\frac{a_{j}^{(n)}}{n^{n}}W_{n,j}(q)=1,\,\ \forall\,q\in\mathbb{R}.$$
In other words, $\mathbb{E}[\,e^{L_{n,X_{n}}(q)}\,]=1$. By taking first order and second order derivatives, we have
\begin{equation*}
\begin{aligned}
\mathbb{E}[\,L_{n,X_{n}}(q_{0})\,]&=0, \\
\mathbb{E}[\,(L'_{n,X_{n}}(q_{0}))^{2}\,]&=-\mathbb{E}[\,L''_{n,X_{n}}(q)\,],
\end{aligned}
\end{equation*}
where $q_{0}=\frac{1}{2n}$. Observe that
\begin{equation*}
\begin{aligned}
L'_{n,j}(q_{0})&=\sum_{k=1}^{n-j-1}\frac{2k}{1+\frac{k}{n}}-\sum_{l=1}^{j}\frac{l}{1-\frac{l}{2n}}, \\
-L''_{n,j}(q_{0})&=\sum_{k=1}^{n-j-1}\frac{4k^{2}}{(1+\frac{k}{n})^{2}}+\sum_{l=1}^{j}\frac{l^{2}}{(1-\frac{l}{2n})^{2}}.
\end{aligned}
\end{equation*}
Define the discrete function
$$g_{n}(x)=\frac{1}{n^{2}}L'_{n,nx}(q_{0})=\frac{1}{n}\sum_{k=1}^{n(1-x)-1}\frac{2k/n}{1+k/n}-\frac{1}{n}\sum_{l=1}^{nx}\frac{l/n}{1-l/(2n)},\,\ x=0,\frac{1}{n},...,\frac{n-1}{n}.$$
Note that $0\le-L''_{n,j}(q_{0})\le 8n^{3}$. Combined with $\mathbb{E}[\,L_{n,X_{n}}'(q_{0})^{2}\,]=-\mathbb{E}[\,L_{n,X_{n}}''(q_{0})\,]$ and $L'_{n,nx}(q_{0})=n^{2}g_{n}(x)$, this gives
$$\mathbb{E}\left[\,g_{n}(X_{n}/n)^{2}\,\right]=\frac{1}{n^{4}}\mathbb{E}\left[\,L'_{n,X_{n}}(q_{0})^{2}\,\right]\le\frac{8n^{3}}{n^{4}}=\frac{8}{n}.$$
Observe that 
$$g_{n}(\frac{j}{n})-g_{n}(\frac{j+1}{n})=\frac{2}{2n-j-1}.$$
Hence, $|g_{n}(x)-g_{n}(y)|\ge|x-y|$ for $x,y\in\{0,\frac{1}{n},...,\frac{n-1}{n}\}$. Define the continuous limiting function $G:[0,1]\to\mathbb{R}$ by replacing the Riemann sums in $g_{n}(x)$ with their definite integrals:
$$G(x)=\int_{0}^{1-x}\frac{2u}{1+u}\,du-\int_{0}^{x}\frac{v}{1-\frac{v}{2}}\,dv.$$
Because the integrands have bounded derivatives on $[0,1]$, standard Riemann sum error bounds guarantee uniform convergence. In particular, $|G(x)-G(y)|\ge|x-y|$ for all $x,y\in[0,1]$. Since $G(0)G(1)<0$, intermediate value theorem guaranteed $x^{*}\in(0,1)$ so that $G(x^{*})=0$. Therefore,
$$\mathbb{E}[\,(\frac{X_{n}}{n}-x^{*})^{2}\,]\le\mathbb{E}[\,G(X_{n}/n)^{2}\,]\le O\left(\frac{1}{n^{2}}\right)+\frac{16}{n}\to0.$$
By Cauchy-Schwarz inequality, $\lim_{n\to\infty}\frac{\mathbb{E}[\,X_{n}\,]}{n}=x^{*}$. Solving $G(x^{*})=0$ yields $x^{*}=2-\frac{4}{e}$.
\end{proof}
\noindent The following corollary is why we suspect a representation-theoretic interpretation behind $a_{j}^{(n)}\in\mathbb{N}$.
\begin{corollary} For $\alpha=2$, $\theta^{(\alpha)}_{\lambda}$ becomes the zonal character $\omega^{\lambda}$. We have
\begin{equation*}
\begin{aligned}
a^{(n)}_{j}\tau_{j}^{(n)}[2]=&\sum_{\lambda\vdash n}2^{n-1-j}\dim_{S_{2n}}(2\lambda)\pi^{(2)}(\lambda\to\mu_{j}^{(n)})\omega^{\lambda}, \\
\frac{n!\cdot(2n+c_{2}(\lambda))}{h(2\lambda)}=&\sum_{j=0}^{n-1}2^{n-1-j}\dim_{S_{2n}}(2\lambda)\pi^{(2)}(\lambda\to\mu_{j}^{(n)}).
\end{aligned}
\end{equation*}
We conjecture $\frac{n!^{2}\cdot(2n+c_{2}(\lambda))}{h(2\lambda)}$ is an integer for all Young diagrams $\lambda$.
\end{corollary}

\begin{proof} The first identity is because $a^{(n)}_{j}[2]=(2n-1)!!2^{n-1-j}p_{j}^{(n)}[2]$ and $h^{(2)}_{1}(\lambda)h^{(2)}_{2}(\lambda)=h(2\lambda)$. The second identity can be proved by setting $q=\frac{1}{2n}$ in Definition \ref{jec}.
\end{proof}

\begin{example} Take $(n,j)=(6,1)$ and $\lambda=(3,3)$. It is clear from our picture that $\omega^{\lambda}$ is only compatible with $\tau^{(6)}_{1}$, $\tau^{(6)}_{2}$, $\tau^{(6)}_{3}$. Note that $c_{2}(\lambda)=((0,2,4),(-1,1,3))$ and $\dim_{S_{12}}(2\lambda)=132$.

\begin{equation*}
\begin{aligned}
\pi^{(2)}(\lambda\to\mu_{1}^{(6)})&=\frac{3-(-2)}{6-(-2)}\cdot\frac{1-(-2)}{8-(-2)}=\frac{3}{16}, \\
\pi^{(2)}(\lambda\to\mu_{2}^{(6)})&=\frac{3-(-2)}{6-(-2)}\cdot\frac{8-1}{8-(-2)}+\frac{6-3}{6-(-2)}\cdot\frac{1-(-3)}{6-(-3)}=\frac{29}{48}, \\
\pi^{(2)}(\lambda\to\mu_{3}^{(6)})&=\frac{6-3}{6-(-2)}\cdot\frac{6-1}{6-(-3)}=\frac{5}{24}.
\end{aligned}
\end{equation*}
Thus $
\sum_{j=0}^{6-1}2^{n-1-j}\dim_{S_{12}}(2\lambda)\pi^{(2)}(\lambda\to\mu_{j}^{(6)})=0+396+638+110+0+0=1144=\frac{6!\cdot(12+c_{2}(3,3))}{h((6,6))}$.
\end{example}

\begin{definition} Define $D(\lambda,k)=\frac{|\lambda|!\cdot(2k+c_{2}(\lambda))}{h(2\lambda)}$ and its $q$-analogue $D(\lambda,k)_{q}$ in a natural way.
\end{definition}
\begin{example}
$$D((2,1),3)=18,\,\ D((2,1),3)_{q}=1+q+2q^{2}+q^{3}+3q^{4}+2q^{5}+3q^{6}+q^{7}+2q^{8}+q^{9}+q^{10}.$$ 
\end{example}

\begin{remark} It is tempting to infer that $D(\lambda,|\lambda|)\in\mathbb{N}$ for all Young diagrams. Unfortunately, it breaks starting at $n=9$ according to Saahir Vazirani (Princeton University, Class of 2030). Based on his computations, exactly six partitions fail integrality with a denominator of $5$: \\ $\{(6,3),(6,2,1),(5,4),(5,2,2),(4,4,1),(4,3,2)\}$. We thank him for pointing this out to us. As a consequence, $a_{j}^{(n)}$ is potentially a sum of rational numbers despite being an integer itself.
\end{remark}
For the remaining part, we will establish a recurrence relation for $D(\lambda,|\lambda|)$ and $D(\lambda,|\lambda|+1)$. First of all, we need the concept of Jack transition probabilities.

\begin{definition} Define the transition probabilities at $\lambda_{n}\vdash n$ to be $$J^{(\alpha)}_{\lambda_{n}}J^{(\alpha)}_{(1)}=\sum_{\lambda_{n}\uparrow\lambda_{n+1}}\mathbb{P}^{(\alpha)}(\lambda_{n}\to\lambda_{n+1})J^{(\alpha)}_{\lambda_{n+1}}.$$
\end{definition}

\begin{definition}[\cite{Knop1996DifferenceEA}] For $\mu\subset\lambda$, $X(\lambda/\mu)$ denotes all boxes $(i,j)\in\lambda$ such that $\mu_{i}=\lambda_{i}$ and $\mu'_{j}<\lambda'_{j}$.
\end{definition}

\begin{prop}[Pieri's Formula for Jack Polynomials, Knop and Sahi \cite{Knop1996DifferenceEA}]\label{Pieri}
$$\mathbb{P}^{(\alpha)}(\lambda_{n}\to\lambda_{n+1})=\frac{h_{1}^{(\alpha)}(\lambda_{n})}{h^{(\alpha)}_{1}(\lambda_{n+1})}\prod_{o\in X(\lambda_{n+1}/\lambda_{n})}\frac{c_{\lambda_{n+1}}(o;\alpha)/c'_{\lambda_{n+1}}(o;\alpha)}{c_{\lambda_{n}}(o;\alpha)/c'_{\lambda_{n}}(o;\alpha)}.$$
\end{prop}

\begin{prop}[Geometric Interpretation]\label{g} For all $\alpha\in\mathbb{N}$,
$$\mathbb{P}^{(\alpha)}(\lambda_{n}\to\lambda_{n+1})=\frac{h(\alpha\lambda_{n})}{h(\alpha\lambda_{n}+1_{\lambda_{n+1}})},$$
where $\alpha\lambda_{n}+1_{\lambda_{n+1}}=(\alpha-1)\lambda_{n}+\lambda_{n+1}$ is the the Young diagram by adding one box at the position $\{(i,\alpha(j-1)+1)\,:\,(i,j)\in\lambda_{n+1}\backslash\lambda_{n}\}$ to $\alpha\lambda_{n}\vdash\alpha n$. 
\end{prop}

\begin{proof}

\noindent To make sure it defines a probability measure, first check $\sum_{\lambda_{n}\uparrow\lambda_{n+1}}\mathbb{P}^{(\alpha)}(\lambda_{n}\to\lambda_{n+1})=1$.
\begin{equation*}
\begin{aligned}
\sum_{\lambda_{n}\uparrow\lambda_{n+1}}\mathbb{P}^{(\alpha)}(\lambda_{n}\to\lambda_{n+1})=\sum_{\lambda_{n}\uparrow\lambda_{n+1}}\frac{h(\alpha\lambda_{n})}{h(\alpha\lambda_{n}+1_{\lambda_{n+1}})}=\sum_{\lambda_{n}\uparrow\lambda_{n+1}}\frac{\dim(\alpha\lambda_{n}++1_{\lambda_{n+1}})}{\dim(\alpha\lambda_{n})}\cdot\frac{1}{\alpha n+1}=1,
\end{aligned}
\end{equation*}
where we have used $\mathrm{Ind}_{S_{\alpha n}}^{S_{\alpha n+1}}(V_{\alpha\lambda_{n}})=\bigoplus_{\alpha\lambda_{n}\uparrow\lambda_{\alpha n+1}}V_{\lambda_{\alpha n+1}}$. To prove equality, we carry out a straightforward calculation. Suppose $\lambda_{n}$ is a Young diagram with $m$ corners $\{(t_{l},b_{l})\}_{l=1}^{m}$ and $\lambda_{n+1}$ is the Young diagram by adding one box at the corner $(t_{r_{0}},b_{r_{0}-1})$ for $r_{0}\in[m+1]$, see \ref{smc} for a picture. Note that $(t_{1},b_{0})$ denotes the position $(\sum_{i=1}^{m}b_{i}+1,1)$ and $(t_{m+1},b_{m})$ denotes the position $(1,\sum_{j=1}^{m}t_{j}+1)$. We see that the expressions in Proposition \ref{Pieri} and Proposition \ref{g} are both equal to
$$\prod_{f=0}^{m-r_{0}}\left(1-\frac{b_{r_{0}+f}}{\sum_{i=r_{0}}^{r_{0}+f}(b_{i}+t_{i})}\right)\cdot\prod_{g=1}^{r_{0}-1}\left(1-\frac{t_{r_{0}-g}}{\sum_{j=r_{0}-g}^{r_{0}-1}(b_{j}+t_{j})}\right),$$
where $\prod_{f=0}^{-1}(...)=\prod_{g=1}^{0}(...)=1$ by convention.
\end{proof}

\begin{corollary} $\mathbb{P}^{(GUE)}(\lambda_{n}\to\lambda_{n+1})=\frac{\dim_{S_{n+1}}(\lambda_{n+1})}{(n+1)\dim_{S_{n}}(\lambda_{n})}$ and $\mathbb{P}^{(GOE)}(\lambda_{n}\to\lambda_{n+1})=\frac{\dim_{S_{2n+1}}(\lambda_{n}+\lambda_{n+1})}{(2n+1)\dim_{S_{2n}}(2\lambda_{n})}$.
\end{corollary}

\begin{prop}[Jack Duality between Transition Probabilities]
$$\mathbb{P}^{(1/\alpha)}(\lambda_{n}\to\lambda_{n+1})=\mathbb{P}^{(\alpha)}(\lambda'_{n}\to\lambda'_{n+1}).$$
\end{prop}

\begin{proof}(See \cite{kerov2000anisotropic} for a different proof based on interlacing coordinates.)
\begin{equation*}
\begin{aligned}
&\mathbb{P}^{(1/\alpha)}(\lambda_{n}\to\lambda_{n+1}) \\
=&\frac{1}{h^{(1/\alpha)}_{1}(\lambda_{n+1})h^{(1/\alpha)}_{2}(\lambda_{n+1})}\langle J^{(1/\alpha)}_{\lambda_{n}}J^{(1/\alpha)}_{(1)},J^{(1/\alpha)}_{\lambda_{n+1}}\rangle_{1/\alpha} \\
=&\frac{1}{h^{(1/\alpha)}_{1}(\lambda_{n+1})h^{(1/\alpha)}_{2}(\lambda_{n+1})}\sum_{\mu\vdash n} \mathrm{coef}(J^{(1/\alpha)}_{\lambda_{n}},p_{\mu})\cdot\mathrm{coef}(J^{(1/\alpha)}_{\lambda_{n+1}},p_{1}p_{\mu}) z_{(\mu,1)}(\frac{1}{\alpha})^{\mu'_{1}+1} \\
=&\frac{\alpha^{2n+2}}{h^{(\alpha)}_{1}(\lambda'_{n+1})h^{(\alpha)}_{2}(\lambda'_{n+1})}\sum_{\mu\vdash n} (\frac{-1}{\alpha})^{n-\mu'_{1}}\mathrm{coef}(J^{(\alpha)}_{\lambda'_{n}},p_{\mu})\cdot(\frac{-1}{\alpha})^{(n+1-\mu'_{1}-1)}\mathrm{coef}(J^{(\alpha)}_{\lambda'_{n+1}},p_{1}p_{\mu}) z_{(\mu,1)}(\frac{1}{\alpha})^{\mu'_{1}+1} \\
=&\frac{1}{h^{(\alpha)}_{1}(\lambda'_{n+1})h^{(\alpha)}_{2}(\lambda'_{n+1})}\sum_{\mu\vdash n} \mathrm{coef}(J^{(\alpha)}_{\lambda'_{n}},p_{\mu})\cdot\mathrm{coef}(J^{(\alpha)}_{\lambda'_{n+1}},p_{1}p_{\mu}) z_{(\mu,1)}\alpha^{\mu'_{1}+1} \\
=&\frac{1}{h^{(\alpha)}_{1}(\lambda'_{n+1})h^{(\alpha)}_{2}(\lambda'_{n+1})}\langle J^{(\alpha)}_{\lambda'_{n}}J^{(\alpha)}_{(1)},J^{(\alpha)}_{\lambda'_{n+1}}\rangle_{\alpha}=\mathbb{P}^{(\alpha)}(\lambda'_{n}\to\lambda'_{n+1}).
\end{aligned}
\end{equation*}
\end{proof}
\noindent Therefore, it makes sense to define $\mathbb{P}^{(GSE)}(\lambda_{n}\to\lambda_{n+1})=\mathbb{P}^{(GOE)}(\lambda'_{n}\to\lambda'_{n+1})$. It is not hard to see that one can recover Gelfand measure, Plancherel measure, dual Gelfand measure, and even $\mathbb{P}^{(2/\beta)}(\lambda_{n})=\frac{n!(2/\beta)^{n}}{h_{1}^{(2/\beta)}(\lambda_{n})h_{2}^{(2/\beta)}(\lambda_{n})}$ directly from $\mathbb{P}^{(2/\beta)}(\lambda_{n}\to\lambda_{n+1})$. In particular, if $\lambda_{n}\vdash n$,
$$
\mathbb{P}^{(GOE)}(\lambda_n)
=\frac{d_{2\lambda_n}}{(2n-1)!!},\,\ 
\mathbb{P}^{(GUE)}(\lambda_n)
=\frac{d_{\lambda_n}^2}{n!},\,\ 
\mathbb{P}^{(GSE)}(\lambda_n)
=\frac{d_{2\lambda_n'}}{(2n-1)!!}.
$$

\begin{prop}[Recurrence Relation]For $\lambda_{n+1}\vdash n+1$,
\begin{equation*}
\begin{aligned}
D(\lambda_{n+1},n+1)&=\sum_{\lambda_{n+1}\downarrow\lambda_{n}}\mathbb{P}^{(GOE)}(\lambda_{n}\to\lambda_{n+1})\frac{2n+2+c_{2}(\lambda_{n+1}-\lambda_{n})}{2} D(\lambda_{n},n+1), \\
\dim_{S_{2n+2}}(2\lambda_{n+1})&=\sum_{\lambda_{n+1}\downarrow\lambda_{n}}\mathbb{P}^{(GOE)}(\lambda_{n}\to\lambda_{n+1})(2n+1)\dim_{S_{2n}}(2\lambda_{n}),
\end{aligned}
\end{equation*}
where $c_{2}(\lambda_{n+1}-\lambda_{n})=2(j-1)-(i-1)$ with $(i,j)$ the only box in $\lambda_{n+1}\backslash\lambda_{n}$.
\end{prop}

\begin{proof} Apply $\dim_{S_{2n+2}}(2\lambda_{n+1})=\sum_{\lambda_{n+1}\downarrow\lambda_{n}}\dim_{S_{2n+1}}(\lambda_{n}+\lambda_{n+1})$.
\end{proof}

\begin{prop} $\sum_{\lambda\vdash n}D(\lambda,k)=k^{n}$.
\end{prop}

\begin{proof}
By setting $\alpha=2$ and $q=\frac{1}{2k}$ in Lemma \ref{cij}.
\end{proof}

\begin{example} $D((4),4)=8$, $D((3,1),4)=80$, $D((2,2),4)=42$, $D((2,1,1),4)=112$, $D((1,1,1,1),4)=14$. See Example \ref{sz} for a connection between Schur polynomials and zonal polynomials.
\end{example}

\section{Hypergeometric Series}

\begin{prop}\label{ci} For all $\alpha_{1}>0$ and $\alpha_{2}>0$,
$$J^{(\alpha_{1})}_{(n)}=\sum_{\lambda\vdash n}\frac{n!\alpha_{1}^{n}\alpha_{2}^{n}}{h^{(\alpha_{2})}_{1}(\lambda)h^{(\alpha_{2})}_{2}(\lambda)}\cdot(\frac{1}{\alpha_{1}}+c_{1,\frac{1}{\alpha_{2}}}(\lambda))J^{(\alpha_{2})}_{\lambda}.$$
In particular, $J^{(\alpha_{1})}$ is $J^{(\alpha_{2})}$-positive only if $\alpha_{2}/\alpha_{1}\in\mathbb{N}$.
\end{prop}

\begin{proof} By Cauchy identity,
$$\exp\left(\frac{1}{\alpha_{1}}\sum_{l=1}^{\infty}\frac{p_{l}}{l}\right)=\sum_{n=0}^{\infty}\frac{1}{n!\alpha_{1}^{n}}J^{(\alpha_{1})}_{(n)}=\sum_{|\lambda|\ge0}\frac{\alpha_{2}/\alpha_{1}+c_{\alpha_{2}}(\lambda)}{h^{(\alpha_{2})}_{1}(\lambda)h^{(\alpha_{2})}_{2}(\lambda)}J^{(\alpha_{2})}_{\lambda}.$$
\end{proof}

\begin{lemma} $\langle J^{(\alpha_{1})}_{\lambda},J^{(\alpha_{2})}_{\lambda}\rangle_{\alpha_{2}}=h^{(\alpha_{1})}_{1}(\lambda)h^{(\alpha_{2})}_{2}(\lambda)$ for all $\alpha_{1}>0$, $\alpha_{2}>0$, $\lambda\vdash n$.
\end{lemma}

\begin{proof}
It is known in the paper \cite{Knop1996ARA} of Knop and Sahi that the coefficient of $x_{\lambda}$ of the integral form Jack polynomials $J^{(\alpha)}_{\lambda}$ is $h_{1}^{(\alpha)}(\lambda)$. Hence,
\begin{equation*}
\begin{aligned}
\langle J^{(\alpha_{1})}_{\lambda},J^{(\alpha_{2})}_{\lambda}\rangle_{\alpha_{2}}=\frac{h_{1}^{(\alpha_{1})}(\lambda)}{h^{(\alpha_{2})}_{1}(\lambda)}h^{(\alpha_{2})}_{1}(\lambda)h^{(\alpha_{2})}_{2}(\lambda)=h^{(\alpha_{1})}_{1}(\lambda)h^{(\alpha_{2})}_{2}(\lambda).
\end{aligned}
\end{equation*} 
\end{proof}

\begin{definition} let $\tilde{J}^{(x)}_{\lambda}$ be the normalization of $J^{(x)}_{\lambda}$ so that the coefficient of $x^{\lambda}$ in $\tilde{J}^{(x)}_{\lambda}$ is $1$.
\end{definition}

\begin{lemma}\label{du} $\langle J^{(1/\alpha_{1})}_{\lambda'},J^{(\alpha_{2})}_{\mu'}\rangle_{\alpha_{2}}=\langle J^{(1/\alpha_{2})}_{\mu},J^{(\alpha_{1})}_{\lambda}\rangle_{\alpha_{1}}$. In particular, $\mathrm{coef}(\tilde{J}^{(\frac{1}{k})}_{\lambda},\tilde{J}^{(1)}_{\mu})=\mathrm{coef}(\tilde{J}^{(1)}_{\mu'},\tilde{J}^{(k)}_{\lambda'})$.
\end{lemma}

\begin{proof} By Stanley duality for Jack polynomials \cite{stanley1989some}, 
$$(-\alpha)^{l(\nu)}\mathrm{coef}(J^{(1/\alpha)}_{\lambda'},p_{\nu})=\mathrm{coef}(J^{(\alpha)}_{\lambda},p_{\nu}).$$
Hence,
\begin{equation*}
\begin{aligned}
\langle J^{(1/\alpha)}_{\lambda'},J^{(\beta)}_{\mu'}\rangle_{\beta}&=\sum_{\nu\vdash n}\frac{\mathrm{coef}(J^{(1/\alpha)}_{\lambda'},p_{\nu})}{\frac{n!}{z_{\nu}}\beta^{l(\nu)}}\frac{\mathrm{coef}(J^{(\beta)}_{\mu'},p_{\nu})}{\frac{n!}{z_{\nu}}\beta^{l(\nu)}}\frac{n!}{z_{\nu}}\beta^{l(\nu)} \\
&=\sum_{\nu\vdash n}\frac{\mathrm{coef}(J^{(1/\alpha)}_{\lambda'},p_{\nu})}{\frac{n!}{z_{\nu}}}\frac{\mathrm{coef}(J^{(\beta)}_{\mu'},p_{\nu})}{\frac{n!}{z_{\nu}}\beta^{l(\nu)}}\frac{n!}{z_{\nu}} \\
&=\sum_{\nu\vdash n}\frac{\mathrm{coef}(J^{(\alpha)}_{\lambda},p_{\nu})}{\frac{n!}{z_{\nu}}(-\alpha)^{l(\nu)}}\frac{\mathrm{coef}(J^{(1/\beta)}_{\mu},p_{\nu})}{\frac{n!}{z_{\nu}}(-1)^{l(\nu)}}\frac{n!}{z_{\nu}} \\
&=\sum_{\nu\vdash n}\frac{\mathrm{coef}(J^{(\alpha)}_{\lambda},p_{\nu})}{\frac{n!}{z_{\nu}}\alpha^{l(\nu)}}\frac{\mathrm{coef}(J^{(1/\beta)}_{\mu},p_{\nu})}{\frac{n!}{z_{\nu}}\alpha^{l(\nu)}}\frac{n!}{z_{\nu}}\alpha^{l(\nu)}=\langle J^{(1/\beta)}_{\mu},J^{(\alpha)}_{\lambda}\rangle_{\alpha}. \\
\end{aligned}
\end{equation*}
\end{proof}

\noindent The lemma above basically says that $J^{(1/\alpha_{1})}$ is $J^{(\alpha_{2})}$-positive iff $J^{(1/\alpha_{2})}$ is $J^{(\alpha_{1})}$-positive. In particular, $J^{(1/k)}$ is Schur positive iff $J^{(1)}$ is $J^{(k)}$-positive. For $k=2$, the coefficients are related by Plancherel measure and Gelfand measure which is the next proposition.

\begin{prop} For any $\lambda\vdash n$, $\mathbb{P}^{(GUE)}(\mu)/\mathbb{P}^{(GOE)}(\lambda)=\mathrm{coef}(J^{(1/2)}_{\lambda'},J^{(1)}_{\mu'})/\mathrm{coef}(J^{(1)}_{\mu},J^{(2)}_{\lambda})$ and
$$D(\lambda,n)=\sum_{\mu\ge\lambda}\mathbb{P}^{(GOE)}(\lambda)(n+c_{1}(\mu))\cdot\mathrm{coef}(J^{(1/2)}_{\lambda'},J^{(1)}_{\mu'})=\sum_{\mu\ge\lambda}\mathbb{P}^{(GUE)}(\mu)(n+c_{1}(\mu))\cdot\mathrm{coef}(J^{(1)}_{\mu},J^{(2)}_{\lambda}).$$
\end{prop}

\begin{proof} By Cauchy identity again,
$$\exp\left(n\sum_{l=1}^{\infty}\frac{p_{l}}{l}\right)=\sum_{\mu}\frac{n+c_{1}(\mu)}{h(\mu)^{2}}J^{(1)}_{\mu}=\sum_{\lambda}\frac{2n+c_{2}(\lambda)}{h(2\lambda)}J^{(2)}_{\lambda}.$$
Taking inner product with $J^{(2)}_{\lambda}$ in $\langle,\rangle_{2}$, we get $\sum_{\mu\ge\lambda}\frac{n+c_{1}(\mu)}{h(\mu)^{2}}\langle J^{(1)}_{\mu},J^{(2)}_{\lambda}\rangle_{2}=\frac{D(\lambda,|\lambda|)}{n!}h(2\lambda)$. \\
Applying $\mathbb{P}^{(GUE)}(\mu)=\frac{n!}{h(\mu)^{2}}$ and $\mathrm{coef}(J^{(1)}_{\mu},J^{(2)}_{\lambda})=\frac{\langle J^{(1)}_{\mu},J^{(2)}_{\lambda}\rangle_{2}}{h(2\lambda)}$, the second equality is proved. In other words, let $\mu\vdash n$ be a random Young diagram distributed from Plancherel measure,  
$$D(\lambda,|\lambda|)=\mathbb{E}_{\mu}^{(GUE)}[\,(|\lambda|+c_{1}(\mu))\mathrm{coef}(J^{(1)}_{\mu},J^{(2)}_{\lambda})\,].$$
To prove the first equality, we apply $\mathrm{coef}(\tilde{J}^{(1/2)}_{\lambda'},\tilde{J}^{(1)}_{\mu'})=\mathrm{coef}(\tilde{J}^{(1)}_{\mu},\tilde{J}^{(2)}_{\lambda})$. Hence, 
\begin{equation*}
\begin{aligned}
\mathbb{P}^{(GUE)}(\mu)\mathrm{coef}(J^{(1)}_{\mu},J^{(2)}_{\lambda})=\frac{n!2^{n}}{h(2\lambda)}\mathrm{coef}(J^{(1/2)}_{\lambda'},J^{(1)}_{\mu'})=\mathbb{P}^{(GOE)}(\lambda)\mathrm{coef}(J^{(1/2)}_{\lambda'},J^{(1)}_{\mu'}).
\end{aligned}
\end{equation*}
In other words,
$$\frac{\mathbb{P}^{(GUE)}(\mu)}{\mathbb{P}^{(GOE)}(\lambda)}=\frac{\mathrm{coef}(J^{(1/2)}_{\lambda'},J^{(1)}_{\mu'})}{\mathrm{coef}(J^{(1)}_{\mu},J^{(2)}_{\lambda})}.$$
\end{proof}

\begin{theorem}\label{jes} Let $\mu$ be a hook diagram with $\mu\vdash n$, then for all $\lambda\vdash n$,
\begin{equation*}
\begin{aligned}
\mathrm{coef}(J^{(x)}_{\lambda},\tilde{J}^{(1)}_{\mu})=(\lambda'_{1}-1)!\binom{\lambda_{1}-1}{\mu_{1}-1}\prod_{j=1}^{\mu_{1}}(\lambda'_{j}+(\mu_{1}-j)x)\prod_{(i,j)\in\lambda\backslash\mu}(\lambda_{j}'-\mu_{j}'-c'_{\lambda}(i,j;x)). 
\end{aligned}
\end{equation*}
\end{theorem}


%
%

Together with Lemma \ref{du}, the theorem implies $J^{(1)}_{\mu}$ indexed by a hook diagram $\mu$ is $J^{(k)}$-positive for all $k\in\mathbb{N}$. For $k=2$, we allow $\mu$ to be any Young diagram by representation theory of Gelfand pairs in a later section. Here we only consider the coefficients of Jack functions in $J^{(1)}_{\mu}$. The truth is that coefficients are rarely factorizable in the Schur basis for non-hook diagrams or in the Jack basis even for hook diagrams. A hidden structure remains to be discovered. We hope the following conjecture sheds some light on it. 

\begin{conjec}\label{ghc} For all $\lambda$, $\mu\vdash n$, $\mathrm{coef}(J^{(\alpha_{1})}_{\lambda},J^{(\alpha_{2})}_{\mu})=\sum_{j=0}^{n-1}c^{(n)}_{\lambda,\mu}(j)\left(\prod_{k=1}^{n-j-1}(1+k\alpha_{1})\right)\left(\prod_{l=1}^{j}(\alpha_{2}-l\alpha_{1})\right)$ with $c^{(n)}_{\lambda,\mu}(j)\ge0$ for all $j\in\{0,1,...,n-1\}$.
\end{conjec}

\noindent Note that the conjecture is stronger than the one we propose in the abstract. It would imply $J^{(\alpha_{1})}$ is $J^{(\alpha_{2})}$-positive if $\alpha_{2}/\alpha_{1}\in\mathbb{N}$. Compare the expansion with the definition of extreme characters, they look almost identical. We got inspired from ideas in \cite{Alexandersson2018SomeCO}.

\begin{lemma} $\langle\exp\left(k\sum_{l=1}^{\infty}{\frac{p_{l}q_{l}}{l}}\right),J^{(1)}_{\mu}(p)\rangle_{1}=J^{(1)}_{\mu}(kq)$.
\end{lemma}

\begin{proof} By Cauchy identity and orthogonality of Schur polynomials,
$$\exp\left(k\sum_{l=1}^{\infty}\frac{p_{l}q_{l}}{l}\right)=\sum_{\lambda}\frac{J^{(1)}_{\lambda}(p)J^{(1)}_{\lambda}(kq)}{h(\lambda)^{2}}\implies\langle\exp\left(k\sum_{l=1}^{\infty}\frac{p_{l}q_{l}}{l}\right),J^{(1)}_{\mu}(p)\rangle_{1}=J^{(1)}_{\mu}(kq).$$
\end{proof}

\begin{corollary} $\langle J^{(1)}_{\mu}(kp),J^{(\frac{1}{k})}_{\lambda}(p)\rangle_{\frac{1}{k}}=\langle J^{(\frac{1}{k})}_{\lambda},J^{(1)}_{\mu}\rangle_{1}$ for all $\lambda$, $\mu\vdash n$.

\end{corollary}

\begin{proof}
\begin{equation*}
\begin{aligned}
\langle J^{(1)}_{\mu}(kq),J^{(\frac{1}{k})}_{\lambda}(q)\rangle_{\frac{1}{k}}=&\langle \langle\exp\left(k\sum_{l=1}^{\infty}\frac{p_{l}q_{l}}{l}\right),J^{(1)}_{\mu}(p)\rangle_{1},J^{(\frac{1}{k})}_{\lambda}(q)\rangle_{\frac{1}{k}} \\
=&\langle \langle\exp\left(k\sum_{l=1}^{\infty}\frac{p_{l}q_{l}}{l}\right),J^{(\frac{1}{k})}_{\lambda}(q)\rangle_{\frac{1}{k}},J^{(1)}_{\mu}(p)\rangle_{1} \\
=&\langle \langle\sum_{\lambda}\frac{J_\lambda{}^{(1/k)}(p)J_{\lambda}^{(1/k)}(q)}{h^{(1/k)}_{1}(\lambda)h_{2}^{(1/k)}(\lambda)},J^{(\frac{1}{k})}_{\lambda}(q)\rangle_{\frac{1}{k}},J^{(1)}_{\mu}(p)\rangle_{1}=\langle J^{(1/k)}_{\lambda},J^{(1)}_{\mu}\rangle_{1}.
\end{aligned}
\end{equation*}
\end{proof}

\noindent Observe no transposed diagrams are needed in this corollary. It is different from Lemma \ref{du}.

\begin{prop} $J^{(1)}_{(n)}(kp)=\sum_{\lambda\vdash n}D(\lambda,k)J^{(2)}_{\lambda}(p)$.
\end{prop}

\begin{proof}
$$\exp\left(k\sum_{l=1}^{\infty}\frac{p_{l}}{l}\right)=\sum_{m=0}^{\infty}\frac{k^{m}J^{(1/k)}_{(m)}(p)}{m!}=\sum_{m=0}^{\infty}\frac{1}{m!}J^{(1)}_{(m)}(kp)=\sum_{\lambda}\frac{2k+c_{2}(\lambda)}{h(2\lambda)}J^{(2)}_{\lambda}(p).$$
For $m=n$, we get $J^{(1)}_{(n)}(kp)=n!\sum_{\lambda\vdash n}\frac{2k+c_{2}(\lambda)}{h(2\lambda)}J^{(2)}_{\lambda}(p)=\sum_{\lambda\vdash n}D(\lambda,k)J^{(2)}_{\lambda}(p)$.
\end{proof}

\begin{example}\label{sz}
For $n=4$, $J^{(1)}_{(4)}(4p)=8J^{(2)}_{(4)}+80J^{(2)}_{(3,1)}+42J^{(2)}_{(2,2)}+112J^{(2)}_{(2,1,1)}+14J^{(2)}_{(1,1,1,1)}$.

\end{example}

\begin{definition} $\{\mu\,:\,\mu=\nu-1^{m}\}$ is the set of partitions obtained from $\nu$ by removing $m$ boxes, no two in the same row.
\end{definition}

\begin{lemma}\label{pie} $J^{(\alpha)}_{(l)}J^{(\alpha)}_{(1^{m})}=\frac{m}{l\alpha+m}J^{(\alpha)}_{(l+1,1^{m-1})}+\frac{l\alpha}{l\alpha+m}J^{(\alpha)}_{(l,1^{m})}$.
\end{lemma}

\begin{proof} By Pieri's rule, we know that $(l+1,1^{m-1})$ and $(l,1^{m})$ are the only two diagrams possible because their difference from $(l)$ must be a strip. Since the sum of the coefficients is $1$, it suffices to determine the coefficient of $J_{(l+1,1^{m-1})}^{(\alpha)}$. Observe that $X((l+1,1^{m-1})/(l))=\emptyset$ and compute
$$\frac{h^{(\alpha)}_{1}(l)h^{(\alpha)}_{1}(1^{m})}{h^{(\alpha)}_{1}(l+1,1^{m-1})}=\frac{m!\prod_{j=0}^{l-1}(1+j\alpha)}{(m-1)!(l\alpha+m)\prod_{j=0}^{l-1}(1+j\alpha)}=\frac{m}{l\alpha+m}.$$
This completes the proof.
\end{proof}
\noindent We are about to prove Theorem \ref{jes}. Set $\alpha=1$ and replace $m$ by $m+1$, Lemma \ref{pie} reads $$J^{(1)}_{(l)}J^{(1)}_{(1^{m+1})}=\frac{m+1}{m+1+l}J^{(1)}_{(l+1,1^{m})}+\frac{l}{m+1+l}J^{(1)}_{(l,1^{m+1})}=\frac{m+1}{m+1+l}J^{(1)}_{\nu'}+\frac{l}{m+1+l}J^{(1)}_{\mu'}.$$

\noindent Denote $(\lambda'_{1}-1)!\prod_{j=1}^{\mu_{1}}(\lambda'_{j}+(\mu_{1}-j)x)$ by $c_{\lambda,\mu}(x)$. Let $\mu=(m+2,1^{l-1})$ and $\nu=(m+1,1^{l})$  be consecutive hook diagrams, the strategy is an induction on $m$ with initial condition begin the Cauchy identity (Prop \ref{ci}) and induction hypothesis the type $A_{n-1}$ Pfaff-Saalsch\"{u}tz summation (Lemma \ref{sid}). 
$$
\mathrm{coef}(\tilde{J}^{(1/k)}_{\xi},\tilde{J}^{(1)}_{\nu})=\mathrm{coef}(\tilde{J}^{(1)}_{(l)}\tilde{J}^{(1)}_{(1^{m+1})},\tilde{J}^{(k)}_{\xi'})-\mathrm{coef}(\tilde{J}^{(1/k)}_{\xi},\tilde{J}^{(1)}_{\mu})\implies
$$
\begin{equation*}
\begin{aligned}
&\binom{\xi_{1}-1}{m}\frac{c_{\xi,\nu}(\frac{1}{k})\prod_{(i,j)\in\xi\backslash\nu}(\xi_{j}'-\nu_{j}'-c'_{\xi}(i,j;1/k))}{h^{(\frac{1}{k})}_{1}(\xi)} \\
&=\frac{l+m+1}{m+1}\frac{h^{(k)}_{1}(\xi')}{h^{(1)}_{1}(\nu')}\sum_{\lambda'=\xi'-1^{m+1}}\frac{l!k^{l}}{h^{(k)}_{1}(\lambda')h^{(k)}_{2}(\lambda')}(1+c_{1,\frac{1}{k}}(\lambda'))\prod_{o\in X(\xi'/\lambda')}\frac{c_{\xi'}(o;k)/c'_{\xi'}(o;k)}{c_{\lambda'}(o;k)/c'_{\lambda'}(o;k)}\cdot\frac{h^{(k)}_{1}(\lambda')}{h^{(k)}_{1}(\xi')}(m+1)! \\
&-\frac{l}{m+1}\frac{h^{(1)}_{1}(\mu')}{h^{(k)}_{1}(\xi')}\binom{\xi_{1}-1}{m+1}\frac{c_{\xi,\mu}(\frac{1}{k})\prod_{(i,j)\in\xi\backslash\mu}(\xi_{j}'-\mu_{j}'-c'_{\xi}(i,j;1/k))}{h^{(\frac{1}{k})}_{1}(\xi)}\frac{h^{(k)}_{1}(\xi')}{h^{(1)}_{1}(\nu')} \\
&=\frac{1}{l!}\sum_{\lambda'=\xi'-1^{m+1}}\frac{l!k^{l}}{h^{(k)}_{1}(\lambda')h^{(k)}_{2}(\lambda')}(1+c_{1,\frac{1}{k}}(\lambda'))\prod_{o\in X(\xi'/\lambda')}\frac{c_{\xi'}(o;k)/c'_{\xi'}(o;k)}{c_{\lambda'}(o;k)/c'_{\lambda'}(o;k)}\cdot h^{(k)}_{1}(\lambda') \\
&-\binom{\xi_{1}-1}{m+1}\frac{c_{\xi,\mu}(\frac{1}{k})\prod_{(i,j)\in\xi\backslash\mu}(\xi_{j}'-\mu_{j}'-c'_{\xi}(i,j;1/k))}{h^{(\frac{1}{k})}_{1}(\xi)} \\
&=\sum_{\lambda'=\xi'-1^{m+1}}\frac{k^{l}}{h^{(k)}_{2}(\lambda')}(1+c_{1,\frac{1}{k}}(\lambda'))\prod_{o\in X(\xi'/\lambda')}\frac{c_{\xi'}(o;k)/c'_{\xi'}(o;k)}{c_{\lambda'}(o;k)/c'_{\lambda'}(o;k)} \\
&-\binom{\xi_{1}-1}{m+1}\frac{c_{\xi,\mu}(\frac{1}{k})\prod_{(i,j)\in\xi\backslash\mu}(\xi_{j}'-\mu_{j}'-c'_{\xi}(i,j;1/k))}{h^{(\frac{1}{k})}_{1}(\xi)}.
\end{aligned}
\end{equation*}

\noindent After simplifications, it suffices to prove
\begin{equation*}
\begin{aligned}
&\binom{\xi_{1}-1}{m}\frac{c_{\xi,\nu}(\frac{1}{k})\prod_{(i,j)\in\xi\backslash\nu}(\xi_{j}'-\nu_{j}'-c'_{\xi}(i,j;1/k))}{\prod_{(i,j)\in\xi}h^{(\frac{1}{k})}_{1}(i,j)}+\binom{\xi_{1}-1}{m+1}\frac{c_{\xi,\mu}(\frac{1}{k})\prod_{(i,j)\in\xi\backslash\mu}(\xi_{j}'-\mu_{j}'-c'_{\xi}(i,j;1/k))}{\prod_{(i,j)\in\xi}h^{(\frac{1}{k})}_{1}(i,j)} \\
&=\sum_{\lambda'=\xi'-1^{m+1}}\frac{1+c_{1,\frac{1}{k}}(\lambda')}{h^{(\frac{1}{k})}_{1}(\lambda)}\prod_{o\in X(\xi'/\lambda')}\frac{c_{\xi'}(o;k)/c'_{\xi'}(o;k)}{c_{\lambda'}(o;k)/c'_{\lambda'}(o;k)}.
\end{aligned}
\end{equation*}

\noindent Before doing the proof, we do some sort of sanity check. One can see that for $\xi_{1}=m+1$, it is clear
$$\frac{c_{\xi,\nu}(\frac{1}{k})\prod_{(i,j)\in\xi\backslash\nu}(\xi_{j}'-\nu_{j}'-c'_{\xi}(i,j;1/k))}{h^{(\frac{1}{k})}_{1}(\xi)}=\frac{k^{l}}{h^{(k)}_{2}(\lambda')}(1+c_{1,\frac{1}{k}}(\lambda')),\,\ \lambda'=\xi'-1^{m+1}.$$
\noindent For $\xi_{1}\ge m+1$, it is clear that the equality holds for all rectangular Young diagrams for the following reason: Assume $\xi$ is a rectangular Young diagram with shape $t_{1}\times s_{1}$, after cancellations
$$(s_{1}-\frac{u}{k})(\frac{t_{1}}{u}-1)+(s_{1}+\frac{t_{1}-u}{k})=\frac{s_{1}t_{1}}{u},$$
where $m+1=t_{1}-u\ge0$. In fact, it is equivalent to the lemma below.

\begin{lemma} For all $m\in\mathbb{N}_{0}$,
$$\binom{t_{1}-1}{m}\prod_{j=1}^{m}\frac{s_{1}+\frac{j}{k}}{s_{1}-\frac{t_{1}-j}{k}}+\binom{t_{1}-1}{m+1}\prod_{j=1}^{m+1}\frac{s_{1}+\frac{j}{k}}{s_{1}-\frac{t_{1}-j}{k}}=\binom{t_{1}}{m+1}\prod_{l_{1}=0}^{m}\frac{s_{1}+\frac{l_{1}}{k}}{s_{1}-\frac{t_{1}-l_{1}-1}{k}}.$$
\end{lemma}

\noindent Now let us consider Young diagrams with two corners. See \ref{smc} for a picture.

\begin{lemma} For $t=t_{1}+t_{2}$ and $s=s_{1}+s_{2}$ and $m\in\mathbb{N}_{0}$, we have
\begin{equation*}
\begin{aligned}
&\binom{t-1}{m}\prod_{j=1}^{m}\frac{s+\frac{j}{k}}{s-\frac{t_{1}-j}{k}}\prod_{j=1}^{m}\frac{s_{1}-\frac{t_{1}-j}{k}}{s_{1}-\frac{t-j}{k}}+\binom{t-1}{m+1}\prod_{j=1}^{m+1}\frac{s+\frac{j}{k}}{s-\frac{t_{1}-j}{k}}\prod_{j=1}^{m+1}\frac{s_{1}-\frac{t_{1}-j}{k}}{s_{1}-\frac{t-j}{k}} \\
&=\sum_{\substack{i_{1}+i_{2}=m+1 \\ i_{1},i_{2}\ge0}}\binom{t_{1}}{i_{1}}\binom{t_{2}}{i_{2}}\prod_{l_{1}=0}^{i_{1}-1}\left(\frac{s_{2}+\frac{l_{1}}{k}}{s_{2}+\frac{t_{2}-i_{2}+l_{1}}{k}}\frac{s+\frac{t_{2}+l_{1}}{k}}{s-\frac{t_{1}-l_{1}-1}{k}}\right)\prod_{l_{2}=0}^{i_{2}-1}\left(\frac{s_{2}+\frac{t-l_{2}}{k}}{s_{2}+\frac{t_{2}+i_{1}-l_{2}}{k}}\frac{s_{1}+\frac{l_{2}}{k}}{s_{1}-\frac{t-l_{2}-1}{k}}\right).
\end{aligned}
\end{equation*}
\end{lemma}

\begin{proof} Since we will give a proof to the most general case \ref{sid} later soon, we omit this one. 
\end{proof}

\begin{remark} If we make a change of variables $(s_{1},s_{2})\leftrightarrow(\frac{-s_{1}}{k},\frac{-s_{2}}{k})$, $k$ will disappear and all terms in the identity above are invariant under the exchange of $\mathbf{t}$ and $\mathbf{s}$ together with the exchange of $i_{1}$ and $i_{2}$, i.e., it is invariant under the action of the symmetric group $S_{2}$. This is secretly the type $A_{1}$ Pfaff-Saalsch\"{u}tz summation terminating at $m+1$. More on the symmetry will be discussed later. 
\end{remark}

\subsection{Stanley's Multi-Rectangular Coordinates}

\begin{definition} $K_{r}\coloneqq\sum_{j=1}^{r}t_{j}+\sum_{i=1}^{n-r+1}s_{i}$ and $b_{r}\coloneqq s_{n-r+1}$ for $r\in\{1,...,n\}$.
\end{definition}

\begin{definition} For $n\in\mathbb{N}$ and $m\in\mathbb{N}_{0}$, define 
\begin{equation*}
\begin{aligned}
H_{n}(t_{1},...,t_{n},s_{1},...,s_{n};m)=&\frac{\binom{b-1}{m}\prod_{u=1}^{n}\binom{K_{u}-b_{u}-1}{m}}{\prod_{u=1}^{n}\binom{K_{u}-1}{m}}, \\
h_{n}(t_{1},...,t_{n},s_{1},...,s_{n};i_{1},...,i_{n})=&\frac{\prod_{r=1}^{n}\left[\binom{K_{r}-b}{i_{r}}\prod_{u=1}^{n}\binom{K_{r}-K_{u}+b_{u}}{i_{r}}\right]}{\prod_{r=1}^{n}\left[\binom{K_{r}-1}{i_{r}}\prod_{u=1}^{n}\binom{K_{r}-K_{u}+i_{u}}{i_{r}}\right]},
\end{aligned}
\end{equation*}
\noindent where $b=\sum_{i=1}^{n}b_{i}$. One may think of $H_{n}$ and $h_{n}$ as functions in $(K_{1},...,K_{n},b_{1},...,b_{n})$ as well.
\end{definition}

\begin{remark} It is pretty obvious from the expressions that for all $\sigma\in S_{n}$,
\begin{equation*}
\begin{aligned}
H_{n}(K_{1},...,K_{n},b_{1},...,b_{n};m)=&H_{n}(K_{\sigma(1)},...,K_{\sigma(n)},b_{\sigma(1)},...,
b_{\sigma(n)};m), \\
h_{n}(K_{1},...,K_{n},b_{1},...,b_{n};i_{1},...,i_{n})=&h_{n}(K_{\sigma(1)},...,K_{\sigma(n)},b_{\sigma(1)},...,
b_{\sigma(n)};i_{\sigma(1)},...,
i_{\sigma(n)}).
\end{aligned}
\end{equation*}
In other words, both $H_{n}$ and $h_{n}$ are invariant under the type $A_{n-1}$ Weyl group action.
\end{remark}

\begin{definition}[Haglund \cite{haglund1996rook}, Stanley]\label{smc} Let $\xi$ be a Young diagram. We say $\xi$ has coordinates $(t_{1},...,t_{n})$ and $(s_{1},...,s_{n})$ if $\xi$ has $n$ corners at positions $\{(\sum_{i=1}^{r}s_{i},\sum_{j=1}^{n+1-r}t_{j})\}_{r=1}^{n}$. For example, the following is a Young diagram coordinated as $(t_{1},t_{2},t_{3},t_{4})$ and $(s_{1},s_{2},s_{3},s_{4})$. It typically goes by the name Stanley's multi-rectangular coordinates although our parametrizations are different.
\end{definition}
$$
\ytableausetup{centertableaux}
\begin{ytableau}
  \none & \none[t_{1}] & \none[t_{2}] & \none[t_{3}] & \none[t_{4}] \\
  \none[s_{1}] & & & & \\
  \none[s_{2}] & & & \\
  \none[s_{3}] & & \\
  \none[s_{4}] &
\end{ytableau}\,\text{ (Figure not drawn to scale.)}
$$
\begin{lemma} Let $\xi$ have coordinates $(t_{1},...,t_{n},s_{1},...,s_{n})=(\mathbf{t},\mathbf{s})$ and $\nu=(m+1,1^{|\xi|-m-1})$ be a hook,
\begin{equation*}
\begin{aligned}
\frac{\mathrm{coef}(\tilde{J}^{(1/k)}_{\xi},\tilde{J}^{(1)}_{\nu})}{\mathrm{coef}(\tilde{J}^{(1/k)}_{\xi},\tilde{J}^{(1)}_{1^{|\xi|}})}(\mathbf{t},\frac{-\mathbf{s}}{k})=&H_{n}(\mathbf{t},\mathbf{s};m), \\
\frac{\sum_{\lambda'=\xi'-1^{\nu_{1}}}\frac{1+c_{1,\frac{1}{k}}(\lambda')}{h^{(\frac{1}{k})}_{1}(\lambda)}\prod_{o\in X(\xi'/\lambda')}\frac{c_{\xi'}(o;k)/c'_{\xi'}(o;k)}{c_{\lambda'}(o;k)/c'_{\lambda'}(o;k)}}{\mathrm{coef}(\tilde{J}^{(1/k)}_{\xi},\tilde{J}^{(1)}_{1^{|\xi|}})}(\mathbf{t},\frac{-\mathbf{s}}{k})=&\sum_{\sum_{r=1}^{n}i_{r}=\nu_{1}}h_{n}(\mathbf{t},\mathbf{s};\mathbf{i}).
\end{aligned}
\end{equation*}
\end{lemma}

\begin{proof} The proof for $H_{n}(\mathbf{t},\mathbf{s};m)$ is basically a brute force calculation though lots of cancellations are available. Here is a subtlety. We implicitly assume $m+2\le t_{1}$ in the first identity which is in need of care. There are two cases. The first case is that $m+1=\sum_{r=1}^{l}t_{r}$ and the second case is that $m+1=\sum_{r=1}^{l}t_{r}+z$ for some $z\ge1$ with $m+2\le\sum_{r=1}^{l+1}t_{r}$. For the first case, we need to show
\begin{equation*}
\begin{aligned}
&\frac{\prod_{j=0}^{m+1}(s+\frac{j}{k})\cdot\prod_{j=1}^{s_{1}-1}(j-\frac{t-(m+1)}{k})\cdot\prod_{r=1}^{n-1}\left[\prod_{f=\sum_{i=1}^{r}s_{i}}^{\sum_{i=1}^{r+1}s_{i}-1}(f-\frac{\sum_{j=1}^{n-r}t_{j}-(m+1)}{k})\right]}{\prod_{j=0}^{m}(s+\frac{j}{k})\cdot\prod_{j=1}^{s_{1}}(j-\frac{t-(m+1)}{k})\cdot\prod_{r=1}^{n-1}\left[\prod_{f=\sum_{i=1}^{r}s_{i}+1}^{\sum_{i=1}^{r+1}s_{i}}(f-\frac{\sum_{j=1}^{n-r}t_{j}-(m+1)}{k})\right]} \\
&=\prod_{f=1}^{n}\frac{\sum_{i=1}^{f}s_{i}-\frac{\sum_{j=1}^{n-f}t_{j}-(m+1)}{k}}{\sum_{i=1}^{f}s_{i}-\frac{\sum_{j=1}^{n+1-f}t_{j}-(m+1)}{k}} \\
&=\prod_{r=n-l+1}^{n}\left[\frac{\sum_{i=1}^{r}s_{i}+\frac{(m+1)-\sum_{j=1}^{n-r}t_{j}}{k}}{\sum_{i=1}^{r}s_{i}+\frac{(m+1)-\sum_{j=1}^{n+1-r}t_{j}}{k}}\right]\cdot\prod_{r=1}^{n-l}\left[\frac{\sum_{i=1}^{r}s_{i}-\frac{\sum_{j=l+1}^{n-r}t_{j}}{k}}{\sum_{i=1}^{r}s_{i}-\frac{\sum_{j=l+1}^{n+1-r}t_{j}}{k}}\right],
\end{aligned}
\end{equation*}
where the second equality is a computation taking geometry into accounts. The conclusion is that everything is good for the first case. For the second case, the only difference is the term
$$\prod_{f=1}^{n-l}\frac{\sum_{i=1}^{f}s_{i}-\sum_{j=l+1}^{n-f}\frac{t_{j}}{k}}{\sum_{i=1}^{f}s_{i}-\sum_{j=l+1}^{n+1-f}\frac{t_{j}}{k}}$$
is replaced by

$$\prod_{f=1}^{n-l}\frac{\frac{z}{k}+\sum_{i=1}^{f}s_{i}-\sum_{j=l+1}^{n-f}\frac{t_{j}}{k}}{\frac{z}{k}+\sum_{i=1}^{f}s_{i}-\sum_{j=l+1}^{n+1-f}\frac{t_{j}}{k}},$$
and the proof goes essentially the same way. For $h_{n}(\mathbf{t},\mathbf{s};\mathbf{i})$, we proceed by induction on $n$. For $n=1$, it is easy to check that it holds. Assume $n-1$ is good, we want to prove the formula holds for $n$. Note that we have already taken care of the sub-diagram coordinated as $(t_{1},...,t_{n-1})$ and $(s_{2},...,s_{n})$ by induction hypothesis. The computation we need to do is in the squares $(t_{n},s_{1})$, $(t_{n-1},s_{1})$,..., $(t_{1},s_{1})$. We will just do the first two. The others are quite similar. For the first square, we get from $\frac{1+c_{1,1/k}(\lambda')}{1+c_{1,1/k}(\xi')}$ the term
\begin{equation*}
\begin{aligned}
\frac{1}{\prod_{l=1}^{i_{n}}(s_{1}-\frac{t-l}{k})}.
\end{aligned}
\end{equation*}
We get from $\frac{h_{1}^{(1/k)}(\xi)}{h_{1}^{(1/k)}(\lambda)}$ that

$$\frac{\prod_{l=0}^{i_{n}-1}(s_{1}+\frac{l}{k})}{\prod_{l=0}^{i_{n}-1}(1+\frac{l}{k})}\cdot\prod_{l=t_{n}-i_{n}}^{t_{n}-1}(1+\frac{l}{k}).$$
We get from $\prod_{s\in X(\xi'/\lambda')}\frac{c_{\xi'}(k;s)/c'_{\xi'}(k;s)}{c_{\lambda'}(k;s)/c'_{\lambda'}(k;s)}$ that
$$\binom{t_{n}}{i_{n}}\frac{\prod_{l=0}^{t_{n}-i_{n}-1}(1+\frac{l}{k})}{\prod_{l=i_{n}}^{t_{n}-1}(1+\frac{l}{k})}.$$
Multiplying the three terms above together, one gets
$$\binom{t_{n}}{i_{n}}\frac{\prod_{l=0}^{i_{n}-1}(s_{1}+\frac{l}{k})}{\prod_{l=1}^{i_{n}}(s_{1}-\frac{t-l}{k})}=\binom{t_{n}}{i_{n}}\frac{\prod_{l=0}^{i_{n}-1}(-ks_{1}-l)}{\prod_{l=1}^{i_{n}}(-ks_{1}+t-l)}=\binom{t_{n}}{i_{n}}\frac{\binom{-ks_{1}}{i_{n}}}{\binom{-ks_{1}+t-1}{i_{n}}}.$$
In the square of $(t_{n-1},s_{1})$, we get from $\frac{h_{1}^{(1/k)}(\xi)}{h_{1}^{(1/k)}(\lambda)}$ the term

$$\frac{\prod_{l=t_{n}}^{t_{n}+i_{n-1}-1}(s_{1}+s_{2}+\frac{l}{k})}{\prod_{l=t_{n}-i_{n}}^{t_{n}-i_{n}+i_{n-1}-1}(s_{2}+\frac{l}{k})}\cdot\frac{\prod_{l=t_{n}+i_{n-1}}^{t_{n}+t_{n-1}-1}(s_{2}+1+\frac{l}{k})}{\prod_{l=t_{n}-i_{n}+i_{n-1}}^{t_{n}-i_{n}+t_{n-1}-1}(s_{2}+1+\frac{l}{k})}.$$
We get from $\prod_{s\in X(\xi'/\lambda')}\frac{c_{\xi'}(k;s)/c'_{\xi'}(k;s)}{c_{\lambda'}(k;s)/c'_{\lambda'}(k;s)}$ that
$$\frac{\prod_{l=t_{n}+i_{n-1}+1}^{t_{n}+t_{n-1}}(s_{2}+\frac{l}{k})}{\prod_{l=t_{n}-i_{n}+i_{n-1}+1}^{t_{n}+t_{n-1}-i_{n}}(s_{2}+\frac{l}{k})}\cdot\frac{\prod_{l=t_{n}-i_{n}+i_{n-1}}^{t_{n}+t_{n-1}-i_{n}-1}(s_{2}+1+\frac{l}{k})}{\prod_{l=t_{n}+i_{n-1}}^{t_{n}+t_{n-1}-1}(s_{2}+1+\frac{l}{k})}.$$
Multiplying the two terms together, one gets
$$\frac{\prod_{l=t_{n}}^{t_{n}+i_{n-1}-1}(s_{1}+s_{2}+\frac{l}{k})}{\prod_{l=t_{n}-i_{n}}^{t_{n}-i_{n}+i_{n-1}-1}(s_{2}+\frac{l}{k})}\frac{\prod_{l=t_{n}+t_{n-1}-i_{n}+1}^{t_{n}+t_{n-1}}(s_{2}+\frac{l}{k})}{\prod_{l=t_{n}-i_{n}+i_{n-1}+1}^{t_{n}+i_{n-1}}(s_{2}+\frac{l}{k})}=\frac{\binom{-ks_{1}-ks_{2}-t_{n}}{i_{n-1}}\binom{t_{n}+t_{n-1}+ks_{2}}{i_{n}}}{\binom{-ks_{2}-t_{n}+i_{n}}{i_{n-1}}\binom{t_{n}+ks_{2}+i_{n-1}}{i_{n}}}.$$
In the square $(t_{r},s_{1})$ with $1\le r\le n-1$, one gets
$$\frac{\binom{-k\sum_{i=1}^{n+1-r}s_{i}-\sum_{j=r+1}^{n}t_{j}}{i_{r}}\binom{\sum_{j=r}^{n}t_{j}+k\sum_{i=2}^{n+1-r}s_{i}}{i_{n}}}{\binom{-k\sum_{i=2}^{n+1-r}s_{i}-\sum_{j=r+1}^{n}t_{j}+i_{n}}{i_{r}}\binom{\sum_{j=r+1}^{n}t_{j}+k\sum_{i=2}^{n+1-r}s_{i}+i_{r}}{i_{n}}}.$$
For $h_{n}$, there are $n(n+1)$ terms in the numerator and $n^{2}$ terms in the denominator. Therefore, $(n(n+1),n^{2})=((n-1)n,(n-1)^{2})+(2,1)+(n-1)(2,2)$ as we expected. To get rid of $k$, replace $s_{i}$ by $\frac{-s_{i}}{k}$. If we further make a change of variables $b_{i}=s_{n+1-i}$, then
$$\frac{\mathrm{coef}(\tilde{J}^{(1/k)}_{\xi},\tilde{J}^{(1)}_{\nu})}{\mathrm{coef}(\tilde{J}^{(1/k)}_{\xi},\tilde{J}^{(1)}_{1^{|\xi|}})}(\mathbf{t},\frac{-\mathbf{s}}{k})=\frac{\prod_{l=0}^{n}\binom{\sum_{j=1}^{l}t_{j}+\sum_{i=l+1}^{n}b_{i}-1}{m}}{\prod_{l=1}^{n}\binom{\sum_{j=1}^{l}t_{j}+\sum_{i=l}^{n}b_{i}-1}{m}}=\frac{\binom{b-1}{m}\prod_{u=1}^{n}\binom{K_{u}-b_{u}-1}{m}}{\prod_{u=1}^{n}\binom{K_{u}-1}{m}}=H_{n}(m),$$
and
\begin{equation*}
\begin{aligned}
&\frac{\sum_{\lambda'=\xi'-1^{\nu_{1}}}\frac{1+c_{1,\frac{1}{k}}(\lambda')}{h^{(\frac{1}{k})}_{1}(\lambda)}\prod_{o\in X(\xi'/\lambda')}\frac{c_{\xi'}(o;k)/c'_{\xi'}(o;k)}{c_{\lambda'}(o;k)/c'_{\lambda'}(o;k)}}{\mathrm{coef}(\tilde{J}^{(1/k)}_{\xi},\tilde{J}^{(1)}_{1^{|\xi|}})}(\mathbf{t},\frac{-\mathbf{s}}{k}) \\
=&\prod_{r=1}^{n}\frac{\prod_{a=r}^{n}\binom{\sum_{i=r}^{a}b_{i}-\sum_{j=r+1}^{a}t_{j}}{i_{r}}\cdot\prod_{u=1}^{r}\binom{\sum_{j=u}^{r}t_{j}-\sum_{i=u}^{r-1}b_{i}}{i_{r}}}{\prod_{a=r}^{n}\binom{\sum_{i=r}^{a-1}b_{i}-\sum_{j=r+1}^{a}t_{j}+i_{a}}{i_{r}}\cdot\prod_{u=1}^{r}\binom{\sum_{j=u+1}^{r}t_{j}-\sum_{i=u}^{r-1}b_{i}+i_{u}}{i_{r}}\cdot\binom{\sum_{j=1}^{r}t_{j}+\sum_{i=r}^{n}b_{i}-1}{i_{r}}} \\
=&\frac{\prod_{r=1}^{n}\left[\binom{K_{r}-b}{i_{r}}\prod_{u=1}^{n}\binom{K_{r}-K_{u}+b_{u}}{i_{r}}\right]}{\prod_{r=1}^{n}\left[\binom{K_{r}-1}{i_{r}}\prod_{u=1}^{n}\binom{K_{r}-K_{u}+i_{u}}{i_{r}}\right]}=h_{n}(i_{1},...,i_{n}).
\end{aligned}
\end{equation*}
As before, $K_{r}=\sum_{j=1}^{r}t_{j}+\sum_{i=r}^{n}b_{i}$ and $b=\sum_{i=1}^{n}b_{i}$.
\end{proof}
\begin{remark} Observe $t_{1}=K_{1}-b$ and $t_{r}=K_{r}-K_{r-1}+b_{r-1}$ for $1<r\le n$. It is interesting to note that the term $\prod_{r=1}^{n}\binom{t_{r}}{i_{r}}$ somehow sees the geometry of Young diagrams. If $i_{r}>t_{r}$ for some $r\in[n]$, Pieri's rule basically excludes such a possibility. We still take it into accounts with $\binom{t_{r}}{i_{r}}=0$. In this sense, geometry and algebra work together perfectly.
\end{remark}

\subsection{Type $A_{n-1}$ Terminating $q$-Pfaff-Saalsch\"{u}tz Summation}

The identity in the next lemma is exactly type $A_{n-1}$ Pfaff-Saalsch\"{u}tz summation terminating at $m+1$ after a clever change of variables. If we can prove it, Theorem \ref{jes} is established. Recall $n$ denotes the number of corners of the diagram $\xi$ and $\mu_{1}=m+2$.

\begin{lemma}\label{sid} For $n\in\mathbb{N}$ and $m\in\mathbb{N}_{0}$,
$$H_{n}(m)+H_{n}(m+1)=\sum_{\sum_{r=1}^{n}i_{r}=m+1}h_{n}(i_{1},...,i_{n}).$$
\end{lemma}

\begin{proof}
\noindent For $m=0$, it suffices to prove
$$1+(b-1)\prod_{i=1}^{n}\frac{K_{i}-b_{i}-1}{K_{i}-1}-\sum_{i=1}^{n}\frac{b_{i}(K_{i}-b)}{K_{i}-1}\prod_{j\neq i}^{n}\frac{K_{i}-K_{j}+b_{j}}{K_{i}-K_{j}}=b-\sum_{i=1}^{n}b_{i}.$$
This is true because for any finite set $\Lambda$ with $|\Lambda|=n>1$, Lagrange interpolation formula says
$$\sum_{i\in \Lambda}\prod_{j\neq i}\frac{1}{K_{i}-K_{j}}=0.$$
Since $b=\sum_{i=1}^{n}b_{i}$, the identity on the RHS is zero. Hence, Lemma \ref{sid} for $m=0$ and arbitrary $n\in\mathbb{N}$ is proved. For general $m\ge0$, converting to rising factorials and setting $x_{r}=-K_{r}$. Since
$$\binom{a}{k}=(-1)^{k}(-a)_{k},$$
it follows that
$$h_{n}(\mathbf{i})=(-1)^{|I|}\frac{\Delta(\mathbf{x}+\mathbf{i})}{\Delta(\mathbf{x})}\prod_{r=1}^{n}\left[\frac{(x_{r}+b)_{i_{r}}}{(x_{r}+1)_{i_{r}}}\prod_{u=1}^{n}\frac{(x_{r}-x_{u}-b_{u})_{i_{r}}}{(x_{r}-x_{u}+1)_{i_{r}}}\right],$$
where $|I|=\sum_{r=1}^{n}i_{r}$, $\mathbf{i}=(i_{1},...,i_{n})$, $\mathbf{x}=(x_{1},...,x_{n})$, and $\Delta(\mathbf{x})=\prod_{1\le r< s\le n}(x_{s}-x_{r})$. This uses the Vandermonde shift identity
$$\prod_{r,u=1}^{n}(x_{r}-x_{u}-i_{u})_{i_{r}}=(-1)^{|I|}\frac{\Delta(\mathbf{x})}{\Delta(\mathbf{x}+\mathbf{i})}\prod_{r,u=1}^{n}(x_{r}-x_{u}+1)_{i_{r}},$$
which will be proved below. Define
$$G_{n}(N)\coloneqq (-1)^{N}H_{n}(N)=\frac{(1-b)_{N}}{N!}\prod_{u=1}^{n}\frac{(x_{u}+b_{u}+1)_{N}}{(x_{u}+1)_{N}}.$$
Derivation of the Vandermonde shift identity: For non-negative integers $(i_{1},...,i_{n})$, the identity is often used implicitly in type $A_{n-1}$ hypergeometric summations, especially in work of Aomotmo, Milne, and later authors. Divide both sides by
$$\prod_{r,u=1}^{n}(x_{r}-x_{u}+1)_{i_{r}}.$$
The diagonal terms $r=u$ give 
$$\frac{(-i_{r})_{i_{r}}}{(1)_{i_{r}}}=(-1)^{i_{r}}.$$
For $r<s$, put $a=x_{r}-x_{s}$, $p=i_{r}$, $q=i_{s}$. Then the paired off-diagonal contribution is 
$$\frac{(a-q)_{p}(-a-p)_{q}}{(1+a)_{p}(1-a)_{q}}=\frac{a}{a+p-q}.$$
But
$$\frac{x_{s}-x_{r}}{x_{s}+i_{s}-x_{r}-i_{r}}=\frac{-a}{-a+q-p}=\frac{a}{a+p-q}.$$
Multiplying over all pairs $r<s$ gives
$$\prod_{r<s}\frac{x_{s}-x_{r}}{x_{s}+i_{s}-x_{r}-i_{r}}=\frac{\Delta(\mathbf{x})}{\Delta(\mathbf{x}+\mathbf{i})}.$$
Together with the diagonal sign $(-1)^{|I|}$, this proves the stated identity. Now recall type $A_{n-1}$ terminating $q$-Pfaff-Saalsch\"{u}tz summation proved in \cite{milne1997balanced3phi2summation} by Stephen Milne: 
$$\sum_{0\le\sum_{r=1}^{n}i_{r}\le N}\frac{\Delta(\mathbf{z}q^{\mathbf{i}})}{\Delta(\mathbf{z})}\frac{\prod_{r=1}^{n}[(ez_{r};q)_{i_{r}}\prod_{u=1}^{n}(d_{u}z_{r}/z_{u};q)_{i_{r}}]}{\prod_{r=1}^{n}[(fz_{r};q)_{i_{r}}\prod_{u=1}^{n}(qz_{r}/z_{u};q)_{i_{r}}]}q^{|I|}=\frac{(f/e;q)_{N}}{(f/(d_{1}d_{2}\cdots d_{n}e);q)_{N}}\frac{\prod_{u=1}^{n}(fz_{u}/d_{u};q)_{N}}{\prod_{u=1}^{n}(fz_{u};q)_{N}},$$
where $d_{1}d_{2}\cdots d_{n}eq=f$, $\mathbf{i}=(i_{1},...,i_{n})$, and $|I|=\sum_{r=1}^{n}i_{r}$. Take $z_{r}=q^{x_{r}}$, $d_{r}=q^{-b_{r}}$, $e=q^{b}$, $f=q$, and pass $q\to1$, we get 
$$\sum_{0\le\sum_{r=1}^{n}i_{r}\le N}\frac{\Delta(\mathbf{x}+\mathbf{i})}{\Delta(\mathbf{x})}\frac{\prod_{r=1}^{n}\left[(x_{r}+b)_{i_{r}}\prod_{u=1}^{n}(x_{r}-x_{u}-b_{u})_{i_{r}}\right]}{\prod_{r=1}^{n}\left[(x_{r}+1)_{i_{r}}\prod_{u=1}^{n}(x_{r}-x_{u}+1)_{i_{r}}\right]}=\frac{(1-b)_{N}}{N!}\frac{\prod_{u=1}^{n}(x_{u}+b_{u}+1)_{N}}{\prod_{u=1}^{n}(x_{u}+1)_{N}}.$$
This completes the proof. There is a similar summation formula from Theorem 5.1 in Rosengren's paper \cite{rosengren2004elliptic}, it reads
$$\sum_{\sum_{r=1}^{n}i_{r}=N}\frac{\Delta(\mathbf{x}+\mathbf{i})}{\Delta(\mathbf{x})}\frac{\prod_{r=1}^{n}\left[(x_{r}+b+1)_{i_{r}}\prod_{u=1}^{n}(x_{r}-x_{u}-b_{u})_{i_{r}}\right]}{\prod_{r=1}^{n}\left[(x_{r}+1)_{i_{r}}\prod_{u=1}^{n}(x_{r}-x_{u}+1)_{i_{r}}\right]}=\frac{(-b)_{N}}{N!}\frac{\prod_{u=1}^{n}(x_{u}+b_{u}+1)_{N}}{\prod_{u=1}^{n}(x_{u}+1)_{N}}.$$
It would be interesting to derive Milne's formula from it. The second author tried and not succeeded.
\end{proof}

\subsection{Hook Length/Hook Content Duality}

Theorem \ref{jes} can be viewed as a special case of a more general formula for Macodnald polynomials established by Meesue Yoo. 

\begin{theorem}[Yoo's Formula \cite{meesue2015schur}] For any $\lambda\vdash n$,
$$\mathrm{coef}(J_{\lambda}(q,t),\tilde{J}^{(1)}_{\mu})=\left(\prod_{i=1}^{l}q^{(i-1)(\lambda'_{i}-1)}(q^{-(i-1)}t;t)_{\lambda_{i}'-1}(1-q^{\mu_{1}-i}t^{\lambda_{i}'})\right)\cdot (q^{-\lambda_{1}+\mu_{1}}t;q)_{m}\cdot q^{\binom{\lambda_{1}-\mu_{1}+1}{2}}\cdot\binom{\lambda_{1}-1}{\mu_{1}-1}_{q},$$
where $l+m=\lambda_{1}$, $l$ is the number of $i$'s with $\lambda'_{i}>1$, $m$ is the number of $i$'s with $\lambda'_{i}=1$, and $J_{\lambda}(q,t)$ is the integral form Macdonald polynomial indexed by $\lambda$.
\end{theorem}

\begin{corollary}
$$\mathrm{coef}(J_{\lambda}^{(1/k)},\tilde{J}^{(1)}_{\mu})=\binom{\lambda_{1}-1}{\mu_{1}-1}\prod_{i=1}^{l}\left(\prod_{l=1}^{\lambda_{i}'-1}(l-\frac{i-1}{k})\cdot(\lambda'_{i}+\frac{\mu_{1}-i}{k})\right)\cdot\prod_{l=0}^{m-1}(1-\frac{\lambda_{1}-\mu_{1}-l}{k}).$$
\end{corollary}
\begin{proof}
$\lim_{q\to1}\frac{J_{\lambda}(q,q^{k})}{(1-q)^{|\lambda|}}=k^{|\lambda|}J_{\lambda}^{(1/k)}$. For details, please see \cite{Alexandersson2018SomeCO}. 
\end{proof}
\noindent By comparing it with Theorem \ref{jes}, we discover a duality.

\begin{corollary}[Hook Content/Hook Length Duality] For $\lambda\ge\mu$ with $\mu$ being a hook diagram, 
\begin{footnotesize}
$$\prod_{j=\mu_{1}+1}^{\lambda_{1}}(\lambda'_{j}-\frac{j-\mu_{1}}{k})\cdot\prod_{j=2}^{\lambda_{1}}\prod_{i=1}^{\lambda_{j}'-1}(i-\frac{j-1}{k})=\prod_{(i,j)\in\lambda\backslash\mu}(\lambda'_{j}-\mu'_{j}-c'_{\lambda}(i,j;1/k)).$$
\end{footnotesize}
\end{corollary}
\noindent Observe that Yoo's formula ls more of a hook content formula, while the style of ours is a hook length formula. If one reads the two formulas box by box, they are different. There should be a combinatorial reason behind the identity. Practically LHS is more helpful for positivity, while RHS is conceptually simpler. 

\subsection{Jack Positivity of Schur Polynomials Indexed by a Hook and the Support}

All results in this section can be viewed as applications of Theorem \ref{m5}. 

\begin{prop} Let $\mu$ be a hook diagram, the Schur polynomial $J^{(1)}_{\mu}$ is $J^{(k)}$-positive if and only if $k\in\mathcal{Z}(\mu_{1})=\{j\in\mathbb{N}\,|\,j\le\mu_{1}-1\}\cup(\mu_{1}-1,\infty)$.
\end{prop}

\begin{proof} Consider $\mathrm{coef}(J_{\mu}^{(1)},J_{\lambda}^{(k)})$ for every hook diagram $\lambda$.
\end{proof}

\noindent Observe the similarity of positivity regions between Gaussian ensembles and Jack polynomials. They both consist of an interval and a discrete set. We may include $k=\infty$ if viewing $J_{\lambda}^{(\infty)}$ as the monomial symmetric function $m_{\lambda}$.

\begin{prop} Let $\mu\vdash n$ be a hook diagram, \\
(1) for $1\le k\le\mu_{1}-1$, $\mathrm{supp}(J^{(1)}_{\mu}|J^{(k)})=\{\lambda\le\mu\,|\,\lambda'_{1}-\mu'_{1}\le k-1,\,\lambda'_{2}\le k\}$, \\
(2) for $1\le p\le \mu_{1}-1$, $k=\frac{q}{p}$ with $p,q$ coprime, $\mathrm{supp}(J^{(1)}_{\mu}|J^{(k)})=\{\lambda\le\mu\,|\,\lambda_{\mu_{1}'+q}\le p-1,\,\lambda'_{p+1}\le q\}$, \\
(3) otherwise, $\mathrm{supp}(J^{(1)}_{\mu}|J^{(k)})=\{\lambda\le\mu\}$. \\
In particular, $\mathrm{supp}(J^{(1)}_{\mu}|J^{(k)})=\{\lambda\le\mu\}$ for $k>\mu_{1}-1$.
\end{prop}
\noindent It is clear (2) implies (1) in this proposition by setting $p=1$, $q=k$. We separate them because all the integers in (1) are in $\mathcal{Z}(\mu_{1})$. Observe that the support gets bigger when $k$ gets larger in $\mathcal{Z}(\mu_{1})$.

\section{Representation Theory of Gelfand Pairs}

The main purpose of the section is to prepare readers for a proof of the Schur positivity of symplectic zonal polynomials. It is not intended to be self-contained or thorough on representation theory of Gelfand pairs. However, references will be given along the way.

\begin{definition}\label{gp} Let $G$ be a finite group and $K\le G$ a subgroup. The pair $(G,K)$ is called a Gelfand pair if the induced representation $\mathrm{Ind}_{K}^{G}(1)$ is multiplicity free. Here $1$ denotes the trivial representation of $K$.
\end{definition}

\begin{prop}[\cite{macdonald1998symmetric}] The following two conditions are equivalent. \\
(1) $\mathrm{Ind}_{K}^{G}(1)$ is multiplicity free. \\
(2) For every irreducible representation $V$ of $G$, the subspace of $K$-fixed vectors $V^{K}$ has dimension at most $1$, i.e., $\mathrm{dim}(V^{K})\le1$.

\end{prop}

\begin{theorem}[Macdonald \cite{macdonald1998symmetric}, Bergeron and Garsia \cite{bergeron1992zonal}]\label{pair} $\mathrm{Ind}_{H_{n}}^{S_{2n}}(1)=\bigoplus_{\lambda\vdash n}V_{2\lambda}$ and thus a pair.
\end{theorem}

Suppose $V_{2\lambda}$ is the irreducible representation of $S_{2n}$ indexed by $2\lambda$ containing a nonzero $H_{n}$-invariant vector $v_{\lambda}$. Choose $v_{\lambda}$ to have norm one $\langle v_{\lambda},v_{\lambda}\rangle=1$. Define
$$\phi_{\lambda}(g)\coloneqq\langle\rho_{2\lambda}(g)v_{\lambda},v_{\lambda}\rangle.$$
This is the spherical function associated with the representation $V_{2\lambda}$. For finite groups, spherical functions associated with distinct irreducible representations satisfy an orthogonality relation. If $d_{2\lambda}=\mathrm{dim(}V_{2\lambda})$, then with normalized counting measure,
$$\frac{1}{|S_{2n}|}\sum_{g\in S_{2n}}\phi_{\lambda}(g)\overline{\phi_{\mu}(g)}=\frac{\delta_{\lambda,\mu}}{d_{2\lambda}}.\quad(\text{Compare with Lemma }\ref{orgc})$$

\begin{prop}[Character Average Formula, \cite{macdonald1998symmetric}] For all $g\in S_{2n}$,
$$\phi_{\lambda}(g)=\langle\rho_{2\lambda}(g)v_{\lambda},v_{\lambda}\rangle=\frac{1}{|H_{n}|}\sum_{h\in H_{n}}\chi^{2\lambda}(gh).$$
\end{prop}

\begin{proof} Define an orthogonal projection $P_{\lambda}=\frac{1}{|H_{n}|}\sum_{h\in H_{n}}\rho_{2\lambda}(h)$. Since $P_{\lambda}u$ is clearly invariant under the action of $H_{n}$, it follows that $P_{\lambda}u=\langle u,v_{\lambda}\rangle v_{\lambda}$. Hence,
$$\phi_{\lambda}(g)=\langle\rho_{2\lambda}(g)v_{\lambda},v_{\lambda}\rangle=\mathrm{Tr}(\rho_{2\lambda}(g)P_{\lambda})=\frac{1}{|H_{n}|}\sum_{h\in H_{n}}\chi^{2\lambda}(gh).$$
\end{proof}
\noindent The integral form zonal polynomials can be expressed as $J^{(2)}_{\lambda}=|H_{n}|\sum_{\nu\vdash n}\frac{\omega^{\lambda}(\nu)}{z_{2\nu}}p_{\nu}$, where $\omega^{\lambda}(\nu)=\phi_{\lambda}(g)$ with $g\in S_{2n}$ and the cycle type of $g$ is $\nu$ w.r.t. $H_{n}$. 

\subsection{Zonal Positivity of the Schur Polynomials}

\begin{lemma}
Schur polynomials are zonal positive, i.e., $J^{(1)}$ is $J^{(2)}$-positive.
\end{lemma}

\begin{proof}
Let $m_{0}$ be the standard perfect matching on $2n$ points:
$$m_{0}=\{\{1,2\},\{3,4\},...,\{2n-1,2n\}\}.$$
Let $H_{n}$ be its stabilizer in $S_{2n}$. This is the hyperoctahedral group with $|H_{n}|=2^{n}n!$. The pair $(S_{2n},H_{n})$ is a Gelfand pair and it is known in Theorem \ref{pair} that
$$\mathrm{Ind}^{S_{2n}}_{H_{n}}(1)=\bigoplus_{\lambda\vdash n}V_{2\lambda}.$$
Every irreducible representation $V_{2\lambda}$ contains a unique $H_{n}$-invariant vector. Choose a unit vector $v_{\lambda}\in(V_{2\lambda})^{H_{n}}$. Let $\rho_{2\lambda}$ denote the representation of $S_{2n}$ on $V_{2\lambda}$. Define the spherical function
$$\omega^{\lambda}(g)=\langle\rho_{2\lambda}(g) v_{\lambda},v_{\lambda}\rangle,\,\ g\in S_{2n}.$$
Consider the subgroup
$$K_{n}=\{\sigma\in S_{2n}\,|\,\sigma(2i)=2i,\,\ i\in[n]\}.$$
Thus $K_{n}\cong S_{n}$. If $\sigma\in K_{n}$ has cycle type $\nu$, then $\sigma$ has cycle type $\nu$ w.r.t. $H_{n}$ as well. In particular $\omega^{\lambda}(\sigma)=\omega^{\lambda}(\nu)$ whenever $\sigma\in K_{n}$ has cycle type $\nu$. The Frobenius character formula gives
$$\tilde{J}^{(1)}_{\mu}=\sum_{\nu\vdash n}\frac{\chi^{\mu}(\nu)}{z_{\nu}}p_{\nu}.$$
The spherical function expansion of the integral form zonal polynomial is
$$J^{(2)}_{\lambda}=|H_{n}|\sum_{\nu\vdash n}\frac{\omega^{\lambda}(\nu)}{z_{2\nu}}p_{\nu}.$$
Here $z_{2\nu}=2^{|\nu|-l(\nu)}z_{\nu}$. Recall $\langle p_{\mu},p_{\nu}\rangle_{2}=\delta_{\mu,
\nu}z_{2\nu}$. Taking inner product of the two expansions,
$$\langle \tilde{J}^{(1)}_{\mu},J^{(2)}_{\lambda}\rangle_{2}=|H_{n}|\sum_{\nu\vdash n}\frac{\chi^{\mu}(\nu)\omega^{\lambda}(\nu)}{z_{\nu}}=\frac{|H_{n}|}{n!}\sum_{\sigma\in K_{n}}\chi^{\mu}(\sigma^{-1})\langle\rho_{2\lambda}(\sigma) v_{\lambda},v_{\lambda}\rangle.$$
Let $d_{\mu}=\dim(V_{\mu})$. The central idempotent corresponding to the irreducible representation $V_{\mu}$ of $K_{n}\cong S_{n}$ is
$$E_{\mu}=\frac{d_{\mu}}{n!}\sum_{\sigma\in K_{n}}\chi^{\mu}(\sigma^{-1})\rho_{2\lambda}(\sigma).$$
Because the representations of finite groups can be chose unitary, $E_{\mu}$ is an orthogonal projection onto the $\mu$-isotopic component of $V_{2\lambda}\downarrow_{K_{n}}$. In particular, $E_{\mu}^{2}=E_{\mu}$ and $E_{\mu}^{*}=E_{\mu}$. Hence,
$$\langle E_{\mu}v_{\lambda},v_{\lambda}\rangle=\lVert E_{\mu}v_{\lambda}\rVert^{2}\ge0.$$
The characters of symmetric groups are real-valued, and the spherical functions here are real-valued and invariant under inversion. Therefore,
$$\langle \tilde{J}^{(1)}_{\mu},J^{(2)}_{\lambda}\rangle_{2}=\frac{|H_{n}|}{d_{\mu}}\lVert E_{\mu}v_{\lambda}\rVert^{2}\ge0.$$
Since the coefficients of $J^{(2)}$ are integers and $\frac{1}{z_{\nu}}$ in $\tilde{J}^{(1)}_{\mu}$ cancels out in the inner product, we conclude 
$$\langle \tilde{J}^{(1)}_{\mu},J^{(2)}_{\lambda}\rangle_{2}\in\mathbb{Z}_{\ge0}.$$
\end{proof}

\begin{corollary} Symplectic zonal polynomials are Schur positive, i.e., $J^{(1/2)}$ is $J^{(1)}$-positive. Moreover, write $2^{|\lambda|}J_{\lambda}^{(1/2)}=\sum_{\mu\le\lambda}c_{\lambda\mu}\tilde{J}_{\mu}^{(1)}$ we have $c_{\lambda\mu}\in\mathbb{Z}_{\ge0}$.
\end{corollary}

\section{Conclusions}

This article is mainly about Dyson index duality and positivity. We bring the two concepts together at the same time. As one can see, the positivity region contains information about the underlying field being working with. It would be interesting to generalize our idea to $M[\alpha]$ for general $\alpha>0$ using other models such as random tridiagonal matrices for example. One might wish to define a general contraction rule by identifying $M[\alpha]$ with $\hat{M}[\alpha]$. Unfortunately the naive way of contractions
$$\mathbb{E}^{(\alpha)}[\,X_{i,j}X_{k,l}\,]=\delta_{i,l}\delta_{j,k}+\frac{1-\sqrt{\alpha(2-\alpha)}}{\alpha-1}\delta_{i,k}\delta_{j,l}$$
does not give Jack duality on $M[\alpha]$. In fact, it is only defined on the interval $\alpha\in[0,2]$. Though it is not surprising as we have already seen the contraction rule for GSE is completely different. From a representation-theoretic point of view, the fact that Schur polynomials have zonal positivity somehow implies that GOE is more fundamental than GUE; however, symplectic zonal polynomials are Schur positive somehow implies GUE is more fundamental than GSE. But we know that zonal and symplectic zonal polynomials have no essential difference. It is true that one needs more information to compute $M^{(GOE)}$ and $M^{(GSE)}$ than $M^{(GUE)}$. On the level of $\hat{M}^{(\beta)}$, they are essentially the same. It is a fact that orthogonal groups have spin representations with dimensions $2^{n-1}=a_{0}^{(n)}$, while symplectic groups have irreducible representations with dimensions $C_{n}=a_{n-1}^{(n)}$. We believe $a_{j}^{(n)}\in\mathbb{N}$ suggests a unifying framework for Dyson index duality on a deeper level. At least, it suggests a richer model unifying spin combinatorics and Catalan combinatorics under the same framework. The link between Jack polynomials and hypergeometric functions is intriguing. To arrive at Milne's type $A$ terminating summation, we basically set $k=1$ at the last step. However, one cannot set $k=1$ at the beginning otherwise the statement becomes something trivial like Schur polynomials are Schur positive. We believe there must be a more general pattern behind the derivation and perhaps other terminating sums can be derived this way from a different family of orthogonal polynomials. Our proof for the zonal positivity of Schur polynomials is purely representation-theoretic and contains no explicit information about the support. It would be nice to study the support in the zonal expansion of Schur polynomials indexed by a non-hook diagram further. At the end, we list a few open problems for future study. 

\section{Open Problems}
1. $a_{j}^{(n)}\in\mathbb{N}$ is proved. Give the sequence $a_{j}^{(n)}$ a combinatorial interpretation. \\
2. For $n$ odd, write $n=2^{j}+r$ with $2^{j}\le n<2^{j+1}$, then $a_{2r}^{(n)}$ is the only odd number. \\
This would generalize Kummer's theorem that $C_{m}$ is odd iff $m=2^{j}-1$. \\
3. Prove the modular property of $a_{j}^{(n)}$:
$$\lim_{n\to\infty}\frac{1}{n^{n}}\sum_{j\equiv b\bmod m}a^{(n)}_{j}=\frac{1}{m},\,\ \forall\,b\in\{0,1,...,m-1\},\,\ \forall\,m\in\mathbb{N}.$$
The same property applies to Eulerian numbers. For details, please see \cite{Tanny1973API} by Stephen Tanny. \\
4. Prove that $J^{(\alpha_{1})}$ is $J^{(\alpha_{2})}$-positive if and only if $\frac{\alpha_{2}}{\alpha_{1}}\in\mathbb{N}$. See also Conjecture \ref{ghc}. \\
5. Prove or disprove that $J^{(1)}_{\lambda}$ is $J^{(k)}$-positive if and only if $k\in\mathcal{Z}(\lambda_{1})$ for non-hook diagrams $\lambda$. \\
6. Prove $|\lambda|!D(\lambda,|\lambda|)\in\mathbb{N}$ for all partitions $\lambda$ and give a representation-theoretic interpretation. \\
It is equivalent to $\binom{2n}{n}|\dim_{S_{2n}}(2\lambda)(2n+c_{2}(\lambda))$ for all $\lambda\vdash n$ and all $n\ge1$.

\section{References}
\renewcommand{\section}[2]{}%

\end{CJK*}

\begin{thebibliography}{}
\bibitem{gnedin2013block}
Gnedin, A., Gorin, V., \& Kerov, S. (2013). Block characters of the symmetric groups. Journal of Algebraic Combinatorics, 38(1), 79-101.

\bibitem{dyson1962brownian}
Dyson, F. J. (1962). A Brownian‐motion model for the eigenvalues of a random matrix. Journal of Mathematical Physics, 3(6), 1191-1198.

\bibitem{macdonald1998symmetric}
Macdonald, I. G. (1998). Symmetric functions and Hall polynomials. Oxford university press.


\bibitem{tout2014structure}
Tout, O. (2014). Structure Coefficients of the Hecke Algebra of $(S_{2n}, H_{n})$. Electronic Journal of Combinatorics, 21(4), P4-35.

\bibitem{anshelevich2026hermite}
Anshelevich, M., \& Buzinski, D. (2026). Hermite trace polynomials and chaos decompositions for the Hermitian Brownian motion. Journal of Mathematical Physics, 67(6).


\bibitem{stanley1989some}
Stanley, R. P. (1989). Some combinatorial properties of Jack symmetric functions. Advances in Mathematics, 77(1), 76-115.


\bibitem{james1961zonal}
James, A. T. (1961). Zonal polynomials of the real positive definite symmetric matrices. Annals of Mathematics, 74(3), 456-469.


\bibitem{hanlon1989decomposition}
Hanlon, P., \ Wales, D. (1989). On the decomposition of Brauer's centralizer algebras. Journal of Algebra, 121(2), 409-445.



\bibitem{nica2006lectures}
Nica, A., \ Speicher, R. (2006). Lectures on the combinatorics of free probability (Vol. 13). Cambridge University Press.


\bibitem{anshelevich2017expansion}
Anshelevich, M., Gaikema, M., Hansalik, M., He, S., \& Mehlhop, N. (2017). Expansion of permutations as products of transpositions. arXiv preprint arXiv:1702.06093.


\bibitem{biane1998representations}
Biane, P. (1998). Representations of symmetric groups and free probability. Advances in Mathematics, 138(1), 126-181.


\bibitem{ivanov2002kerov}
Ivanov, V., \ Olshanski, G. (2002). Kerov’s central limit theorem for the Plancherel measure on Young diagrams. In Symmetric functions 2001: surveys of developments and perspectives (pp. 93-151). Dordrecht: Springer Netherlands.


\bibitem{mimachi1995singular}
Mimachi, K., \& Yamada, Y. (1995). Singular vectors of the Virasoro algebra in terms of Jack symmetric polynomials. Communications in Mathematical Physics, 174(2), 447-455.


\bibitem{dolkega2014jack}
Do{\l}ega, M., F\`{e}ray, V., \& {\'S}niady, P. (2014). Jack polynomials and orientability generating series of maps. Seminaire Lotharingien de Combinatoire (SLC), 70(50), online.


\bibitem{mulase2003duality}
Mulase, M., \& Waldron, A. (2003). Duality of orthogonal and symplectic matrix integrals and quaternionic Feynman graphs. Communications in Mathematical Physics, 240(3), 553-586.

\bibitem{meesue2015schur}
Meesue Yoo. (2015). Schur coefficients of the integral form Macdonald polynomials. Tokyo Journal of Mathematics, 38(1), 153-173.

\bibitem{peddada1991proof}
Peddada, S. D., \& Richards, D. S. P. (1991). Proof of a conjecture of ML Eaton on the characteristic function of the Wishart distribution. Annals of Probability, 868-874.

\bibitem{gindikin1975invariant}
Gindikin, S. G. (1975). Invariant generalized functions in homogeneous domains. Functional Analysis and Its Applications, 9(1), 50-52.

\bibitem{Knop1996ARA}
Knop, F., \& Sahi, S. (1996). A recursion and a combinatorial formula for Jack polynomials. Inventiones Mathematicae, 128, 9-22.

\bibitem{Alexandersson2018SomeCO}
Alexandersson, P., Haglund, J., \& Wang, G. (2018). Some conjectures on the Schur expansion of Jack polynomials. Journal of Combinatorics.


\bibitem{rosengren2004elliptic}
Rosengren, H. (2004). Elliptic hypergeometric series on root systems. Advances in Mathematics, 181(2), 417-447.

\bibitem{milne1997balanced3phi2summation}
Milne, S. C. (1997). Balanced $_{3}\phi_{2}$ Summation Theorems for $U(n)$ Basic Hypergeometric Series. Advances in Mathematics, 131(1), 93-187.


\bibitem{Knop1996DifferenceEA}
Knop, F., \& Sahi, S. (1996). Difference equations and symmetric polynomials defined by their zeros. International Mathematics Research Notices, 1996, 473-486.

\bibitem{bergeron1992zonal}
Bergeron, N., \& Garsia, A. M. (1992). Zonal polynomials and domino tableaux. Discrete Mathematics, 99(1-3), 3-15.

\bibitem{wallach2006unitarizability}
Wallach, N. R. (2006, September). On the unitarizability of representations with highest weights. In Non-Commutative Harmonic Analysis: Actes du Colloque d’Analyse Harmonique Non Commutative, Marseille-Luminy, 1 au 5 Juillet 1974 (pp. 226-231). Berlin, Heidelberg: Springer Berlin Heidelberg.

\bibitem{Bryc2008DualityOR}
Bryc, W., \& Pierce, V.U. (2008). Duality of real and quaternionic random matrices. Electronic Journal of Probability, 14, 452-476.

\bibitem{haglund1996rook}
Haglund, J. (1996). Rook theory and hypergeometric series. Advances in Applied Mathematics, 17(4), 408-459.


\bibitem{Tanny1973API}
Tanny, S.M. (1973). A probabilistic interpretation of Eulerian numbers. Duke Mathematical Journal, 40, 717-722.


\bibitem{kerov2000anisotropic}
Kerov, S. V. (2000). Anisotropic Young diagrams and Jack symmetric functions. Functional Analysis and Its Applications, 34(1), 41-51.


\bibitem{cunden2019moments}
Cunden, F. D., Mezzadri, F., O’Connell, N., \& Simm, N. (2019). Moments of random matrices and hypergeometric orthogonal polynomials. Communications in Mathematical Physics, 369(3), 1091-1145.

\bibitem{isaacs1994character}
Isaacs, I. M. (1994). Character theory of finite groups (Vol. 69). Courier Corporation.

\bibitem{jack1970class}
Jack, H. (1970). I.-A class of symmetric polynomials with a parameter. Proceedings of the Royal Society of Edinburgh Section A: Mathematics, 69(1), 1-18.

\bibitem{levy2008schur}
L\'{e}vy, T. (2008). Schur–Weyl duality and the heat kernel measure on the unitary group. Advances in Mathematics, 218(2), 537-575.


\bibitem{gessel1992super}
Gessel, I. M. (1992). Super ballot numbers. Journal of symbolic computation, 14(2-3), 179-194.


\end{thebibliography}
\end{document}